\documentclass[12pt]{amsart}
\makeatletter
\def\input@path{{latex/}}
\makeatother
\usepackage[english]{babel}
\usepackage[margin=0.85in]{geometry}
\usepackage{mathtools,amssymb,amsthm,mathrsfs}
\usepackage{array,booktabs,makecell,tabularx}
\usepackage{comment}
\usepackage[inline,shortlabels]{enumitem}
\usepackage{tikz-cd}
\usetikzlibrary{arrows.meta,positioning,calc,backgrounds,fit,patterns}

\usepackage{csquotes}
\usepackage[backend=biber,style=alphabetic]{biblatex}
\IfFileExists{latex/references.bib}
  {\addbibresource{latex/references.bib}}
  {\addbibresource{references.bib}}
\usepackage{hyperref}

\newtheorem{theorem}{Theorem}[subsection]
\newtheorem{remark}[theorem]{Remark}
\newtheorem{proposition}[theorem]{Proposition}
\newtheorem{corollary}[theorem]{Corollary}
\newtheorem{definition}[theorem]{Definition}
\newtheorem{lemma}[theorem]{Lemma}

\newtheorem*{maintheorem}{Main Theorem}

\newcommand{\prnt}[1]{\ensuremath{\left(#1\right)}}
\newcommand{\chave}[1]{\ensuremath{\left\{#1\right\}}}

\newcommand{\bbA}{\mathbb{A}}
\newcommand{\CC}{\mathbb{C}}
\newcommand{\FF}{\mathbb{F}}
\newcommand{\II}{\mathbb{I}}
\newcommand{\PP}{\mathbb{P}}
\newcommand{\ZZ}{\mathbb{Z}}

\newcommand{\calA}{\mathcal{A}}
\newcommand{\calB}{\mathcal{B}}

\newcommand{\calD}{\mathcal{D}}
\newcommand{\calE}{\mathcal{E}}
\newcommand{\calF}{\mathcal{F}}
\newcommand{\calG}{\mathcal{G}}
\newcommand{\calI}{\mathcal{I}}
\newcommand{\calK}{\mathcal{K}}
\newcommand{\calL}{\mathcal{L}}
\newcommand{\calM}{\mathcal{M}}
\newcommand{\calO}{\mathcal{O}}

\newcommand{\calT}{\mathcal{T}}
\newcommand{\calQ}{\mathcal{Q}}
\newcommand{\calX}{\mathcal{X}}

\newcommand{\calZ}{\mathcal{Z}}
\newcommand{\rmE}{\mathrm{E}}

\DeclareMathOperator{\Jac}{Jac}
\DeclareMathOperator{\Kum}{Kum}
\DeclareMathOperator{\Prym}{Prym}
\DeclareMathOperator{\Pic}{Pic}
\DeclareMathOperator{\Sp}{Sp}
\DeclareMathOperator{\NS}{NS}
\DeclareMathOperator{\MW}{MW}
\DeclareMathOperator{\Ros}{Ros}
\DeclareMathOperator{\pqr}{pqr}
\DeclareMathOperator{\End}{End}

\title[Genus-3 curves with isotrivial Prym varieties]{Genus-3 curves with isotrivial Prym varieties}
\author{Adrian Clingher}
\address{University of Missouri--St.\ Louis, St.\ Louis, Missouri, USA}
\email{clinghera@umsl.edu}
\author{Adam Logan}
\address{School of Mathematics and Statistics, Carleton University, Ottawa, ON, Canada}
\address{Department of Mathematics and Statistics, Queen's University, 48 University Ave.,
Jeffery Hall, Kingston, ON, Canada}
\email{adam.m.logan@gmail.com}
\author{Andreas Malmendier}
\address{Department of Mathematics \& Statistics, Utah State University, Logan, UT 84322}
\email{andreas.malmendier@usu.edu}
\author{Flora Poon}
\address{National Center for Theoretical Sciences, Mathematics Division, Taipei, Taiwan}
\email{wkpoon@ncts.ntu.edu.tw}
\makeindex
\begin{document}
\begin{abstract}
We construct explicit pencils of genus-$3$ and genus-$5$ curves on Kummer and abelian surfaces with constant polarised Prym varieties. Using Richelot isogenies, we relate these pencils to classical constructions of Haine and Barth.
\end{abstract}
\maketitle
\section{Introduction}
Ever since the days of Riemann, mathematicians have used abelian varieties to study curves. Given a nonconstant map $\phi\colon C_g\to C_h$ of smooth projective curves of genera $g$ and $h$, respectively, the identity component of the kernel of the norm map $\operatorname{Nm}_\phi\colon\Jac(C_g)\to\Jac(C_h)$ is denoted by $\Prym(\phi)$ or $\Prym(C_g/C_h)$. This Prym variety has dimension $g-h$ and is closely connected to the geometry and arithmetic of $C_g$. For a connected unramified double cover, the Prym variety carries a canonical principal polarisation, whereas ramified covers generally give polarisation of other types. Fix integers $g,h,d$, where $d\ge0$ is even and $2g-2=2(2h-2)+d$. Let $\calM_{g,h,d}$ denote the moduli space of connected double covers of smooth curves of genus $h$ by curves of genus $g$, branched at $d$ distinct points. The Prym construction maps this space to a moduli space of polarised abelian varieties of dimension $g-h$.  Understanding this map, both in general and for small values of $(g,h,d)$, sheds light on the geometry of curves. Let $\calA_5$ denote the moduli space of principally polarised abelian varieties of dimension five. Donagi and Smith proved that the Prym map $\calM_{11,6,0}\to\calA_5$ is generically finite of degree $27$ and related its general fibre to the $27$ lines on a cubic surface~\cite{donagi-smith}.
\par In this article, we consider a smaller case, namely $(3,1,4)$.  We obtain a map from $\calM_{3,1,4}$ to the moduli space of abelian surfaces with polarisation of type $(1,2)$.  The generic relative dimension is $1$, and there has been interest in studying the fibres, i.e., the $1$-parameter families of bielliptic curves of genus $3$ with constant Prym variety. Haine determined these families in \cite{haine}. 
\par  We first fix our conventions. Let $(\calA,\calL)$ be an abelian surface with a polarisation of type $(m,n)$. Its dual abelian surface is $\calA^\vee=\Pic^0(\calA)$, and $\calL$ defines the isogeny
\[
 \phi_\calL\colon\calA\longrightarrow\calA^\vee,
 \qquad a\longmapsto t_a^*\calL\otimes\calL^{-1},
\]
of degree $m^2n^2$, where $t_a$ denotes translation by $a$. For a $(1,2)$-polarised surface $(\calB,\calL)$, its kernel is a subgroup $\langle p,q\rangle\subset\calB[2]$ isomorphic to $(\ZZ/2\ZZ)^2$. We equip $\calB^\vee=\Pic^0(\calB)$ with the dual polarisation, also of type $(1,2)$. We reserve $\calA'$ for a Richelot quotient of the principally polarised surface $\calA$; see Section~\ref{subsubsect: gopel group richelot isogenies}. We use $\Kum(\calA)$ for the Kummer surface associated with an abelian surface $\calA$. When a smooth surface is required, we take the minimal resolution of $\calA/\langle-\II\rangle$, where $-\II$ is the negation map on $\calA$ with respect to an arbitrary choice of origin; quotient maps to this resolution are understood as rational maps, and curves on the singular quotient are replaced by their proper transforms.
\par Haine's result is the following:
\begin{theorem}[Haine's Theorem \cite{haine}]
\label{thm: Heine} 
Let $\calB$ be a very general $(1,2)$-polarised abelian surface. Then there exists a linear system $|E|$ of elliptic curves on $\Kum(\calB^\vee)$ that pulls back to a linear system of genus-$3$ curves $|\widetilde{D}|$ on $\calB^\vee$ via the quotient map $\calB^\vee \to \Kum(\calB^\vee)$.  Furthermore, for a general smooth curve $\widetilde{D} \in |\widetilde{D}|$ with its associated double cover $\widetilde{D} \to E \in |E|$, the relative Prym variety $\Prym(\widetilde{D}/E)$ is isomorphic to $\calB$ as a $(1,2)$-polarised abelian surface.
\end{theorem}
\par Barth studied the geometry of $(1,2)$-polarised abelian surfaces and their Kummer surfaces in detail in~\cite{barth}, giving a geometric proof of Haine's theorem
(Haine's original proof used complex analytic methods). Starting from Haine's smooth projective model of $\calB$ defined by six quadrics in $\PP^7$, he constructed models of $\Kum(\calB)$ and $\Kum(\calB^\vee)$ compatible with the translations by $p,q\in\calB[2]$ and inversion. He also constructed a pencil $\calG$ of genus-$9$ curves in $|2\calL|$ whose quotients give the genus-$3$ and elliptic pencils in Haine's theorem.
\par We re-examine this construction through a principally polarised abelian surface. Choosing a subgroup of order two in $\ker\phi_\calL$ gives a factorisation $\calB\to\calA\to\calB^\vee$, with $\calA\simeq\Jac(C)$ for a smooth genus-$2$ curve $C$ when $\calB$ is very general. The intermediate quotients of $\calG$ give the following analogue of Haine's theorem. 
\begin{maintheorem}
Let $(\calB,\calL)$ be a very general $(1,2)$-polarised abelian surface, and fix a factorisation $\calB\to\calA\to\calB^\vee$ of $\phi_\calL$ through a principally polarised abelian surface $\calA$. There is a pencil of curves on $\Kum(\calA)$ whose general member $D$ is a nonhyperelliptic bielliptic curve of genus three. Its inverse images on $\calA$ form a pencil of genus-$5$ curves $F$; the double cover $F\to D$ is \'etale and $\Prym(F/D)\simeq\calA$ as principally polarised abelian surfaces.
\end{maintheorem}
\par In the theorem, the pencil $\calD$ is distinguished inside the three-dimensional family of smooth hyperplane sections by biellipticity. Equivalently, the curves $F$ carry an additional involution compatible with the chosen factorisation of $\phi_\calL$. Our construction gives explicit algebraic equations for the curves and their covering maps. The remaining quotients recover the families in Haine's theorem:
\begin{corollary}
\label{cor:introduction}
In the theorem above, $F$ admits commuting involutions $\sigma_1,\sigma_2$ with $F/\langle\sigma_2\rangle=D$ and elliptic quotient $E'=F/\langle\sigma_1\rangle$. Set $E=F/\langle\sigma_1,\sigma_2\rangle$. Then $E'\to E$ is an \'etale double cover of the corresponding member of Haine's elliptic pencil, and $\widetilde D=F/\langle\sigma_1\sigma_2\rangle$ belongs to Haine's genus-$3$ pencil on $\calB^\vee$. In particular, the families $\Prym(F/D)$ and $\Prym(\widetilde D/E)$ are isotrivial, with constant polarised fibres $\calA$ and $\calB$, respectively.
\end{corollary}
\par
\begin{figure}[hbt!]
\centering
\scalebox{0.9}{
\begin{tikzpicture}[
scale=0.9, transform shape,
    x=4.5cm,
    y=3cm,
    >={To[scale=1.2]},
    thick,
    green-label/.style={
        text=green!40!black,
        font=\Large
    },
    green-arrow/.style={
        ->,
        draw=green!40!black
    },
    black-arrow/.style={
        ->,
        draw=black,
        preaction={draw=white, line width=3.5pt, -}
    }
]

\node (B)     at (0,  0.5) {\Large $\mathcal{B}$};
\node (A)     at (1,  1.0) {\Large $\mathcal{A}$};
\node (Bv)    at (2,  0.5) {\Large $\mathcal{B}^\vee$};
\node (Ap)    at (3,  1.0) {\Large $\mathcal{A}'$};

\node (KumB)  at (0, -1.5) {\Large $\mathrm{Kum}(\mathcal{B})$};
\node (KumA)  at (1, -1.0) {\Large $\mathrm{Kum}(\mathcal{A})$};
\node (KumBv) at (2, -1.5) {\Large $\mathrm{Kum}(\mathcal{B}^\vee)$};
\node (KumAp) at (3, -1.0) {\Large $\mathrm{Kum}(\mathcal{A}')$};

\node[green-label] (F)  at (0.7,  1.4) {$\mathcal{F}$};
\node[green-label] (Ev) at (0.7, -0.6) {$\mathcal{E}'$};
\node[green-label] (tD) at (2.4,  0.5) {$\widetilde{\mathcal{D}}$};
\node[green-label] (E)  at (2.4, -1.1) {$\mathcal{E}$};
\node[green-label] (D)  at (1.4, -0.6) {$\mathcal{D}$};

\draw[green-arrow] (F) --
    node[right, text=green!40!black] {$/{\sigma_2}$} (D);
\draw[green-arrow] (F) --
    node[above, text=green!40!black] {$/{\sigma_3}$} (tD);
\draw[green-arrow] (D) -- (E);

\draw[black-arrow] (B) -- (A);
\draw[black-arrow] (A) -- (Bv);
\draw[black-arrow] (Bv) -- (Ap);

\draw[black-arrow] (KumB) -- (KumA);
\draw[black-arrow] (KumA) -- (KumBv);
\draw[black-arrow] (KumBv) -- (KumAp);

\draw[black-arrow] (B) -- (KumB);
\draw[black-arrow] (A) -- (KumA);
\draw[black-arrow] (Bv) -- (KumBv);
\draw[black-arrow] (Ap) -- (KumAp);

\draw[green-arrow] (F) --
    node[left, text=green!40!black] {$/{\sigma_1}$} (Ev);
\draw[green-arrow] (tD) -- (E);

\path (F) -- node[green-label, sloped] {$\subset$} (A);
\path (D) -- node[green-label, sloped] {$\supset$} (KumA);
\path (Ev) -- node[green-label, sloped] {$\subset\ $} (KumA);
\path (E) -- node[green-label, sloped] {$\quad\supset$} (KumBv);
\path (tD) -- node[green-label, sloped] {$\supset$} (Bv);

\end{tikzpicture}}
\caption{Important surfaces and families of curves}
  \label{fig:intro}
\end{figure}
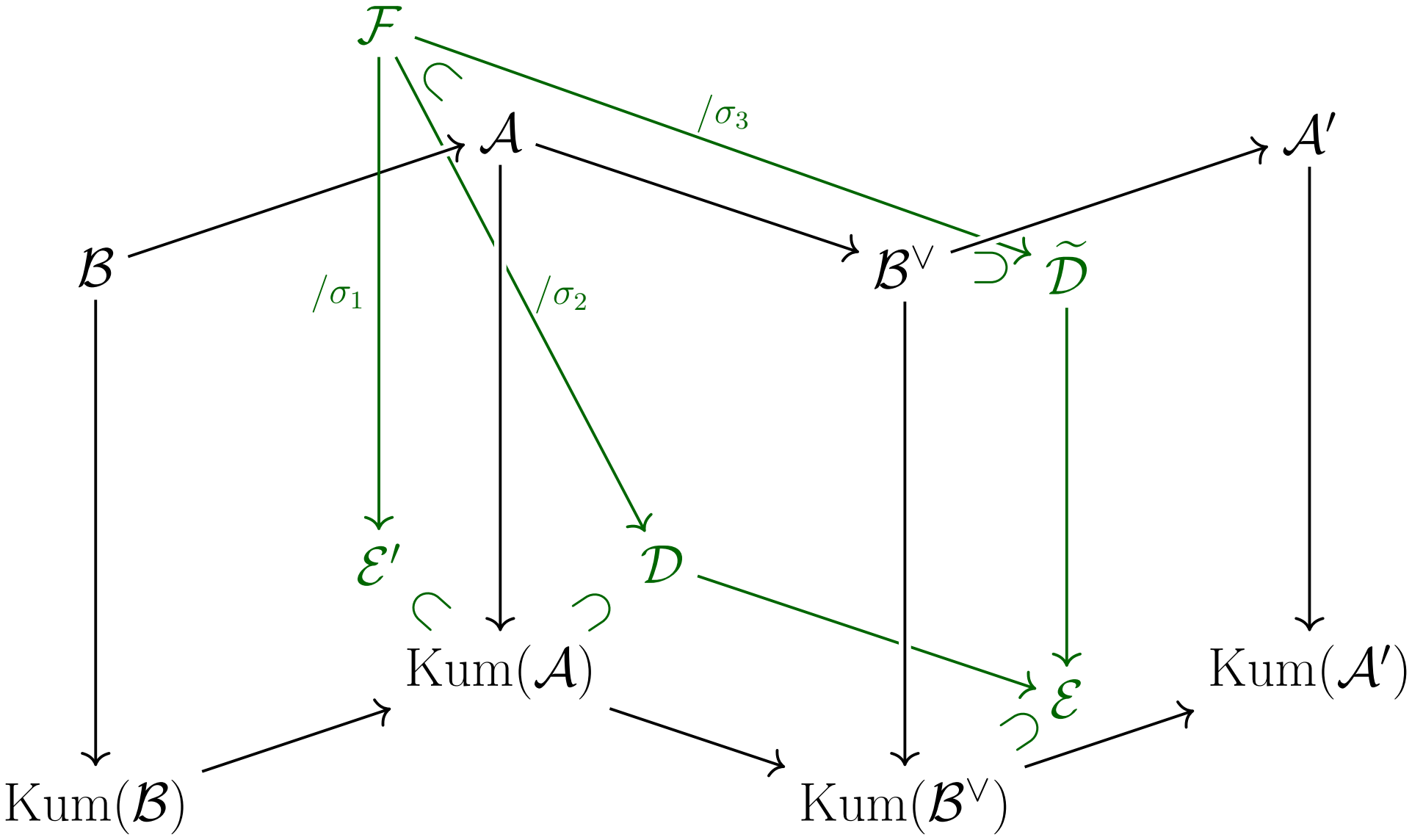

 We denote the families of $F,D,E',E,\widetilde D$ by $\calF,\calD,\calE',\calE,\widetilde{\calD}$, respectively. Figure~\ref{fig:intro} shows their quotient maps and the associated surface maps; every arrow has generic degree two. The black labels refer to surfaces, and the green labels to families of curves or their general members. The embeddings used for $F\to E'$ and $F\to D$ differ by a fixed translation on $\calA$, as explained in Theorem~\ref{thm4.2b}.
We make the following remarks:
\begin{remark}
\label{rem:prym-fibre-and-bielliptic-pencil}
Let $\mathcal R_3$ be the moduli space of pairs $(D,\eta)$, where $D$ is a smooth curve of genus three and $0\ne\eta\in\Jac(D)[2]$; the class $\eta$ determines a connected \'etale double cover of $D$.  The Prym map gives a map
\[
 \mathcal P_3\colon \quad \mathcal R_3\longrightarrow\calA_2 .
\]
For a general principally polarised abelian surface $\calA$, its fibre is birational to
\[
 (\PP^3)^\vee/\calA[2],
\]
where $(\PP^3)^\vee$ parametrises the hyperplane sections of the quartic Kummer model of $\calA$ and $\calA[2]$ acts by the induced linear transformations; see~\cite[Section~7]{bruin}. Since the bielliptic locus has codimension two in $\calM_3$, its intersection with the three-dimensional Prym fibre is expected to be one-dimensional and is realised by the family $\calD$.
\end{remark}
%

%
\begin{remark}
\label{rem:two-genus-$3$-covers}
The family of nonhyperelliptic bielliptic genus-$3$ curves constructed in~\cite{CMS-geometry-prym} is $\calD$ in our notation.  It should be distinguished from Haine's family $\widetilde{\calD}$: both cover $\calE$ with the same branch divisor, but the square-root line bundles defining the two covers differ by a nontrivial two-torsion class. This distinction was overlooked in~\cite{CMS-geometry-prym}.
\end{remark}
\begin{remark}
Although we expect our arguments to be valid over any algebraically closed field of characteristic different from $2$, we work over $\CC$ throughout, since some of the results we invoke from the literature are established in the complex setting and we have not verified their validity in this greater generality.
\end{remark}
\par The proofs of the Main Theorem and Corollary~\ref{cor:introduction} are presented in Section~\ref{sect: pulling back pencils of curves}. Equation~\eqref{eqn:gen3_family} gives $D$; Equations~\eqref{eqn:curve_g5_u0} and~\eqref{eq:dual-F-new-basis} give two equivalent models of $F$; and Equation~\eqref{eq:dual-plane-quartic} gives $\widetilde D$. Lemma~\ref{lem:theta-addition-parameters} expresses all their coefficients in terms of theta constants. In Section~\ref{sect: relation with Barth's construction}, we also construct non-isotrivial families of curves of genera $2$, $3$, and $5$ directly from Barth's hypernet.
\section*{Acknowledgments}
This paper was completed while the authors were in residence at ICERM during the Computations on K3 Surfaces and Related Varieties semester program supported by the National Science Foundation under Grant No. DMS-2424556.
A. L. was supported by the Simons Collaboration on Algebraic Geometry, Number Theory, and 
Computation (grant $546235$) during the early part of this work.  He is grateful to ICERM
for its hospitality then.  He also thanks his former 
employer, the Tutte Institute for Mathematics and Computation, for the opportunity to
take leave to visit ICERM, as well as McGill University, which also hosted him during the
work on this paper.
A.M. acknowledges support from the Simons Foundation through grant
no.~202367.
F. P. acknowledges the support and resources provided by her employer, the National Center for Theoretical Sciences. 
\section{Background}
\subsection{Jacobian abelian surfaces and their associated Kummer surfaces}\label{subsubsect:Jac(C)}
\subsubsection{Nodes and Tropes}
We fix the node and trope labels that will be used to describe the degree-two maps between Kummer surfaces in Section~\ref{sect:web of 2 isogenies}.
\par Let $\calA$ be an abelian surface defined over $\CC$ and denote by $-\II$ the inversion involution on $\calA$.  The quotient $\calA/\langle -\II \rangle$ has sixteen ordinary double points called the \emph{nodes} which are the images of the two-torsion points $\calA[2]$ on $\calA$.  Its minimal resolution is the Kummer surface $\Kum(\calA)$. If $\calA$ is principally polarised, it admits a symmetric theta divisor $\Theta$. 
\par There is a dichotomy for principally polarised abelian surfaces over the complex numbers:  either $\calA$ is the product of two elliptic curves and $\Theta$ is reducible, or it is the Jacobian $\Jac(C)$ of a smooth genus-$2$ curve $C$ and $\Theta$ is a translate of the Abel--Jacobi image of $C$. For the latter case, $|2\Theta|$ embeds $\calA/\langle-\II\rangle$ as a quartic surface in $\PP^3$. The images of $\Theta$ and its translates by $\calA[2]$ in the quartic are called \emph{tropes}.
\par Suppose now that $\calA=\Jac(C)$, where $C$ is a genus-$2$ curve with ordered Weierstrass points $p_1,\ldots,p_6$. We can coherently label the two-torsion points in $\calA$ and the theta divisors, as well as the nodes and tropes on $\calA/\langle -\II\rangle$ to which they correspond. Consider the Abel--Jacobi embedding
\[
 C\hookrightarrow\calA=\Pic^0(C),\qquad p\longmapsto[p-p_6],
\]
and take its image as the symmetric theta divisor $\Theta$. The nonzero elements of $\calA[2]$ are
\begin{equation}
 \label{oder2points}
  p_{i6} = [ p_i - p_6] \; \text{for $1 \le i < 6$} \,, \qquad 
  p_{ij}=[ p_i + p_j - 2 \, p_6]  \; \text{for $1 \le i < j \le 5$} \,.
\end{equation}
The remaining element is $p_{0} = p_{66} =[0]$. Note that $p_{ji}=p_{ij}$ for $i\ne j$. For $\{i,j,k,l,m,n\}=\{1, \dots, 6\}$,  the group law is given by
\begin{equation}
 \label{group_law}
    p_0 +  p_{ij} =  p_{ij}\,, \quad  p_{ij} +  p_{ij} =  p_{0}\,, \quad 
    p_{ij} +  p_{kl} =  p_{mn}\,, \quad  p_{ij} +
      p_{jk} =  p_{ik}\,.
\end{equation}
For each $\tau\in\calA[2]\setminus\{0\}$, the theta divisor $\Theta+\tau$ contains the six two-torsion points
\[
 \tau+\{p_0,p_{16},p_{26},p_{36},p_{46},p_{56}\}.
\]
We label the tropes that are the images of these $15$ theta divisors by $T_i$ for $\tau = p_{i6}$ with $1 \leq i \leq 5$, and by $T_{ij6}$ for $\tau = p_{ij}$ with $1 \leq i<j \leq 5$ respectively. We also label the trope that corresponds to $\Theta$ by $T_6$. Together with the $16$ nodes, they form the classical $16_6$-configuration: each node lies on exactly $6$ tropes and each trope contains exactly $6$ nodes.
\begin{remark}\label{rmk: label of Weierstrass points}
Our labelling of the nodes and tropes is determined by the chosen ordering of the six Weierstrass points. It agrees with that in \cite{kumar} and \cite{mehran}, up to a permutation of the indices.
\end{remark}
\subsubsection{G\"opel groups and Richelot isogenies}\label{subsubsect: gopel group richelot isogenies}
There is a natural symplectic pairing $e_2$ on $\calA[2]$ with values in $\mu_2=\{\pm1\}$, known as the  {\em Weil pairing} \cite[Section 3.3]{cassels-flynn}, \cite[p.~210]{arbarello1985geometry}. In our context, the Weil pairing is given by 
\[
 e_2(p_{ij},p_{ik})=-1\quad\text{for distinct }i,j,k,
 \qquad
 e_2(p_{ij},p_{k\ell})=1\quad\text{if }\#\{i,j,k,\ell\}=4.
\]
A subgroup of $\calA[2]$ that is maximal isotropic for the Weil pairing is called a \emph{G\"opel group}.  A G\"opel group is therefore of the form $\langle p_{ij},p_{k\ell} \rangle$, where $\#\{i,j,k,\ell\} = 4$. For every G\"opel group $K$, the quotient $\calA/K$ carries a principal polarisation~\cite[Sec.~23]{mumford-av}.  For very general $\calA$, every such quotient is indecomposable. In the indecomposable case, the relationship between $C$ and $C_K$ is Richelot's construction~\cite{richelot,bost-mestre,cassels-flynn,Smith_2006}. The quotient map $\Psi_K: \calA \to \calA/K$ is called a \emph{(Richelot) $(2,2)$-isogeny}.  The image of $\calA[2]$ in $\calA/K$, which we call $K'$, is also a G\"opel group.   It is the image under $\Psi_K$ of any of the eight G\"opel groups of $\calA$ whose intersection with $K$ is $\{0\}$. Moreover, it induces a dual $(2,2)$-isogeny  $\Psi_K': \calA/K \to \calA$ whose kernel is $K'$. It is shown in \cite[Chapter 9]{cassels-flynn} that these isogenies induce a pair of dominant rational maps of degree four between the associated  Kummer surfaces $\Kum(\calA)$ and $\Kum(\calA/K)$, which we will denote by $\psi_K$ and $\psi_K'$,  respectively.
\par Let $K$ be a G\"opel group of a principally polarised abelian surface $\calA$. Then the associated Richelot $(2,2)$-isogeny $\Psi_K$  factors as
\[\calA \longrightarrow\calA/H \longrightarrow \calA/K,
\]
where $H$ is a \emph{half G\"opel group}, a subgroup of order two in $K$. The partial quotient $\calA/H$ carries a polarisation of type $(1,2)$, and the kernel of the second arrow is $K/H$. The two arrows of the factorisation are called a {$(2,1)$-} and a  $(1,2)$-\emph{isogeny} respectively. Both maps have degree two and induce rational maps of degree two between the associated Kummer surfaces.
\begin{remark}
\label{rem:choice}
Our preferred G\"opel group for subsequent computations is $K=\langle p_{14},p_{23}\rangle$.  
Moreover, the choice of $H=\langle p_{56} \rangle \subset K$ determines a factorisation of the Richelot $(2,2)$-isogeny through a $(1,2)$-polarised abelian surface $\calA/\langle p_{56}\rangle$. When the quotient is indecomposable, we write $C'=C_K$ and $\calA'=\calA/K\simeq\Jac(C')$.
\end{remark}
\subsubsection{Double covers of Jacobian Kummer surfaces}
For a K3 or abelian surface $\calX$ considered in this article, we write $\NS(\calX)$ for its \emph{N\'eron--Severi lattice} and $T(\calX)=\NS(\calX)^\perp\subset H^2(\calX,\ZZ)$ for its \emph{transcendental lattice}; $T(\calX)(2)$ denotes the same group with its intersection form multiplied by two. On $\Kum(\calA)$, let $\rmE_0$ and $\rmE_{ij}$ denote the exceptional curves over the nodes corresponding to $p_0$ and $p_{ij}$, respectively, with $\rmE_{ji}=\rmE_{ij}$.
\par We may classify the double covers of $\Kum(\calA)$ that are induced by $(1,2)$-isogenies. A rational double cover between K3 surfaces is obtained from an \emph{even eight}: eight disjoint smooth rational curves whose sum is divisible by two in the N\'eron--Severi group. One takes the double cover branched along their sum and contracts the eight ramification curves. Mehran~\cite[Propositions~2.3, 4.2 and~4.6]{mehran-kummer-12} describes the covers induced by $(1,2)$-isogenies using even eights supported on the sixteen exceptional curves of $\Kum(\calA)$. There are thirty such even eights. We choose the fifteen that do not contain $\rmE_0$; for very general $\calA$, their covering Kummer surfaces are pairwise non-isomorphic. They are labelled by the nonzero two-torsion points $p_{ij}\in \calA[2]$, $1\le i<j\le6$, and can be expressed in the N\'eron--Severi group by
\begin{equation}
\label{eqn:MehranEE}
\Delta_{{ij}} = \sum_{\substack{p_{k\ell} \in \calA[2]\\e_2(p_{ij},p_{k\ell}) = -1}} \rmE_{k\ell} = \sum_{k \in \chave{1,\ldots, 6}\setminus \chave{i,j}}\prnt{\rmE_{ik} + \rmE_{jk}}.
\end{equation}
Moreover, Mehran proved that the rational double covers $\Kum(\calB)\dashrightarrow\Kum(\calA)$ with branch loci $\Delta_{ij}$ are precisely those induced by $(1,2)$-isogenies $\calB\to\calA$: for $0\ne p_{ij}\in\calA[2]$, set $\calB=(\calA/\langle p_{ij}\rangle)^\vee$.  Then the quotient map $q\colon\calA\to\calB^\vee=\calA/\langle p_{ij}\rangle$ gives the dual isogeny 
\[
p:=\phi_\Theta^{-1}\circ q^\vee\colon\calB\longrightarrow\calA
\]
with $p(\calB[2])=p_{ij}^\perp=\{p_{k\ell}\in\calA[2]:e_2(p_{ij}, p_{k\ell})=1\}$. The branch divisor of the induced cover $\Kum(\calB)\dashrightarrow\Kum(\calA)$ is exactly $\Delta_{ij}$.
\par For an indecomposable Richelot quotient $\calA'=\calA/K=\Jac(C')$, we use the analogous primed notation $p'_{ij}$, $\rmE'_{ij}$, $T'_i$, $T'_{ij6}$, and $\Delta'_{ij}$, relative to a chosen ordering of the Weierstrass points of $C'$.
\newpage
\subsection{Moduli of \texorpdfstring{genus-$2$}{genus-2} curves}
\label{ssec:g2curves}
\subsubsection{Two normal forms}\label{sssec:two normal forms}
Let $C$ be a smooth genus-$2$ curve in Rosenhain normal form
\begin{equation}
\label{Eq:Rosenhain}
 C_{\Ros}: \quad Y^2 = X\,Z  \big(X-Z\big)  \big( X- \lambda_1 Z\big)   \big( X- \lambda_2 Z\big)   \big( X- \lambda_3 Z\big) \;,
\end{equation} 
in weighted projective coordinates $[X:Y:Z]$ of weights $(1,3,1)$, with the hyperelliptic involution $\imath_{C_{\Ros}}\colon[X:Y:Z]\mapsto[X:-Y:Z]$. Here, the six values $\lambda_1, \lambda_2, \lambda_3, \lambda_4 := 1,  \lambda_5 := 0  $ and $\lambda_6 := \infty$ are called \emph{Rosenhain roots}. On $C_{\Ros}$, we have six Weierstrass points 
\[p_i: [X:Y:Z]=[\lambda_i:0:1] \quad \text{with} \quad 1 \le i \le 5 \quad \text{and} \quad p_6:  [X:Y:Z]=[1:0:0],\] 
which are assumed to be distinct.
The Rosenhain roots $(\lambda_1, \lambda_2, \lambda_3)$ in the Rosenhain normal form in Equation~\eqref{Eq:Rosenhain} serve as coordinates on the moduli space $\calM_2(2)$ of genus-$2$ curves with full level-two structure. Here, the full level-two structure is determined by an ordering of the six Weierstrass points. The quotient of $\calM_2(2)$ by this $S_6$ action gives the moduli space $\calM_2$ of genus-$2$ curves.
\par Any subgroup $G\subset S_6\cong\Sp_4(\FF_2)$ gives a factorisation
\[
 \calM_2(2)\longrightarrow\calM_2(2)/G\longrightarrow\calM_2
\]
and hence an intermediate moduli space describing a partial level-two structure on $\Jac(C_{\Ros})[2]$. In particular, the Sylow 2-subgroup \[G_2 = \langle (1,2,4,3), (5,6), (2,3)\rangle\] of $S_6$ defines the intermediate moduli space $\calM_2(2)/G_2$ as a degree $45$ cover of $\calM_2$.  To construct explicit moduli parameters for this partial structure, one first passes to a double cover ${\calM}_2^\sim(2)$ of $\calM_2(2)$ by adjoining a parameter $l$ such that $l^2 = \lambda_1\lambda_2\lambda_3\lambda_4$. We may then define the moduli parameters 
\begin{equation}\label{eq: Lambda}
\Lambda_i = \frac{\lambda_4\lambda_i+\lambda_j\lambda_k}{l} \quad \text{for} \quad \chave{i,j,k} = \chave{1,2,3}.
\end{equation}
The parameter $\Lambda_1$ distinguishes the partition $\{p_1,p_4\}\sqcup\{p_2,p_3\}$ of the four remaining Weierstrass points. This is the marking chosen in Remark~\ref{rem:choice}. The group $G_2$ stabilizes this partition and the complementary pair $\{p_5,p_6\}$. Thus $\calM_2(2)/G_2$ parametrizes a genus-$2$ Jacobian together with the subgroup $\langle p_{14},p_{23}\rangle$ and its  distinguished nonzero element $p_{56}$. The parameters $\Lambda_i$ are defined on the chosen marked double cover $\calM_2^\sim(2)$. The $G_2$-action lifts to $\calM_2^\sim(2)$: with $\lambda_4=1$, relabeling by a permutation $\pi$ of $\{1,2,3,4\}$ acts by
\[
 \lambda_i\longmapsto\frac{\lambda_{\pi(i)}}{\lambda_{\pi(4)}},
 \qquad l\longmapsto\frac{l}{\lambda_{\pi(4)}^2},
\]
and exchanging $p_5,p_6$ acts by $\lambda_i\mapsto\lambda_i^{-1}$ and $l\mapsto l^{-1}$. These lifts preserve $l^2=\lambda_1\lambda_2\lambda_3$ and commute with $l\mapsto-l$. Their quotient therefore gives a cover of $\calM_2(2)/G_2$ of generic degree $2$.
\par Another useful finite cover of $\calM_2$ parametrises genus-$2$ curves in the following normal form:
\begin{equation}\label{eq alternative C}
C_{\pqr}\colon \quad y^{2} ={}
x\left(x^{4}+q x^{2}+1\right)  -\frac12 x^{2}
\left((p+r)(x^{2}+1)+(p-r)(x^{2}-1)\right),
\end{equation}
where
\begin{equation}\label{eq alternative C pqr}
 q=\Lambda_1+\Lambda_2+\Lambda_3,\qquad
 p+r=\left(\prod_{i=1}^3(\Lambda_i+2)\right)^{1/2},\qquad
 p-r=\left(\prod_{i=1}^3(\Lambda_i-2)\right)^{1/2}.
\end{equation}
The model $C_{\pqr}$ does not specify a full level-two structure, but it has the same absolute Igusa invariants as $C_{\Ros}$ and is therefore isomorphic to it over $\CC$; see Remark~\ref{rmk: abc}. The parameters $(p,q,r)$ give a cover of $\calM_2$ of
generic degree $120$: 
there are $6\cdot5=30$ choices of the ordered Weierstrass points placed at $0,\infty$, and four choices of scale making the product of the other four branch coordinates equal to $1$.
\begin{remark}
\label{rmk: abc}
The Rosenhain roots parametrise the moduli of $\calA$.  They can be expressed \cite[Equation~(1.5)]{CMS-geometry-prym} in terms of the standard theta constants $\theta_1, \theta_2, \theta_3, \theta_4, \theta_8, \theta_{10}$  of $\calA$ in the following way: if we set
\[a := ({\theta_8/\theta_{10}})^2, \quad b:= ({\theta_1/\theta_2})^2, \quad c:= ({\theta_3/\theta_4})^2,\]
then the Rosenhain roots in Equation~\eqref{Eq:Rosenhain} are
\begin{equation}\label{eqn: relations between rosenhein and theta constants}
{\lambda}_1 = bc, \quad
{\lambda}_2 = ac, \quad
{\lambda}_3 = ab,
\end{equation}
and the moduli parameters for ${\calM}_2^\sim(2)$ are 
\[\Lambda_1 = a+a^{-1}, \quad \Lambda_2 = b+b^{-1}, \quad \Lambda_3 = c+c^{-1},\]
and $l = abc$.
Moreover, all expressions in Equation~\eqref{eq alternative C pqr} are rational in $\theta_8/\theta_{10}, \theta_1/\theta_2$ and $\theta_3/\theta_4$.
\end{remark} 
\subsubsection{Labelling of Richelot isogenies}
\label{subsubsect: Isogeneous moduli} 
The partitions of the six Weierstrass points of $C$ into three pairs correspond to the G\"opel subgroups of $\Jac(C)[2]$: the partition
\[
 \bigl\{\{p_i,p_j\},\{p_k,p_\ell\},\{p_m,p_n\}\bigr\}
\]
corresponds to $K=\{0,p_{ij},p_{k\ell},p_{mn}\}$. A fixed partition has $2^3\cdot3!=48$ compatible orderings, obtained by ordering its three pairs and the two points in each pair. We describe the corresponding partition on the Richelot-isogenous curve $C_K$.
\begin{definition}{\cite[Chapter~8]{Smith_2006}}
\label{def: quadratic splitting}
Let $C\colon y^2=f(x)$, where $f\in\CC[x]$ is squarefree of degree five or six. A \emph{quadratic splitting} is a factorisation $f=G_1G_2G_3$, with each $G_i$ of degree one or two, considered up to permutation and rescaling the factors by constants whose product is one. Write $G_i(x)=G_{i2}x^2+G_{i1}x+G_{i0}$ and set
\[
 \Delta=\det\begin{pmatrix}
 G_{12}&G_{11}&G_{10}\\
 G_{22}&G_{21}&G_{20}\\
 G_{32}&G_{31}&G_{30}
 \end{pmatrix}.
\]
Its sign depends on the ordering, but the condition $\Delta\ne0$ depends only on the splitting.
\end{definition}
\par We have:
\begin{theorem}{\cite[Section~8.4]{Smith_2006}}
\label{thm: CK and C}
Let $f=G_1G_2G_3$ be a quadratic splitting with $\Delta\ne0$. Set
\[
 H_i=\Delta^{-1}
 \bigl(G_{i+1}G_{i+2}'-G_{i+1}'G_{i+2}\bigr),
 \qquad i=1,2,3,
\]
where subscripts are read modulo three. Then $H_1H_2H_3$ is squarefree of degree five or six. Let $C_K$ be the smooth projective curve with affine equation
\[
 C_K\colon y^2=H_1(x)H_2(x)H_3(x).
\]
The closure in $C\times C_K$ of the correspondence
\[
R := \left\lbrace\big((x_1,y_1),(x_2,y_2)\big) \in C \times C_K \colon \quad 
    \begin{array}{l}
G_1(x_1)H_1(x_2) = -G_2(x_1)H_2(x_2), \\ y_1y_2 = G_1(x_1)H_1(x_2)(x_1-x_2)
    \end{array}\right\rbrace
    \]
induces a Richelot $(2,2)$-isogeny $\Psi_K\colon\Jac(C)\to\Jac(C_K)$ with kernel $K$ given by the three pairs of branch points of the splitting.
\end{theorem}
\begin{remark}
Let $\calM_{2,G}$ denote the moduli space of genus-$2$ curves with a G\"opel subgroup $G$ of their Jacobians. The forgetful maps have generic degrees three and fifteen in
\[
 \calM_2(2)/G_2\longrightarrow\calM_{2,G}\longrightarrow\calM_2.
\]
On the locus where the quotient by $G$ is indecomposable, Richelot duality defines a birational involution $(C,K)\mapsto(C_K,K')$, where $K'=\Psi_K(\Jac(C)[2])$.  Composed with the forgetful map, it gives the map $(C,K)\mapsto C_K$ generically of degree fifteen.
\end{remark}
Label the Weierstrass points corresponding to the zeros of the homogenised quadratics $G_1,G_2,G_3$ by $\{p_i,p_j\},\{p_k,p_\ell\},\{p_m,p_n\}$, respectively. Similarly, label those corresponding to $H_1,H_2,H_3$ by $\{p_i',p_j'\}$, $\{p_k',p_\ell'\}$, $\{p_m',p_n'\}$. A linear factor has a branch point at infinity.
\begin{proposition}
\label{prop: image of gopel group}
Using the notation above, we have
\[
 \Psi_K\bigl(\Jac(C)[2]\bigr)
 =\{0,p'_{ij},p'_{k\ell},p'_{mn}\}.
\]
In particular, this is the G\"opel subgroup in $\Jac{(C_K)}[2]$ determining the dual Richelot isogeny $\Jac(C_K) \rightarrow \Jac(C)$.
\end{proposition}
\begin{proof}
Let $R^\nu$ be the normalisation of the correspondence, let $\pi\colon R^\nu\to C$ and $\pi_K\colon R^\nu\to C_K$ be the induced projections, and set $\phi_K=(\pi_K)_*\pi^*$ on divisors; on degree~zero classes it induces $\Psi_K$. The correspondence gives
\[
 \phi_K(p_i)=\phi_K(p_j)=p_k'+p_\ell',\qquad
 \phi_K(p_k)=\phi_K(p_\ell)=p_i'+p_j'.
\]
A computation gives
\[
 \sum_{a=1}^3G_a(x_1)H_a(x_2)=-(x_1-x_2)^2,
\]
so that for a finite root $\lambda_m$ of $G_3$ we obtain 
\begin{equation}\label{eq: smith identity}
 G_1(\lambda_m)H_1(x_2)+G_2(\lambda_m)H_2(x_2)
 =-(\lambda_m-x_2)^2.
\end{equation}
Thus $\phi_K(p_m)$ is a hyperelliptic fibre divisor on $C_K$; the same holds for $p_n$, with homogenisation when the branch point is at infinity. If $h'$ denotes the hyperelliptic divisor class, then $[\phi_K(p_m)]=[\phi_K(p_n)]=h'=2[p'_r]$ for any Weierstrass point $p'_r$. For the induced map, we obtain
\[
 \Psi_K(p_{ik})=p'_{mn},\qquad
 \Psi_K(p_{im})=p'_{k\ell},\qquad
 \Psi_K(p_{km})=p'_{ij}.
\]
Finally, the restriction of $\Psi_K$ to $\Jac(C)[2]$ has kernel $K$ and therefore image of order $16/4=4$. The images give $K' = \{0, p_{ij}', p_{kl}', p_{mn}'\}$.
\end{proof}
The splitting determines the three pairs on $C_K$, but does not order the points within each pair. We choose compatible Rosenhain markings when comparing the Kummer models below.
\subsubsection{Explicit model using Rosenhain roots}
\label{ssec:explicit-rosenhain-models}
As explained above, the complete linear system $|2\Theta|$ embeds $\calA/\langle-\II\rangle$ as a quartic surface in $\PP^3$. An explicit quartic model in $\PP^3=\PP(z_1,z_2,z_3,z_4)$ is known as the Hudson quartic $\calZ_{\vec\zeta}$~\cite[Chapter~VIII, Section~53]{hudson} and is given by
\begin{equation}
\label{eq: Hudson quartic}
\begin{split}
\calZ_{\vec{\zeta}}\colon \qquad
&\zeta_{0} \big( z_{1}^{4} + z_{2}^{4} + z_{3}^{4} + z_{4}^{4} \big)
\;+\; 4\, \zeta_{4}\, z_{1} z_{2} z_{3} z_{4}\\
\;+&\; 2\, \zeta_{1} \big( z_{1}^{2} z_{2}^{2} + z_{3}^{2} z_{4}^{2} \big)
\;+\; 2\, \zeta_{2} \big( z_{1}^{2} z_{3}^{2} + z_{2}^{2} z_{4}^{2} \big)
\;+\; 2\, \zeta_{3} \big( z_{1}^{2} z_{4}^{2} + z_{2}^{2} z_{3}^{2} \big)=0.
\end{split}
\end{equation}
On the nondegenerate locus, the condition for the quartic to have 16 ordinary double points is:
\begin{equation}\label{eq Hudson quartic = Kummer}
\zeta_{0} \big( \zeta_{0}^{2} - \zeta_{1}^{2} - \zeta_{2}^{2} - \zeta_{3}^{2} + \zeta_{4}^{2} \big)
\;+\; 2\, \zeta_{1} \zeta_{2} \zeta_{3} =0 .
\end{equation}
Conversely, a nondegenerate Hudson quartic satisfying the Kummer condition represents the Kummer surface $\Kum(\calA)$ associated with a principally polarised abelian surface $\calA$. Moreover, if $C$ is in the Rosenhain normal form~\eqref{Eq:Rosenhain}, then the parameters $\zeta_0,\ldots,\zeta_4$ may be chosen as follows:
\begin{equation}
\label{eqn:quartic2genus2}
\begin{cases}
\zeta_{0} = 1, \\[6pt]
\zeta_{1} = \frac{ 1+\lambda_1} {1- \lambda_1}, \\[6pt]
\zeta_{2} = \frac{ \lambda_1 \lambda_2 + \lambda_1 \lambda_3 - 2 \lambda_2 \lambda_3 - 2 \lambda_1 + \lambda_2 + \lambda_3}
{ (1-\lambda_1) (\lambda_2 - \lambda_3) }, \\[6pt]
\zeta_{3} = \frac{ \lambda_2 + \lambda_3 }{ \lambda_2 - \lambda_3 }, \\[6pt]
\zeta_{4} = \frac{ 2( \lambda_1-\,\lambda_2 \lambda_3 ) }{ (\lambda_1 - 1) (\lambda_2 - \lambda_3) }.
\end{cases}
\end{equation}
Note that mapping $(z_3, z_4) \mapsto (i z_3, i z_4)$ yields
$(\zeta_0,\zeta_1,\zeta_2,\zeta_3,\zeta_4)
\mapsto(\zeta_0,\zeta_1,-\zeta_2,-\zeta_3,-\zeta_4)$,
which is also induced by
$(\lambda_1,\lambda_2,\lambda_3)\mapsto(\lambda_1,\lambda_3,\lambda_2)$.
\par Fix $K=\{p_0,p_{14},p_{23},p_{56}\}$ as in
Remark~\ref{rem:choice}, and assume that $\calA' = \calA/K$ is indecomposable. Write $C'$ for a genus-$2$ curve with $\Jac(C')\simeq\calA'$. When $C'$ is in the Rosenhain form 
\begin{equation}
\label{Eq:Rosenhain_dual}
 C'_{\Ros}: \quad Y^2 = X \, Z \big(X-Z\big)  \big( X- \lambda'_1 Z\big)  \big( X- \lambda'_2 Z \big) \big( X- \lambda'_3 Z \big) \;,
\end{equation} 
one can set $\lambda'_4 = 1, \lambda_5' = 0$, $\lambda_6' = \infty$, as well as $l'$ and $\Lambda_i'$ as in~\eqref{eq: Lambda}. For compatible choices of the Rosenhain markings and the square roots $l,l'$, the parameters satisfy the following involutive relations; compare~\cite[Proposition~3.11]{Clingher:2019aa}:
\begin{equation}
\label{relations_RosRoots}
\begin{aligned}
 \Lambda'_1&=-2\frac{2\Lambda_1-\Lambda_2-\Lambda_3}
                         {\Lambda_2-\Lambda_3},&
 \Lambda_1&=-2\frac{2\Lambda'_1-\Lambda'_2-\Lambda'_3}
                        {\Lambda'_2-\Lambda'_3},\\[4pt]
 \Lambda'_2-\Lambda'_1
 &=\frac{4(\Lambda_1-\Lambda_2)(\Lambda_1-\Lambda_3)}
          {(\Lambda_2-\Lambda_3)(\Lambda_1-2)},& \qquad
 \Lambda_2-\Lambda_1
 &=\frac{4(\Lambda'_1-\Lambda'_2)(\Lambda'_1-\Lambda'_3)}
          {(\Lambda'_2-\Lambda'_3)(\Lambda'_1-2)},\\[4pt]
 \Lambda'_3-\Lambda'_1
 &=\frac{4(\Lambda_1-\Lambda_2)(\Lambda_1-\Lambda_3)}
          {(\Lambda_2-\Lambda_3)(\Lambda_1+2)},&
 \Lambda_3-\Lambda_1
 &=\frac{4(\Lambda'_1-\Lambda'_2)(\Lambda'_1-\Lambda'_3)}
          {(\Lambda'_2-\Lambda'_3)(\Lambda'_1+2)}.
\end{aligned}
\end{equation}
In the explicit models below, parameters are taken sufficiently general that the displayed denominators are nonzero. Defining $p', q', r'$ by  Equation~\eqref{eq alternative C pqr} with $\Lambda_i$ replaced by $\Lambda_i'$ then gives a normal form $C_{pqr}'$ of $C'$.
\subsection{Barth's construction of \texorpdfstring{$(1,2)$-polarised}{(1,2)-polarised} Kummer surfaces}
\label{subsubsect:barth-construction}
In this section, we recall Barth's setup \cite{barth} of a $(1,2)$-polarised abelian surface $\calB$, its dual $\calB^\vee$, the associated Kummer surfaces of $\calB$ and $\calB^\vee$, and a family of distinguished curves on each of the four surfaces. We will keep the summary simple and will only display minimal formulas.
\par Consider an 
abelian surface $\calB$ that admits a line bundle $\calL$ defining a  polarisation of type $(1,2)$ on $\calB$. For some choice of origin on $\calB$, the  $8$-dimensional space of sections of the line bundle $\calL^{\otimes 2}$  splits into even and odd subspaces under the reflection about that origin:
\[
H^{0}(\calL^{\otimes 2}) = H^{+} \oplus H^{-} = \langle x_1, \ldots, x_6 \rangle \oplus \langle x_{7}, x_{8} \rangle.
\]
Here, $\calB$ is embedded in $\PP^7= \PP(x_1, \dots, x_8)$ by the sections $x_i$. 
Explicitly, $\calB$ can be described \cite[Equations~(2.10)]{barth} as the intersection of six quadrics $Q_1, \cdots, Q_6$ in $\PP^7$:
\begin{equation}\label{eq: 6 quadrics in P7}
\begin{aligned}
Q_{1} &= \beta_{1}(x_{1}^{2} + x_{2}^{2}) - \alpha_{1}(x_{3}^{2} + x_{4}^{2}) + \beta_{1}(x_{5}^{2} + x_{6}^{2}) + \alpha_{1}(x_{7}^{2} + x_{8}^{2}), \\[6pt]
Q_{2} &= -\alpha_{1}(x_{1}^{2} + x_{2}^{2}) + \beta_{1}(x_{3}^{2} + x_{4}^{2}) + \alpha_{1}(x_{5}^{2} + x_{6}^{2}) + \beta_{1}(x_{7}^{2} + x_{8}^{2}), \\[6pt]
Q_{3} &= \beta_{2}(x_{1}^{2} - x_{2}^{2}) - \alpha_{2}(x_{3}^{2} - x_{4}^{2}) + \beta_{2}(x_{5}^{2} - x_{6}^{2}) + \alpha_{2}(x_{7}^{2} - x_{8}^{2}), \\[6pt]
Q_{4} &= -\alpha_{2}(x_{1}^{2} - x_{2}^{2}) + \beta_{2}(x_{3}^{2} - x_{4}^{2}) + \alpha_{2}(x_{5}^{2} - x_{6}^{2}) + \beta_{2}(x_{7}^{2} - x_{8}^{2}), \\[6pt]
Q_{5} &= 2\big( \beta_{3} x_{1} x_{2} - \alpha_{3} x_{3} x_{4} + \beta_{3} x_{5} x_{6} + \alpha_{3} x_{7} x_{8} \big), \\[6pt]
Q_{6} &= 2\big( -\alpha_{3} x_{1} x_{2} + \beta_{3} x_{3} x_{4} + \alpha_{3} x_{5} x_{6} + \beta_{3} x_{7} x_{8} \big),
\end{aligned}
\end{equation}
where $\alpha_{1}, \dots, \alpha_{3}, \beta_{1}, \cdots, \beta_{3}$ are parameters satisfying:
\begin{equation}
\label{eqn:rel_thetas}
\, -\alpha_{1}^{2} \beta_{1}^{2} + \alpha_{2}^{2} \beta_{2}^{2} + \alpha_{3}^{2} \beta_{3}^{2} = 0, \;\;
-\alpha_{1}^{4} + \alpha_{2}^{4} + \alpha_{3}^{4} - \beta_{1}^{4} + \beta_{2}^{4} + \beta_{3}^{4} = 0
\,.\end{equation}

Quotienting $\calB$ by $-\II$ amounts to eliminating $x_7$ and $x_8$ from $Q_1, \cdots, Q_6$. This realises the singular quotient $\calB/\langle-\II\rangle$ as a complete intersection of three quadrics in $\PP^5=\PP(x_1,\ldots,x_6)$; its minimal resolution is $\Kum(\calB)$:
\begin{equation}\label{eq:three-quadrics-p5}
\begin{aligned}
Q_1' = x_3^2 - \frac{1}{4 \alpha_{1} \alpha_{2} \beta_{1} \beta_{2}} &\left[ (\alpha_{1} \beta_{2} + \alpha_{2} \beta_{1})(\alpha_{1} \alpha_{2} + \beta_{1} \beta_{2}) x_1^2  + (\alpha_{1} \alpha_{2} - \beta_{1} \beta_{2})(\alpha_{1} \beta_{2} - \alpha_{2} \beta_{1}) x_2^2 \right.\\
&\left. - (\alpha_{1} \beta_{2} + \alpha_{2} \beta_{1})(\alpha_{1} \alpha_{2} - \beta_{1} \beta_{2}) x_5^2 - (\alpha_{1} \alpha_{2} + \beta_{1} \beta_{2})(\alpha_{1} \beta_{2} - \alpha_{2} \beta_{1}) x_6^2 \right], \\
Q_2' = x_4^2 - \frac{1}{4 \alpha_{1} \alpha_{2} \beta_{1} \beta_{2}} &\left[ (\alpha_{1} \alpha_{2} - \beta_{1} \beta_{2})(\alpha_{1} \beta_{2} - \alpha_{2} \beta_{1}) x_1^2 + (\alpha_{1} \beta_{2} + \alpha_{2} \beta_{1})(\alpha_{1} \alpha_{2} + \beta_{1} \beta_{2}) x_2^2 \right.\\
&\left. - (\alpha_{1} \alpha_{2} + \beta_{1} \beta_{2})(\alpha_{1} \beta_{2} - \alpha_{2} \beta_{1}) x_5^2 - (\alpha_{1} \beta_{2} + \alpha_{2} \beta_{1})(\alpha_{1} \alpha_{2} - \beta_{1} \beta_{2}) x_6^2 \right], \\
Q_3' &= x_3 x_4 - \frac{(\alpha_{3}^2 + \beta_{3}^2)}{2 \alpha_{3} \beta_{3}} x_1 x_2 + \frac{(-\beta_{3} + \alpha_{3})(\beta_{3} + \alpha_{3})}{2 \alpha_{3} \beta_{3}} x_5 x_6.
\end{aligned}
\end{equation}
\par On the other hand, a model for $\Kum(\calB^\vee)$ is obtained from the five-dimensional linear system (the hypernet) $\sum_{i=1}^6z_iQ_i$ of quadrics in $\PP^7$, parametrised by $[z_1:\cdots:z_6]\in\PP^5$. The corresponding $8\times8$ matrix is block diagonal with four $2\times2$ blocks, and its determinant factors into four quadratic forms defining cones $\mathscr K_1,\ldots,\mathscr K_4$ in $\PP(z_1,\ldots,z_6)$, with
\[
 \mathscr K_1-\mathscr K_2-\mathscr K_3+\mathscr K_4=0.
\]
The intersection $\mathscr{K}_1 \cap \cdots\cap \mathscr{K}_4$ is the singular quotient $\calB^\vee/\langle-\II\rangle$; its minimal resolution is $\Kum(\calB^\vee)$.
\par
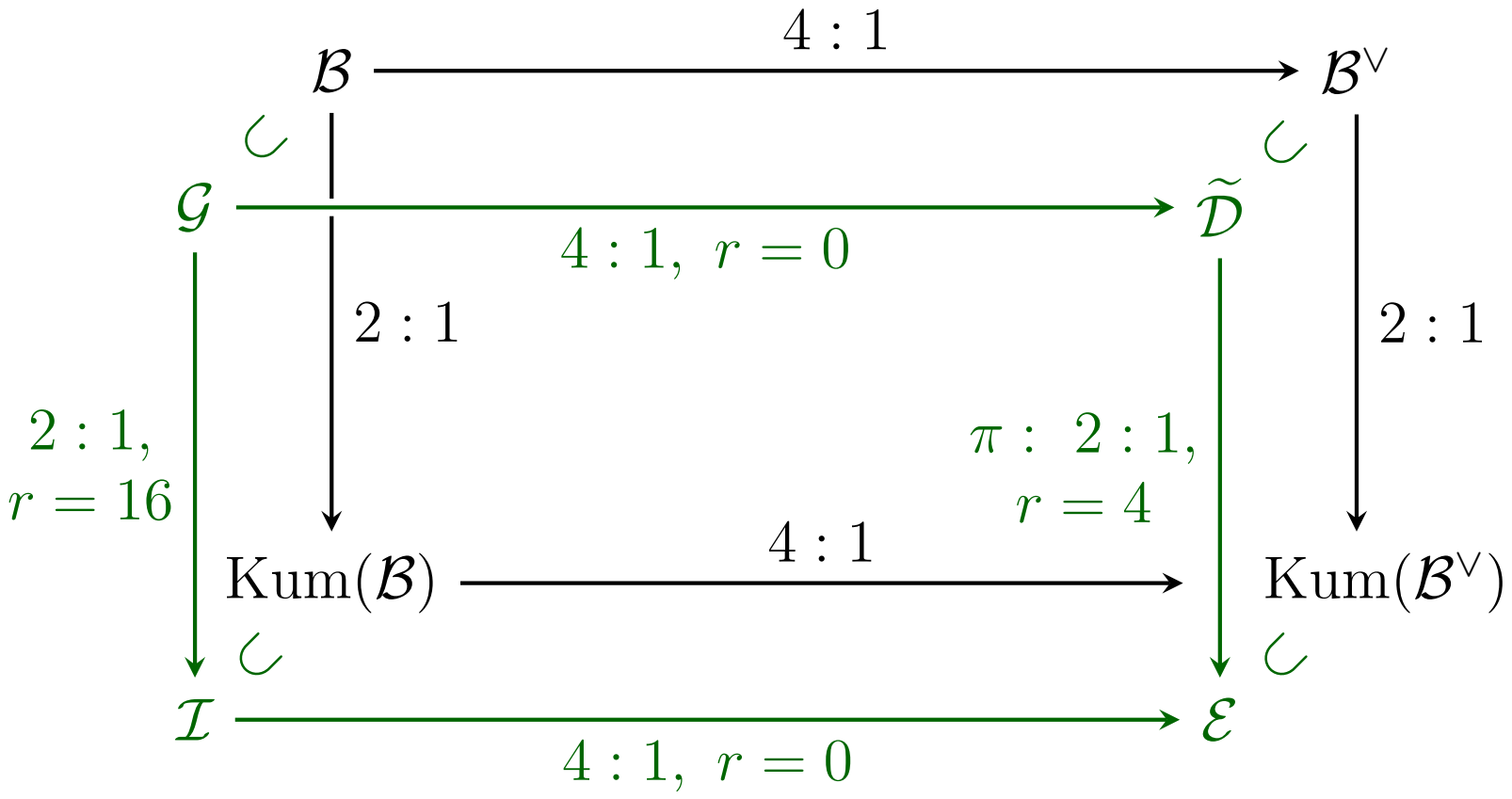
\begin{figure}[hbt!]
\centering
\scalebox{1}{
\begin{tikzpicture}[
scale=1.2,
    x=2cm,
    y=2cm,
    >=stealth,
    thick,
    front-arrow/.style={
        ->,
        preaction={draw=white, line width=3.5pt, -}
    },
    green-label/.style={
        text=green!40!black
    },
    green-arrow/.style={
        ->,
        draw=green!40!black
    },
    black-arrow/.style={
        ->,
        draw=black,
        preaction={draw=white, line width=3.5pt, -}
    }
]

\node[green-label] (Cs) at (0,  0)   {$\mathcal{G}$};
\node[green-label] (D)  at (3,  0)   {$\widetilde{\mathcal{D}}$};
\node[green-label] (I)  at (0, -1.5) {$\mathcal{I}$};
\node[green-label] (E)  at (3, -1.5) {$\mathcal{E}$};

\node (B)     at (0.4,  0.4) {$\mathcal{B}$};
\node (Bv)    at (3.4,  0.4) {$\mathcal{B}^\vee$};
\node (KumB)  at (0.4, -1.1) {$\mathrm{Kum}(\mathcal{B})$};
\node (KumBv) at (3.4, -1.1) {$\quad \mathrm{Kum}(\mathcal{B}^\vee)$};

\draw[->] (B) -- node[above] {$4:1$} (Bv);
\draw[->] (KumB) -- node[above] {$4:1$} (KumBv);
\draw[->] (B) -- node[right] {$2:1$} (KumB);
\draw[->] (Bv) -- node[right] {$2:1$} (KumBv);

\draw[front-arrow, green-arrow] (Cs) --
    node[below, green-label] {$4:1,\ r=0$} (D);

\draw[front-arrow, green-arrow] (I) --
    node[below, green-label] {$4:1,\ r=0$} (E);

\draw[front-arrow, green-arrow] (Cs) --
    node[left, align=center, green-label] {$2:1,$\\$r=16$} (I);

\draw[front-arrow, green-arrow] (D) --
    node[left, align=center, green-label] {$\pi:\ 2:1,$\\$r=4$} (E);

\path (Cs) -- node[sloped, green-label] {$\subset$} (B);
\path (D)  -- node[sloped, green-label] {$\subset\ $} (Bv);
\path (I)  -- node[sloped, green-label] {$\subset$} (KumB);
\path (E)  -- node[sloped, green-label] {$\subset$} (KumBv);

\end{tikzpicture}}
\caption{Barth's pencils on the two Kummer surfaces}
\label{fig:Barth_pencils}
\end{figure}

 The sections $x_7,x_8$ span the pencil
\begin{equation}\label{eq:Barth-genus-nine-pencil}
 G_{[\alpha:\beta]}=\{\alpha x_7-\beta x_8=0\}\cap\calB
 \quad\text{in }|2\calL|.
\end{equation}
Its base locus consists of the sixteen points of $\calB[2]$, and its general member is a smooth curve of genus nine. Each member is invariant under inversion and translation by $K_\calL$. The restriction of inversion to a general member has sixteen fixed points, so its quotient has genus one. The proper transforms of these quotients form the family $\calI$ on $\Kum(\calB)$. The polarisation isogeny $\phi_\calL\colon\calB\to\calB^\vee$ restricts to an \'etale map of degree four on a general member, giving a genus-$3$ curve $\widetilde D\subset\calB^\vee$. Inversion on $\calB^\vee$ restricts to an involution with four fixed points on $\widetilde D$, and its quotient has genus one. Taking proper transforms on $\Kum(\calB^\vee)$ gives the family $\calE$. These surfaces and families are summarised in Figure~\ref{fig:Barth_pencils}.
%

For a general member, write $\pi\colon\widetilde D\to E$ for the double cover and let $B$ be its branch divisor of degree four on $E$. For fixed $(E,B)$, there are four double covers of $E$ branched along $B$, each determined by a line bundle $L_{\widetilde D/E}\in\Pic^2(E)$ satisfying $L_{\widetilde D/E}^{\otimes2}\cong\calO_E(B)$. After passing to a base on which these choices are marked, they give four families of double covers.  Since \(\omega_E\cong\calO_E\), the canonical-bundle formula gives $\omega_{\widetilde D} \cong \pi^*(\omega_E\otimes L_{\widetilde D/E}) \cong \pi^*L_{\widetilde D/E}$, and so $\pi^*|L_{\widetilde D/E}|\subset|\omega_{\widetilde D}|$ is a canonical pencil.  In Barth's elliptic quartic model $E\subset\PP^3$, we have $\calO_E(B)\cong\calO_E(1)$. Its four square roots are cut out by the rulings of the four quadric cones in the pencil containing $E$. 
Three cones come from the nonzero restrictions of $\mathscr K_1,\mathscr K_2,\mathscr K_3$ to a ruling $\PP^3\subset\mathscr K_4$; the fourth is the \emph{absent cone}.
\begin{lemma} \label{lem absent cone}{\cite[Lemma~5.4]{barth}}
The ruling of the absent cone cuts out $|L_{\widetilde D/E}|$ on $E$.
\end{lemma}
The main theorem in \cite{barth} is then Haine's Theorem; see Theorem~\ref{thm: Heine}.
Barth's setup also gives the following relation between his parameters and the theta constants:
\begin{lemma}\label{eqn: relation Barth coefficients with Theta constants}
Suppose that $\calB\to\calA$ is a $(1,2)$-isogeny such that $\calA\simeq\Jac(C)$ for a smooth curve $C$ of genus $2$. Then the parameters $\alpha_{i}, \beta_{i}$ of $\calB$ can be expressed using the theta constants of $\calA$:
    \begin{equation}
\alpha_{1} = \theta_{1}, \quad
\beta_{1} = \theta_{2}, \quad
\alpha_{2} = \theta_{3}, \quad
\beta_{2} = \theta_{4}, \quad
\alpha_{3} = \theta_{8}, \quad
\beta_{3} = \theta_{10}.
\end{equation}
\end{lemma}
\begin{proof}
Eliminating $x_3,x_4,x_7,x_8$ from~\eqref{eq: 6 quadrics in P7} gives an image defined by a quartic equation in $\PP^3$, with Hudson coordinates $(z_1,z_2,z_3,z_4)=(x_1,x_5,x_2,x_6)$:  the coefficients $\zeta_1,\ldots, \zeta_4$ in Equation~\eqref{eq: Hudson quartic} are now expressed in terms of  $\alpha_{i}, \beta_{i}$. In terms of Equation~\eqref{eq:three-quadrics-p5}, this amounts to rearranging to express $x_3^2, x_3x_4, x_4^2$ in terms of $x_1,x_2,x_5,x_6$ and using the relation $x_3^2 x_4^2 = (x_3x_4)^2$. Comparing them with Equations~\eqref{eqn:quartic2genus2} and~\eqref{eqn: relations between rosenhein and theta constants}, we find the stated relations.
\end{proof}

Before we end this section, we summarize in Table~\ref{tab:notation} the different moduli parameters and the objects they parametrize. All of these parameters are related through the standard theta constants of $\calA$.
\begin{table}[ht]
  \centering
  \resizebox{1\textwidth}{!}{%
  \renewcommand{\arraystretch}{1.2}
\begin{tabularx}{\textwidth}{
    @{}
    >{\raggedright\arraybackslash}p{0.20\textwidth}
    >{\raggedright\arraybackslash}X
    >{\centering\arraybackslash}p{0.14\textwidth}
    @{}
}
\toprule
\textbf{Parameters}
&
\textbf{Associated geometric data}
&
\textbf{Equation}
\\
\midrule

$\lambda_1,\lambda_2,\lambda_3$
&
$C_{\Ros} \in \calM_2(2)$: smooth genus-$2$ curve with full level two structure.
&
\eqref{Eq:Rosenhain}
\\

\addlinespace

$\Lambda_1,\Lambda_2,\Lambda_3$
&
$(C_{\Ros},l)\in \calM_2^\sim(2)$  where
$l^2=\lambda_1\lambda_2\lambda_3$.
&
\eqref{eq: Lambda}
\\

\addlinespace

$p,q,r$
&
$C_{\pqr}$: a genus-$2$ model with two ordered Weierstrass points at $0,\infty$ and a choice of scale.
&\eqref{eq alternative C}
\\

\addlinespace

$\lambda'_1,\lambda'_2,\lambda'_3$
&
$C'_{\Ros} \in \calM_2(2)$: smooth genus-$2$ curve with full level two structure 
whose Jacobian is Richelot-isogenous to $\Jac(C_{\Ros})$.
&\eqref{Eq:Rosenhain_dual}
\\

\addlinespace

$\Lambda'_1,\Lambda'_2,\Lambda'_3$
&
$(C'_{\Ros},l') \in \calM_2^\sim(2)$ where
$(l')^2=\lambda'_1\lambda'_2\lambda'_3$.
&\eqref{relations_RosRoots}
\\
\addlinespace

$\kappa,\lambda,\mu$
&
Elliptic Kummer surfaces to be
introduced in Section~\ref{sect:web of 2 isogenies}.
&\eqref{eq: kappa lambda mu and Lambda'}
\\

\addlinespace

$\zeta_0,\ldots,\zeta_4$
&
$\Kum(\Jac(C))$: Hudson quartic 
& \eqref{eq: Hudson quartic}
\\

\addlinespace

$\alpha_i,\beta_i$
\newline $(1\leq i\leq 3)$
&
$\calB$: $(1,2)$-polarized abelian surface as an intersection of six quadrics in $\PP^7$.
&\eqref{eq: 6 quadrics in P7}
\\

\bottomrule
\end{tabularx}
}
  \caption{Notation in this paper}
  \label{tab:notation}
\end{table}
\section{Two-isogenies between elliptic Kummer surfaces}\label{sect:web of 2 isogenies}
We consider the desingularised Kummer surface of the Jacobian of a genus-$2$ curve $C$. We call $\Kum(\Jac C)$ \emph{generic} if $\Jac(C)$ has no extra endomorphisms. The abelian surface $\calA=\Jac(C)$ is generic if and only if $\calA'=\Jac(C')$ is generic.
To see this, note that $\End \calA$ is torsion-free for all abelian varieties and
that, by \cite[Proposition~1.2.6]{BL}, the rank of the endomorphism ring is an
isogeny invariant.  Since the only torsion-free ring of rank $1$ is ${\mathbb Z}$, the
claim follows.
We assume that $C$ and its Richelot-isogenous curve $C'$ have equations~\eqref{Eq:Rosenhain} and~\eqref{Eq:Rosenhain_dual}, respectively, and that the parameters $\Lambda_i$ and $\Lambda'_i$ are defined by~\eqref{eq: Lambda} and its primed analogue in Section~\ref{ssec:explicit-rosenhain-models}. As before, we fix the G\"opel groups
\[
 K=\{0,p_{14},p_{23},p_{56}\} \ < \ \calA[2],\qquad
 K'=\{0,p'_{14},p'_{23},p'_{56}\} \ < \ \calA'[2].
\]
\subsection{Elliptic fibrations on a Jacobian Kummer surface}
The Kummer surface $\Kum(\Jac{C})$ admits several inequivalent Jacobian elliptic fibrations and involutions. A Jacobian elliptic fibration is a morphism $\pi_\calX\colon\calX\to\PP^1$ whose general fibre is a smooth curve of genus one, together with a distinguished section $\sigma\colon\PP^1\to\calX$. We denote the Mordell--Weil group of sections of the fibration by $\MW(\calX, \pi_\calX)$. If a Jacobian elliptic fibration on a K3 surface admits a two-torsion section $\tau \in \MW(\calX, \pi_\calX)$, we write a Weierstrass model as
\begin{equation}
\label{eqn:WEQ2}
 Y^2 = X^3 + f(u) \, X^2 + g(u) \, X\,.
\end{equation} 
Here $u$ is an affine coordinate on the base $\PP^1$, $(X,Y)=(0,0)$ is the two-torsion section, and $f$ and $g$ are polynomials of degrees at most $4$ and $8$, respectively.
\par A \emph{Nikulin involution} is an involution of a K3 surface acting trivially on its holomorphic two-form; it has eight isolated fixed points. Translation by a nonzero two-torsion section of a Jacobian elliptic K3 surface gives such an involution, called a \emph{van Geemen--Sarti involution}. The minimal resolution of the quotient is its van Geemen--Sarti dual~\cite{vangeemen-sarti}.
\par Divisors supported on curves in the $16_6$-configuration can be used to construct the elliptic fibrations on $\Kum(\Jac C)$. The irreducible components of reducible fibres on this K3 surface are $(-2)$-curves; see~\cite{kodaira-cas}. All inequivalent Jacobian elliptic fibrations on $\Kum(\Jac C)$ were determined by Kumar \cite{kumar}. In particular, Kumar computed Weierstrass equations for all twenty-five fibrations occurring up to monodromy of the Weierstrass points of $C$ and analysed their reducible fibres and Mordell--Weil lattices.
\medskip
\par We recall three members of Kumar's list because they play an important role in the factorisation of Richelot isogenies: two occur on a generic $\Kum(\Jac C)$ and the third on $\Kum(\Jac C')$.
\subsubsection{First elliptic fibration}
\label{ssec:first_fib}
A generic Kummer surface $\Kum(\Jac C)$ admits a Jacobian elliptic fibration with the singular fibres $3 I_0^* + I_4+2 I_1$ and the Mordell--Weil group $\ZZ/2\ZZ$. A Weierstrass model is
\begin{equation}
\label{kummer_ell_upper_right}
\begin{split}
 y^2=\, x^3 & +2 \big(u^2-4\big) \Big( \big(2 \Lambda'_1 -\Lambda'_2 -\Lambda'_3\big)u +\big(2 \Lambda'_2\Lambda'_3 - \Lambda'_1\Lambda'_2-\Lambda'_1\Lambda'_3 \big) \Big)  x^2 \\
 & +\big(\Lambda'_2 -\Lambda'_3\big)^2 \big(u- \Lambda'_1\big)^2 \big(u^2-4\big)^2   x \,,
\end{split} 
\end{equation}
where $(x,y)$ are the affine coordinates of the elliptic fibre and $u$ is the affine coordinate of the base curve $\PP^1$. This is fibration~(4): after normalising Kumar's base coordinate $t$ by $v=-t/l$, the fractional linear transformation
\[
 v=\Lambda_1-
 \frac{4(\Lambda'_1-\Lambda'_2)(\Lambda'_1-\Lambda'_3)}
 {(\Lambda'_2-\Lambda'_3)(u-\Lambda'_1)}
\]
 identifies the positions of the singular fibres in our fibrations with those of Kumar's. A corresponding Weierstrass rescaling identifies the equations. Figure~\ref{fig:fib3} depicts the reducible fibres over various base points in the elliptic fibration on  $\Kum(\Jac C)$. We include the zero section and the torsion section as coloured line segments. We also indicate the rational components that correspond to various nodes and tropes on $\Kum(\Jac{C})$.
\begin{figure}[ht]
  \centering
  \resizebox{1\textwidth}{!}{%
  \begin{tikzpicture}[>=Stealth,scale=1.2]

\tikzstyle{pt}=[circle,draw,inner sep=1.2pt]

\def\tlineY{-1.5}
\def\legendY{0.2cm}

\coordinate (C1) at (1,0);
\coordinate (A1) at (0,0);
\coordinate (A2) at (1,0.8);
\coordinate (A3) at (2,0);
\coordinate (A4) at (1,-0.8);

\node[pt,label=above:$\rmE_{45}$] (p45) at (A1) {};
\node[pt,label=above:$\rmE_{34}$] (p35) at (A2) {};
\node[pt,label=above:$\rmE_{46}$] (p56) at (A3) {};
\node[pt] (p??) at (A4) {};
\node[pt,label={[xshift=-0.8mm, yshift=-2.5mm] right:$2T_4$}] (T5) at (C1) {};

\draw (T5) -- (p45);
\draw (T5) -- (p56);
\draw (T5) -- (p35);
\draw (T5) -- (p??);
\draw[blue, thick] ($(p45)+(-0.1,-0.1)$) -- ($(p45)+(0.1,0.1)$); 
\draw[red, thick] ($(p56)+(-0.1,-0.1)$) -- ($(p56)+(0.1,0.1)$);  

\begin{scope}[xshift=3cm]
\coordinate (C2) at (1,0);
\coordinate (A1) at (0,0);
\coordinate (A2) at (1,0.8);
\coordinate (A3) at (2,0);
\coordinate (A4) at (1,-0.8);

\node[pt,label=above:$\rmE_{15}$] (p14) at (A1) {};
\node[pt,label=above:$\rmE_{13}$] (p13) at (A2) {};
\node[pt,label=above:$\rmE_{16}$] (p16) at (A3) {};
\node[pt] (p??) at (A4) {};
\node[pt,label={[xshift=-0.8mm, yshift=-2.5mm] right:$2T_1$}] (T1) at (C2) {};

\draw (T1) -- (p14);
\draw (T1) -- (p16);
\draw (T1) -- (p13);
\draw (T1) -- (p??);
\draw[blue, thick] ($(p14)+(-0.1,-0.1)$) -- ($(p14)+(0.1,0.1)$);
\draw[red, thick] ($(p16)+(-0.1,-0.1)$) -- ($(p16)+(0.1,0.1)$);
\end{scope}

\begin{scope}[xshift=6cm]
\coordinate (C3) at (1,0);
\coordinate (A1) at (0,0);
\coordinate (A2) at (1,0.8);
\coordinate (A3) at (2,0);
\coordinate (A4) at (1,-0.8);

\node[pt,label=above:$\rmE_{25}$] (p24) at (A1) {};
\node[pt,label=above:$\rmE_{23}$] (p23) at (A2) {};
\node[pt,label=above:$\rmE_{26}$] (p26) at (A3) {};
\node[pt] (p??) at (A4) {};
\node[pt,label={[xshift=-0.8mm, yshift=-2.5mm] right:$2T_2$}] (T2) at (C3) {};

\draw (T2) -- (p24);
\draw (T2) -- (p26);
\draw (T2) -- (p23);
\draw (T2) -- (p??);
\draw[blue, thick] ($(p24)+(-0.1,-0.1)$) -- ($(p24)+(0.1,0.1)$);
\draw[red, thick] ($(p26)+(-0.1,-0.1)$) -- ($(p26)+(0.1,0.1)$);
\end{scope}

\begin{scope}[xshift=9.5cm,yshift=-0.5cm]
\coordinate (C4) at (0.5,0.5);
\node[pt,label=left:$\rmE_{35}$] (p34) at (0,1) {};
\node[pt,label=right:$T_{356}$] (T346) at (1,1) {};
\node[pt,label=right:$\rmE_{36}$] (p36) at (1,0) {};
\node[pt] (T???) at (0,0) {};

\draw (p36) -- (T346) -- (p34) -- (T???) -- (p36);
\draw[blue, thick] ($(p34)+(-0.1,-0.1)$) -- ($(p34)+(0.1,0.1)$);
\draw[red, thick] ($(p36)+(-0.1,-0.1)$) -- ($(p36)+(0.1,0.1)$);
\end{scope}

\draw[thick] (0,\tlineY) -- (13,\tlineY);
\node[above] at (13,\tlineY) {$u$-line};

\foreach \x/\label/\fiber in {
  1/{$u\!=\!-2$}/{$I_0^*$},
  4/{$u\!=\!2$}/{$I_0^*$},
  7/{$u\!=\!\infty$}/{$I_0^*$}
} {
  \draw[dashed] (\x,-0.9) -- (\x,\tlineY);
  \node[below] at (\x,\tlineY) {\label};
  \node[right,xshift=-1pt,yshift=6pt] at (\x,\tlineY) {\fiber}; 
}

\foreach \x/\label/\fiber in {
  10/{$u\!=\!\Lambda'_1$}/{$I_4$}
} {
  \draw[dashed] (\x,-0.6) -- (\x,\tlineY);
  \node[below] at (\x,\tlineY) {\label};
  \node[right,xshift=-1pt,yshift=6pt] at (\x,\tlineY) {\fiber}; 
}

\begin{scope}[xshift=12cm,yshift=\legendY]
\draw[red, thick] (0,0) -- (0.4,0); 
\node[right] at (0.5,0) {$T_6$};

\draw[blue, thick] (0,-0.5) -- (0.4,-0.5); 
\node[right] at (0.5,-0.5) {$T_5$};
\end{scope}

\end{tikzpicture}}
  \caption{Fibration on $\Kum(\Jac{C})$ with $3 I_0^* + I_4 + 2 I_1$ and torsion $\ZZ/2\ZZ$ }
  \label{fig:fib3}
\end{figure}
\subsubsection{Second elliptic fibration}
\label{ssec:second_fib}
A generic Kummer surface $\Kum(\Jac C)$ also admits a Jacobian elliptic fibration with the singular fibres $4 I_4 + 8 I_1$  and the Mordell--Weil group $\ZZ/2\ZZ \oplus \langle 1 \rangle^{\oplus 3}$. A Weierstrass model is
\begin{equation}\label{kummer_ell_upper_left}
    y^2=\, x\prnt{x^2 +2p_2(s^2)x +p_2^2(s^2)-4p_1(s^2)} \,,
\end{equation}
where $(x,y)$ are the affine coordinates of the elliptic fibre, $s$ is the affine coordinate of the base curve $\PP^1$, and we substitute $t = s^2$ in
\begin{align*}
    p_1(t) &= (\Lambda'_1-\Lambda'_2)(\Lambda'_1-\Lambda'_3)(t^2-t\Lambda'_2+1)(t^2-t\Lambda'_3+1),\\
    p_2(t) &= (2\Lambda'_1-\Lambda'_2-\Lambda'_3)t^2-(\Lambda'_1(\Lambda'_2+\Lambda'_3)-2\Lambda'_2\Lambda'_3)t+(2\Lambda'_1-\Lambda'_2-\Lambda'_3).
\end{align*}
We can identify the fibration with fibration~(7) in \cite[Section~10]{kumar}. 
Define the \emph{cross-ratio} as $[a,b;c,d]=(a-c)(b-d)/((a-d)(b-c))$ with the usual limiting convention at infinity.
In the coordinate $s$, the four $I_4$ fibres occur at
\[
 s^4-\Lambda'_1s^2+1=0.
\]
Choosing a root $r$, we may denote their positions by $s=r,-r,r^{-1},-r^{-1}$ where $r$ satisfies $r^4-\Lambda'_1r^2+1=0$. The equality of the cross-ratios 
\[
 [r,-r;r^{-1},-r^{-1}]
 =\frac{\Lambda'_1-2}{\Lambda'_1+2}
 =\frac{\Lambda_1-\Lambda_3}{\Lambda_1-\Lambda_2}
 =[\lambda_1,1;\lambda_3,\lambda_2]
\]
implies that putting
\[
 T=\frac{(s-r)+\lambda_1d(s+r)}{(s-r)+d(s+r)},
 \qquad
 d=\frac{1-r^2}{1+r^2}\,
       \frac{1-\lambda_3}{\lambda_3-\lambda_1}
\]
sends these fibre positions to $T=\lambda_1,1,\lambda_3,\lambda_2$, respectively. Together with a Weierstrass rescaling, this identifies the model with Kumar's equation.  Figure~\ref{fig:fib5} depicts the reducible fibres and the zero and torsion sections that are present in the elliptic fibration. The Mordell--Weil lattice is $\langle1\rangle^{\oplus3}$ by the computation for fibration~(7) in~\cite[Section~10]{kumar}. 
\begin{figure}[ht]
  \centering
  \resizebox{1\textwidth}{!}{%
    \begin{tikzpicture}[>=Stealth, scale=1.2]
\tikzset{pt/.style={circle,draw,inner sep=1.2pt}}

\def\s{1.2}
\def\slineY{-1.4}
\def\legendY{0.8cm}

\newcommand{\drawsquare}[7]{
  \begin{scope}[xshift=#1cm]
    \coordinate (TL) at (0,\s);
    \coordinate (TR) at (\s,\s);
    \coordinate (BL) at (0,0);
    \coordinate (BR) at (\s,0);

    \node[pt,label=above:{#2}] at (TL) {};
    \node[pt,label=above:{#3}] at (TR) {};
    \node[pt,label=below:{#4}] at (BL) {};
    \node[pt,label=below:{#5}] at (BR) {};

    \draw (TL) -- (TR) -- (BR) -- (BL) -- cycle;

    \draw[dashed] (\s/2,-0.1) -- (\s/2,\slineY);

    \draw[blue,thick]
      ($(TR)+(-0.1,-0.1)$) -- ($(TR)+(0.1,0.1)$);
    \draw[red,thick]
      ($(BL)+(-0.1,-0.1)$) -- ($(BL)+(0.1,0.1)$);

    \node[below] at (\s/2,\slineY) {#6};
    \node[above] at (\s/2+0.2,\slineY) {#7};
  \end{scope}
}

\draw[thick] (0,\slineY) -- (13,\slineY);
\node[above] at (13,\slineY) {$s$-line};

\drawsquare{0.5}
  {$T_{156}$}
  {$\rmE_{15}$}
  {$\rmE_{16}$}
  {$T_1$}
  {$s=r$}
  {$I_4$}

\drawsquare{3.5}
  {$T_{256}$}
  {$\rmE_{25}$}
  {$\rmE_{26}$}
  {$T_2$}
  {$s=-r$}
  {$I_4$}

\drawsquare{6.5}
  {$T_{356}$}
  {$\rmE_{35}$}
  {$\rmE_{36}$}
  {$T_3$}
  {$s=r^{-1}$}
  {$I_4$}

\drawsquare{9.5}
  {$T_{456}$}
  {$\rmE_{45}$}
  {$\rmE_{46}$}
  {$T_4$}
  {$s=-r^{-1}$}
  {$I_4$}

\begin{scope}[xshift=12cm,yshift=\legendY]
  \draw[red,thick] (0,0) -- (0.4,0);
  \node[right] at (0.5,0) {$T_6$};

  \draw[blue,thick] (0,-0.5) -- (0.4,-0.5);
  \node[right] at (0.5,-0.5) {$T_5$};
\end{scope}

\end{tikzpicture}}
  \caption{Fibration on $\Kum(\Jac{C})$ with $4 I_4 + 8 I_1$ and torsion $\ZZ/2\ZZ$ }
\label{fig:fib5}
\end{figure}
\subsubsection{Third elliptic fibration}
\label{ssec:third_fib}
We now replace $C$ by its isogenous curve $C'$.
A generic Kummer surface $\Kum(\Jac C')$ admits a Jacobian elliptic fibration with the singular fibres $2 I_0^* + 6 I_2$ and the Mordell--Weil group $(\ZZ/2\ZZ)^2 \oplus \langle 1 \rangle$. A Weierstrass model is 
\begin{equation}
\label{kummer_middle_ell_p_W}
\begin{split}
Y^2  = X  \big( X-  t \left( t^2 - t \, \Lambda'_3  +1 \right)   \left( \Lambda'_1-\Lambda'_2 \right) \big) \, \big( X- t\left( t^2 - t \, \Lambda'_2  +1 \right)    \left( \Lambda'_1-\Lambda'_3 \right) \big) \,
\end{split}
\end{equation}
where $(X,Y)$ are the affine coordinates of the elliptic fibre and $t$ is the affine coordinate of the base curve $\PP^1$. This is elliptic fibration~(1) in \cite{kumar}. In this coordinate, its six $I_2$ fibres lie at $t=\tfrac{\lambda'_i}{l'}$ and $t=\frac{\lambda'_j\lambda'_k}{l'}$ for $\{i,j,k\}=\{1,2,3\}$ since $t^2-\Lambda'_it+1=(t-\lambda'_i/l')(t-\lambda'_j\lambda'_k/l')$. Figure~\ref{fig:fib6} depicts the reducible fibres, the zero and torsion sections that are present in the elliptic fibration. The Mordell--Weil lattice is $\langle1\rangle$ by the computation for fibration~(1) in~\cite[Section~4]{kumar}.
\begin{figure}[hbt!]
  \centering
  \resizebox{1\textwidth}{!}{%
    \begin{tikzpicture}[>=Stealth,scale=1.2]

\tikzstyle{pt}=[circle,draw,inner sep=1.2pt]

\def\tlineY{-1.5}
\def\legendY{0.6cm}
\def\s{1.2}

\coordinate (C) at (1,0);
\coordinate (L) at (0,0);
\coordinate (T) at (1,0.8);
\coordinate (R) at (2,0);
\coordinate (B) at (1,-0.8);

\node[pt,label=above:$\rmE'_{35}$] (p34) at (L) {};
\node[pt,label=above:$\rmE'_{25}$] (p24) at (T) {};
\node[pt,label=above:$\rmE'_{15}$] (p14) at (R) {};
\node[pt,label=left:$\rmE'_{45}$] (p45) at (B) {};
\node[pt,label={[xshift=-0.8mm, yshift=-2.5mm] right:$2 T'_5$}] (T4) at (C) {};

\draw (C) -- (L);
\draw (C) -- (R);
\draw (C) -- (T);
\draw (C) -- (B);

\draw[orange, thick] ($(L)+(-0.1,-0.1)$) -- ($(L)+(0.1,0.1)$); 
\draw[green, thick] ($(T)+(-0.1,-0.1)$) -- ($(T)+(0.1,0.1)$); 
\draw[blue, thick] ($(R)+(-0.1,-0.1)$) -- ($(R)+(0.1,0.1)$);  
\draw[red, thick] ($(B)+(-0.1,-0.1)$) -- ($(B)+(0.1,0.1)$);  

\begin{scope}[xshift=2.75cm]
\coordinate (C) at (1,0);
\coordinate (L) at (0,0);
\coordinate (T) at (1,0.8);
\coordinate (R) at (2,0);
\coordinate (B) at (1,-0.8);

\node[pt,label=above:$\rmE'_{36}$] (p36) at (L) {};
\node[pt,label=above:$\rmE'_{26}$] (p26) at (T) {};
\node[pt,label=above:$\rmE'_{16}$] (p16) at (R) {};
\node[pt,label=left:$\rmE'_{46}$] (p56) at (B) {};
\node[pt,label={[xshift=-0.8mm, yshift=-2.5mm] right:$2 T'_6$}] (T6) at (C) {};

\draw (C) -- (L);
\draw (C) -- (R);
\draw (C) -- (T);
\draw (C) -- (B);

\draw[orange, thick] ($(L)+(-0.1,-0.1)$) -- ($(L)+(0.1,0.1)$); 
\draw[green, thick] ($(T)+(-0.1,-0.1)$) -- ($(T)+(0.1,0.1)$); 
\draw[blue, thick] ($(R)+(-0.1,-0.1)$) -- ($(R)+(0.1,0.1)$);  
\draw[red, thick] ($(B)+(-0.1,-0.1)$) -- ($(B)+(0.1,0.1)$);  
\end{scope}

\foreach \x/\label/\fiber in {
  1/{$t\!=\!0$}/{$I_0^*$},
  3.75/{$t\!=\!\infty$}/{$I_0^*$}
} {
  \draw[dashed] (\x,-0.9) -- (\x,\tlineY);
  \node[below] at (\x,\tlineY) {\label};
  \node[right,xshift=-1pt,yshift=6pt] at (\x,\tlineY) {\fiber}; 
}

\begin{scope}[xshift=5.75cm]
     \coordinate (T) at (0,0.6);
     \coordinate (B) at (0,0.6-\s);

    \node[pt,label=above :$\rmE'_{14}$] at (T) {};
   \node[pt] at (B) {};
    
     \draw[double distance=1pt] (T) -- (B);

    \draw[dashed] (B) -- ++(0,-.9);
    
    \draw[blue, thick] ($(T)+(-0.1,-0.1)$) -- ($(T)+(0.1,0.1)$);
    \draw[red, thick] ($(T)+(-0.1, 0.1)$) -- ($(T)+(0.1,-0.1)$);
    \draw[green, thick] ($(B)+(-0.1,-0.1)$) -- ($(B)+(0.1,0.1)$);
    \draw[orange, thick] ($(B)+(-0.1,0.1)$) -- ($(B)+(0.1,-0.1)$);

    \node[above] at (+0.2, \tlineY) {$I_2$};
    \node[below] at (0, \tlineY) {$t=\frac{\lambda'_1}{l'},$};
\end{scope}

\begin{scope}[xshift=6.75cm]
     \coordinate (T) at (0,0.6);
     \coordinate (B) at (0,0.6-\s);

    \node[pt,label=above :$\rmE'_{23}$] at (T) {};
    \node[pt] at (B) {};
    
     \draw[double distance=1pt] (T) -- (B);

    \draw[dashed] (B) -- ++(0,-.9);
    
    \draw[blue, thick] ($(B)+(-0.1,-0.1)$) -- ($(B)+(0.1,0.1)$);
    \draw[red, thick] ($(B)+(-0.1, 0.1)$) -- ($(B)+(0.1,-0.1)$);
    \draw[green, thick] ($(T)+(-0.1,-0.1)$) -- ($(T)+(0.1,0.1)$);
    \draw[orange, thick] ($(T)+(-0.1,0.1)$) -- ($(T)+(0.1,-0.1)$);

    \node[above] at (+0.2, \tlineY) {$I_2$};
    \node[below] at (0, \tlineY) {$\frac{\lambda'_2\lambda'_3}{l'}$};
\end{scope}

\begin{scope}[xshift=8cm]
     \coordinate (T) at (0,0.6);
     \coordinate (B) at (0,0.6-\s);

    \node[pt,label=above :$\rmE'_{24}$] at (T) {};
    \node[pt] at (B) {};
    
     \draw[double distance=1pt] (T) -- (B);

    \draw[dashed] (B) -- ++(0,-.9);
    
    \draw[blue, thick] ($(B)+(-0.1,-0.1)$) -- ($(B)+(0.1,0.1)$);
    \draw[red, thick] ($(T)+(-0.1, 0.1)$) -- ($(T)+(0.1,-0.1)$);
    \draw[green, thick] ($(T)+(-0.1,-0.1)$) -- ($(T)+(0.1,0.1)$);
    \draw[orange, thick] ($(B)+(-0.1,0.1)$) -- ($(B)+(0.1,-0.1)$);

    \node[above] at (+0.2, \tlineY) {$I_2$};
    \node[below] at (0, \tlineY) {$t=\frac{\lambda'_2}{l'},$};
\end{scope}

\begin{scope}[xshift=9cm]
     \coordinate (T) at (0,0.6);
     \coordinate (B) at (0,0.6-\s);

    \node[pt,label=above :$\rmE'_{13}$] at (T) {};
    \node[pt] at (B) {};
    
     \draw[double distance=1pt] (T) -- (B);

    \draw[dashed] (B) -- ++(0,-.9);
    
    \draw[blue, thick] ($(T)+(-0.1,-0.1)$) -- ($(T)+(0.1,0.1)$);
    \draw[red, thick] ($(B)+(-0.1, 0.1)$) -- ($(B)+(0.1,-0.1)$);
    \draw[green, thick] ($(B)+(-0.1,-0.1)$) -- ($(B)+(0.1,0.1)$);
    \draw[orange, thick] ($(T)+(-0.1,0.1)$) -- ($(T)+(0.1,-0.1)$);

    \node[above] at (+0.2, \tlineY) {$I_2$};
    \node[below] at (0, \tlineY) {$\frac{\lambda'_1\lambda'_3}{l'}$};
\end{scope}

\begin{scope}[xshift=10.25cm]
     \coordinate (T) at (0,0.6);
     \coordinate (B) at (0,0.6-\s);

    \node[pt,label=above :$\rmE'_{34}$] at (T) {};
    \node[pt] at (B) {};
    
     \draw[double distance=1pt] (T) -- (B);

    \draw[dashed] (B) -- ++(0,-.9);
    
    \draw[blue, thick] ($(B)+(-0.1,-0.1)$) -- ($(B)+(0.1,0.1)$);
    \draw[red, thick] ($(T)+(-0.1, 0.1)$) -- ($(T)+(0.1,-0.1)$);
    \draw[orange, thick] ($(T)+(-0.1,-0.1)$) -- ($(T)+(0.1,0.1)$);
    \draw[green, thick] ($(B)+(-0.1,0.1)$) -- ($(B)+(0.1,-0.1)$);

    \node[above] at (+0.2, \tlineY) {$I_2$};
    \node[below] at (0, \tlineY) {$t=\frac{\lambda'_3}{l'},$};
\end{scope}

\begin{scope}[xshift=11.25cm]
     \coordinate (T) at (0,0.6);
     \coordinate (B) at (0,0.6-\s);

    \node[pt,label=above :$\rmE'_{12}$] at (T) {};
    \node[pt] at (B) {};
    
     \draw[double distance=1pt] (T) -- (B);

    \draw[dashed] (B) -- ++(0,-.9);
    
    \draw[blue, thick] ($(T)+(-0.1,-0.1)$) -- ($(T)+(0.1,0.1)$);
    \draw[red, thick] ($(B)+(-0.1, 0.1)$) -- ($(B)+(0.1,-0.1)$);
    \draw[orange, thick] ($(B)+(-0.1,-0.1)$) -- ($(B)+(0.1,0.1)$);
    \draw[green, thick] ($(T)+(-0.1,0.1)$) -- ($(T)+(0.1,-0.1)$);

    \node[above] at (+0.2, \tlineY) {$I_2$};
    \node[below] at (0, \tlineY) {$\frac{\lambda'_1\lambda'_2}{l'}$};
\end{scope}

\draw[thick] (0,\tlineY) -- (13,\tlineY);
\node[above] at (13,\tlineY) {$t$-line};

\begin{scope}[xshift=12cm,yshift=\legendY]
\draw[red, thick] (0,0) -- (0.4,0); 
\node[right] at (0.5,0) {$T'_4$};

\draw[orange, thick] (0,-0.4) -- (0.4,-0.4); 
\node[right] at (0.5,-0.4) {$T'_3$};

\draw[green, thick] (0,-0.8) -- (0.4,-0.8); 
\node[right] at (0.5,-0.8) {$T'_2$};

\draw[blue, thick] (0,-1.2) -- (0.4,-1.2); 
\node[right] at (0.5,-1.2) {$T'_1$};
\end{scope}

\end{tikzpicture}}
  \caption{Fibration on $\Kum(\Jac{C'})$ with $2 I_0^*+6 I_2$ and torsion $(\ZZ/2\ZZ)^2$}
  \label{fig:fib6}
\end{figure}

\begin{remark}\label{rmk: double-sextic model}
    The fibration carries a useful sysmmetric double-sextic model over $\PP^2=\PP(z_1,z_2,z_3)$.  On the symmetric square of $C'$, let
\[
 z_1=Z^{(1)}Z^{(2)},\qquad
 z_2=X^{(1)}Z^{(2)}+X^{(2)}Z^{(1)},\qquad
 z_3=X^{(1)}X^{(2)},\qquad
 \widetilde z_4=Y^{(1)}Y^{(2)}.
\]
The quotient by the diagonal hyperelliptic involution is birational to the Shioda sextic
\begin{equation}\label{kummer_middle}
 \widetilde z_4^2=z_1z_3(z_1-z_2+z_3)
 \prod_{i=1}^3\bigl((\lambda'_i)^2z_1-\lambda'_iz_2+z_3\bigr)
\end{equation}
in $\PP(1,1,1,3)$ \cite{CAG}. Equation~\eqref{kummer_middle} defines a double cover of $\PP^2 \ni [z_1:z_2:z_3]$ branched along  the images of the six tropes $T'_1, \dots, T'_3$ and $T'_4, \dots, T'_6$ given by\[
    T'_i:(\lambda'_i)^2 \, z_1  -  \lambda'_i \, z_2 +  z_3 =0 \; \text{with $1\le i \le 3$}, \quad \text{and} \quad  T_4': z_1-z_2+z_3=0,\quad T_5': z_3=0,\quad T_6': z_1=0, 
 \]
 which are tangent to the common conic $C_2: z_2^2 - 4 \, z_1 z_3=0$. 
\end{remark}

\subsection{Web of nine elliptic K3 surfaces}
\begin{figure}[hbt!]
\centering
\begin{tikzpicture}[
    >=Stealth
]
\node (k33) at (0,4) {$\calK_{33}$};
\node (k23) at (4,4) {$\calK_{23}$};
\node (k13) at (8,4) {$\calK_{13}$};

\node (k32) at (0,2) {$\calK_{32}$};
\node (k22) at (4,2) {$\calK_{22}$};
\node (k12) at (8,2) {$\calK_{12}$};

\node (k31) at (0,0) {$\calK_{31}$};
\node (k21) at (4,0) {$\calK_{21}$};
\node (k11) at (8,0) {$\calK_{11}$};

\draw[->] (k33) -- (k23);
\draw[->] (k23) -- (k13);

\draw[->] (k32) -- (k22);
\draw[->] (k22) -- (k12);

\draw[->] (k31) -- (k21);
\draw[->] (k21) -- (k11);

\draw[->] (k33) -- (k32);
\draw[->] (k32) -- (k31);

\draw[->] (k23) -- (k22);
\draw[->] (k22) -- (k21);

\draw[->] (k13) -- (k12);
\draw[->] (k12) -- (k11);

\node[red] (p1) at (9.5,4) {$\PP^1_{\xi}$};
\node[red] (p2) at (9.5,2) {$\PP^1_{\zeta}$};
\node[red] (p3) at (9.5,0) {$\PP^1_{\chi}$};

\draw[red,->,thick] (p1) -- (p2);
\draw[red,->,thick] (p2) -- (p3);

    \node[red] (q1) at (0,-1.2) {$\PP^1_{s}$};
\node[red] (q2) at (4,-1.2) {$\PP^1_{t}$};
\node[red] (q3) at (8,-1.2) {$\PP^1_{u}$};

\draw[red,->,thick] (q1) -- (q2);
\draw[red,->,thick] (q2) -- (q3);
\end{tikzpicture}
\caption{The web of double-quadric K3 surfaces; the red labels indicate the two rulings}
\label{fig:nine-surface-web}
\end{figure}
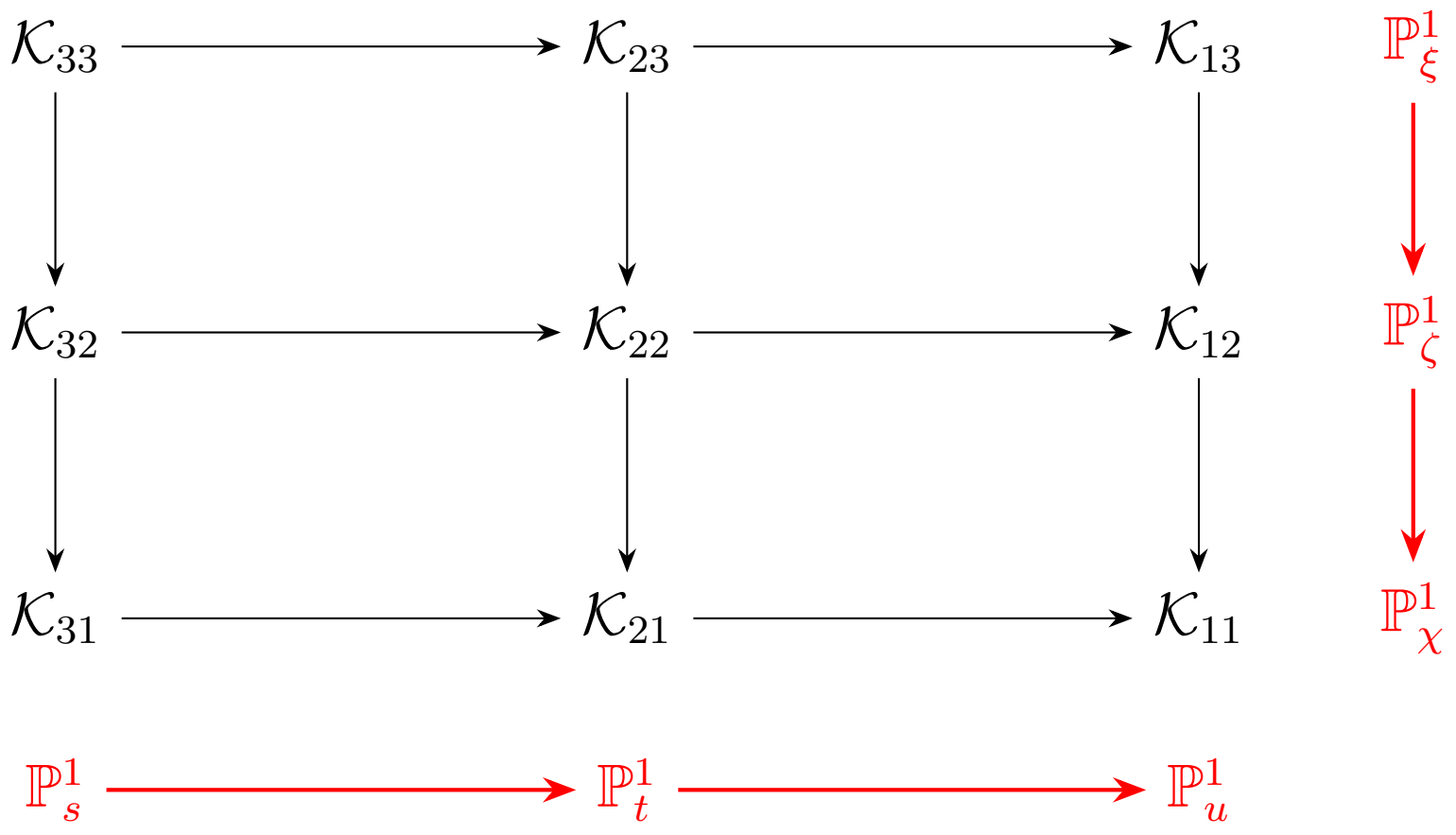

In this section, we will organise several elliptic and genus-$1$ fibrations on K3 surfaces, including the Kummer surfaces considered above, into a single commutative web (see Figure~\ref{fig:nine-surface-web}).  Its rows and columns arise from two pairs of quadratic maps of projective lines.  As we shall see, suitable compositions of two maps on the web recover the two factorisations of the Richelot $(2,2)$-isogeny through $(1,2)$-polarised abelian surfaces.  In each row (respectively, column) each K3 surface has a projection down to the same $\PP^1$ indicated at the end of the row (respectively, column). Each K3 surface is the minimal resolution of the corresponding double cover of $\PP^1 \times \PP^1$. 
\par We introduce the following variables that will now be used for describing elliptic fibrations:
\begin{equation}\label{eq: kappa lambda mu and Lambda'}
\begin{aligned}
\kappa = -\frac{1}{2}\Lambda'_{1}, \quad
\lambda =
-\frac{
\Lambda'_{1}\Lambda'_{2}
+\Lambda'_{1}\Lambda'_{3}
-2\Lambda'_{2}\Lambda'_{3}}
{2\left(\Lambda'_{2}-\Lambda'_{3}\right)}, \quad
\mu =
\frac{
2\Lambda'_{1}
-\Lambda'_{2}
-\Lambda'_{3}}
{\Lambda'_{2}-\Lambda'_{3}}.
\end{aligned}
\end{equation}
\begin{remark}\label{rem:params}
With the convention~\eqref{relations_RosRoots}, Richelot duality acts on the web parameters by
\begin{equation}\label{eq:Richelot-parameters}
 (\kappa,\lambda,\mu)\longmapsto(\mu,\lambda,\kappa).
\end{equation}
In particular, the parameters $(\kappa,\lambda,\mu)$ in terms of the unprimed triple are
\begin{equation}
\label{eq:theta-web-parameters}    
 \kappa=\frac{2\Lambda_1-\Lambda_2-\Lambda_3}{\Lambda_2-\Lambda_3},
 \qquad
 \lambda=-\frac{\Lambda_1(\Lambda_2+\Lambda_3)-2\Lambda_2\Lambda_3}
                    {2(\Lambda_2-\Lambda_3)},
 \qquad \mu=-\frac{\Lambda_1}{2},
\end{equation}
and exchanging the primed and unprimed triples exchanges $\kappa$ and $\mu$ and fixes $\lambda$. 
\end{remark}
\par After a change of the base coordinate and a corresponding Weierstrass transformation, Equation~\eqref{kummer_ell_upper_right} becomes
\begin{equation}\label{eqn:K_12_0}
 \calK_{12}:\qquad
 Y^2=X^3+2(u^2-1)(\mu u+\lambda)X^2
 +(u^2-1)^2(u+\kappa)^2X.
\end{equation}
Equivalently, $\calK_{12}$ is the minimal resolution of the double quadric
\begin{equation}\label{eqn:K12}
 \eta^2=(u^2-1)\zeta
 \bigl((u+\kappa)(\zeta^2+1)+2(\mu u+\lambda)\zeta\bigr).
\end{equation}
After homogenisation, the branch divisor has bidegree $(4,4)$ on $\PP^1_u\times\PP^1_\zeta$. For general parameters the double cover has only rational double points, and its minimal resolution is a K3 surface.
\par Applying two quadratic transformations in either ruling produces the nine surfaces in Figure~\ref{fig:nine-surface-web}. The vertical arrows are the quotients
\[
 \calK_{i3}\dashrightarrow\calK_{i2}:\quad \zeta=\xi^2,
 \qquad
 \calK_{i2}\dashrightarrow\calK_{i1}:\quad
 \chi=\frac12(\zeta+\zeta^{-1}),
\]
associated with the involutions $\xi\mapsto-\xi$ and
$\zeta\mapsto\zeta^{-1}$.  Similarly, the horizontal arrows are induced by
\[
 \calK_{3j}\dashrightarrow\calK_{2j}:\quad t=s^2,
 \qquad
 \calK_{2j}\dashrightarrow\calK_{1j}:\quad
 u=\frac12(t+t^{-1}),
\]
associated with $s\mapsto-s$ and $t\mapsto t^{-1}$.  Note that the covering coordinate in each case is transformed accordingly so that the resulting equation is regular in the indicated affine chart. 
\par We set
\begin{align*}
 f_{(u)}&=u+\kappa,
 &g_{(u)}&=\mu u+\lambda,\\
 f_{(t)}&=2t f_{(u)}\!\left(\frac{t+t^{-1}}2\right)
          =t^2+2\kappa t+1,
 &g_{(t)}&=2t g_{(u)}\!\left(\frac{t+t^{-1}}2\right)
          =\mu(t^2+1)+2\lambda t,\\
 f_{(s)}&=f_{(t)}(s^2)=s^4+2\kappa s^2+1,
 &g_{(s)}&=g_{(t)}(s^2)=\mu(s^4+1)+2\lambda s^2.
\end{align*}
The resulting equations and elliptic fibration data are collected in Table~\ref{tab:K3s}. 
\begin{table}[htb!]
    \centering
    \renewcommand{\arraystretch}{1.5} 
    \begin{tabular}{c|c|c|c|c}

        $\calK_{ij}$ & double quadric model & \makecell{singular fibres\\over $\PP^1_u, \PP^1_t$, or $\PP^1_s$} & \makecell{MW group \\and lattice} & disc. \\

        \hline

        $\calK_{11}$ & $\quad w^2 = (u^2-1)(\chi^2-1)(f_{(u)}\chi+g_{(u)})$ &$3I_0^*+3I_2$ & $(\ZZ/2\ZZ)^2$ & $32$\\

        \hline

        $\calK_{12}$ & ${w}^2 = (u^2-1)\zeta(f_{(u)}(\zeta^2+1)+2g_{(u)}\zeta)$ & $3I_0^*+I_4+2I_1$ &  $\ZZ/2\ZZ$ & $64$\\

        \hline

        $\calK_{13}$ & ${{w}}^2 = (u^2-1)(f_{(u)}(\xi^4+1)+2g_{(u)}\xi^2)$ & $3I_0^*+3I_2$ & no section & $128$\\

        \hline

        $\calK_{21}$ & $w^2 = t(\chi^2-1)(f_{(t)}\chi+g_{(t)})$ & $2I_0^*+6I_2$ & $(\ZZ/2\ZZ)^2\oplus\langle 1\rangle$ & $64$\\

        \hline

        $\calK_{22}$ & ${w}^2 =t\zeta(f_{(t)}(\zeta^2+1)+2g_{(t)}\zeta)$ & $2I_0^*+2I_4+4I_1$ & $\ZZ/2\ZZ \oplus \langle \frac12 \rangle$ & $32$ \\

        \hline

        $\calK_{23}$ & ${{w}}^2 =t(f_{(t)}(\xi^4+1)+2g_{(t)}\xi^2)$ & $2I_0^*+6I_2$ & $(\ZZ/2\ZZ)^2\oplus\langle 1\rangle$ & $64$\\

        \hline

        $\calK_{31}$ & $w^2 = (\chi^2-1)(f_{(s)}\chi+g_{(s)})$ & $12I_2$ &  $(\ZZ/2\ZZ)^2\oplus \frac12 A_3$ & $128$\\

        \hline

        $\calK_{32}$ & ${w}^2 = \zeta(f_{(s)}(\zeta^2+1)+2g_{(s)}\zeta)$ & $4I_4+8I_1$ & $\ZZ/2\ZZ\oplus {\langle 1 \rangle}^3$ & $64$\\

        \hline

        $\calK_{33}$ & ${{w}}^2 = f_{(s)}(\xi^4+1)+2g_{(s)}\xi^2$ & $12I_2$ &  $(\ZZ/2\ZZ)^2 \oplus \frac12 A_3$& $128$ \\

    \end{tabular}
    \caption{The nine K3 surfaces $\calK_{ij}$}    
\label{tab:K3s}
\end{table}
\begin{proposition}
\label{prop:web-symmetries}
The web has the following properties:
\begin{enumerate}
\item The maps $\calK_{i2}\dashrightarrow\calK_{i1}$ are fibrewise Nikulin quotients by the unique nonzero two-torsion section. Composition with the dual fibrewise isogeny is multiplication by two on every smooth fibre. \label{observation 1}
\item Transposition of the two rulings, together with the interchange $\kappa\leftrightarrow\mu$, induces an isomorphism
\[
 \calK_{ij}^{(\kappa,\lambda,\mu)}
 \simeq
 \calK_{ji}^{(\mu,\lambda,\kappa)}.
\]
In particular, we have $\calK_{ii}^{(\kappa,\lambda,\mu)}\simeq \calK_{ii}^{(\mu,\lambda,\kappa)}$.
\item The following are isomorphisms of the underlying K3 surfaces; they need not preserve the constructed genus-$1$ fibrations: 
\begin{equation*}
\begin{aligned}
\Kum{(\calA)} \simeq \calK_{12}^{(\kappa,\lambda,\mu)} \simeq \calK_{32}^{(\kappa,\lambda,\mu)}, &\quad \Kum{(\calA')} \simeq \calK_{21}^{(\kappa,\lambda,\mu)} \simeq \calK_{23}^{(\kappa,\lambda,\mu)},\\
\Kum(\calB)\simeq \calK_{13}^{(\kappa,\lambda,\mu)} &\simeq \calK_{31}^{(\kappa,\lambda,\mu)} \simeq\Kum(\calB^\vee).
\end{aligned}
\end{equation*}
Moreover, $\calK_{13}$ is a torsor under the Jacobian fibration
$\calK_{11}$, whereas
$\calK_{23}\simeq\calK_{21}$ and
$\calK_{33}\simeq\calK_{31}$ as Jacobian elliptic K3 surfaces.

\item The singular fibres of the fibrations, the Mordell--Weil groups of $\calK_{ij}$ for  $(i,j)\ne(1,3)$,
and the discriminants of their Picard lattices are given in Table~\ref{tab:K3s}.
\end{enumerate}
\end{proposition}
\begin{proof}
Assertion (1) follows by first identifying $(\zeta,\eta)\mapsto(\zeta^{-1},-\eta/\zeta^2)$ on the Weierstrass model with the fibrewise translation by the point $(0,0)$, then applying \cite{vangeemen-sarti}.  For (2), we interchange the two coordinates in the double-quadric equations and compare the coefficients of the unique bilinear factor; this exchanges $\kappa$ and $\mu$ and fixes $\lambda$. 

For (3), converting the quartics to Weierstrass form identify $\calK_{12}$ and $\calK_{32}$ with the two fibrations on $\Kum(\calA)$ in Equations~\eqref{kummer_ell_upper_right} and~\eqref{kummer_ell_upper_left}, and $\calK_{21}$ and $\calK_{23}$ with the fibration on $\Kum(\calA')$ in Equation~\eqref{kummer_middle_ell_p_W}. The marked identifications in Corollary~\ref{cor:dual-half-Gopel-surfaces}, together with $\Kum(\calB)\simeq\Kum(\calB^\vee)$, give $\calK_{13}\simeq\calK_{31}$. Here we use the isomorphism between the Kummer surfaces of dual abelian surfaces; see~\cite[Introduction and Main Theorem~(1)]{HLOY-kummer}. This isomorphism need not preserve the displayed fibrations. 
On the other hand, the relative Jacobian of $\calK_{13}$ is $\calK_{11}$.  For very general parameters, the genus-$1$ fibration on $\calK_{13}$ has no section.
Indeed, since $\calK_{13} \simeq \Kum(\calB)$ and $\calB$ has Picard rank $1$, we have $|\operatorname{disc}\NS(\calK_{13})|=128$, whereas $|\operatorname{disc}\NS(\calK_{11})|  = 32$. A section would identify the relatively minimal genus-$1$ fibration with its relative Jacobian, contradicting these N\'eron--Severi discriminants.
\par For (4), the Mordell--Weil groups for $\calK_{11}$ and $\calK_{12}$ are immediate. For $\calK_{21} \cong \calK_{23}$ and $\calK_{32}$, the Mordell--Weil groups were determined in \cite{kumar}. For $\calK_{22}$, we choose $k,m,\ell$ such
that
\begin{equation}\label{eq:K22-parameterization}
 \mu=-\frac12(m^2+m^{-2}),
 \qquad
 \kappa=-\frac12(k^2+k^{-2}),
 \qquad
 \lambda=-\frac12(m^2+m^{-2})\kappa+\frac{\ell^2}{2m^2}.
\end{equation}
An equivalent double-quadric model is
\begin{equation}\label{eq:K22-quartic-model}
\begin{aligned}
w^2=t(\xi^2-1)&\Bigl(
 \bigl((\mu+1)(t^2+1)+2(\kappa+\lambda)t\bigr)\xi^2
 + (1-\mu)(t^2+1)+2(\kappa-\lambda)t
 \Bigr).
\end{aligned}
\end{equation}
Other than the two sections $(\xi,w)=(\pm1,0)$, this model contains a third section
\[
 (\xi,w)=\left(\frac{m^2+1}{m^2-1},
 \frac{4\ell mt}{(m^2-1)^2}\right)
\]
which under suitable birational transformation, becomes a non-torsion section $P$ in a Weierstrass model.
Shioda's formula shows that the height pairing $\langle P, P \rangle$ is $\langle 1/2 \rangle$, and the Shioda--Tate formula gives generic Mordell--Weil rank one. Since the height of any section lies in $\tfrac14\ZZ$, a section of height $\tfrac12$ is primitive,  so $P$ generates the free part. 
\par We correct the Mordell--Weil lattice stated in~\cite{CMS-geometry-prym} for $\calK_{31}\simeq\calK_{33}$. It was stated that  $\mathrm{MW}(K_{31}) = (\ZZ/2\ZZ)^2\oplus \langle 1,1,2 \rangle$: this would give $|\operatorname{disc}\NS(\calK_{31})|=2^9$ instead of the correct value~$2^7$. This implies that the lattice $L_0$ generated by the three orthogonal sections $P, Q$ and $R$ of heights $1,1$ and $2$ from~\cite[proof of Proposition~2.13]{CMS-geometry-prym} is an index $2$ subgroup of the full Mordell-Weil height lattice $L$. Every infinite-order section $S$ has height at least one. Indeed, if we let $T_i$ to be the three nonzero two-torsion sections, then Shioda's height formula gives
\[
 0=\langle S,T_i\rangle
   =2+m-S\cdot T_i-\frac{n_i}{2}
\]
where $m = S\cdot O$ and $n_i \in \ZZ$.
Since at each $A_1$-fibre, exactly two of the $T_i$ meet the non-identity component, we have $(n_1 + n_2 + n_3)/2 \le6+3m$, and
\[
 \langle S,S\rangle=4+2m-\frac{n_1+n_2+n_3}{4}\ge1+\frac m2\ge1.
\]
The nonzero coset of an index-two overlattice has a representative $(aP+bQ+cR)/2$, with $a,b,c\in\{0,1\}$. The half-integrality of its height forces $a=b$, and $\langle S, S \rangle \geq 1$ implies
\[
 L=L_0+\ZZ\frac{P+Q+R}{2}.
\]
In the basis $P,Q,(P+Q+R)/2$, its Gram matrix is $\tfrac12 A_3$.
Finally, the discriminants of all the Picard lattices except that of $\calK_{13}$ follow from the Shioda--Tate formula.
\end{proof}
\begin{remark}\label{rem:marked-web-even-eights}
For the cover $\calK_{31}^{(\kappa,\lambda,\mu)} \dashrightarrow\calK_{21}^{(\kappa,\lambda,\mu)}$, the base change $t=s^2$ is branched along $\Delta'_{56}$.
Similarly, $\calK_{13}\dashrightarrow\calK_{12}$ is branched along $\Delta_{56}$.
These are the eight multiplicity-one components given in Equation~(\ref{eqn:MehranEE}) which are marked as meeting the sections $T_5$ or $T_6$ in Figure~\ref{fig:fib3} in the three $I_0^*$ fibres and the $I_4$ fibre; see \cite[Proposition~5.1 and Corollary~5.3]{clingher-malmendier}.
\end{remark}
\begin{corollary}
\label{cor:dual-half-Gopel-surfaces}
With compatible Richelot markings given by Proposition~\ref{prop: image of gopel group}, we have
\[
 \calB
 \simeq (\calA/\langle p_{56}\rangle)^\vee
 \simeq \calA'/\langle p'_{56}\rangle,
 \qquad
 \calB^\vee
 \simeq \calA/\langle p_{56}\rangle
 \simeq (\calA'/\langle p'_{56}\rangle)^\vee,
\]
and
\[
 \Kum(\calB) \simeq  \calK_{13}^{(\kappa,\lambda,\mu)},
 \qquad
 \Kum(\calB^\vee) \simeq  \calK_{31}^{(\kappa,\lambda,\mu)} \simeq \calK_{33}^{(\kappa,\lambda,\mu)}.
\]
Interchanging $\kappa$ and $\mu$ interchanges $\calA$ with
$\calA'$ and $\calB$ with $\calB^\vee$.
\end{corollary}
\begin{proof}
The marked Richelot isogeny factors as
\[
 \calA\longrightarrow
 \calA/\langle p_{56}\rangle=\calB^\vee
 \longrightarrow\calA'.
\]
Dualising this factorisation and using the principal polarisations on $\calA$ and $\calA'$ gives
\[
 \calA'\longrightarrow\calB\longrightarrow\calA.
\]
To identify the kernel of the first dual arrow, put $H=\langle p_{56}\rangle$. The dual of $\calA\to\calA/H$ has two-torsion image $H^\perp$, see Section~\ref{subsubsect:Jac(C)}. Then the kernel of $\calA'\to\calB$ is $\Psi_K(H^\perp)$. Proposition~\ref{prop: image of gopel group} gives $\Psi_K(H^\perp)=\langle p'_{56}\rangle$, since $K\subset H^\perp$ and $\Psi_K(p_{12})=p'_{56}$. Thus $\calB\simeq\calA'/\langle p'_{56}\rangle$. The stated Kummer identifications follow from the covers branched along $\Delta_{56}$ and $\Delta'_{56}$. Finally, by Remark~\ref{rem:params}, interchanging $\kappa$ and $\mu$ interchanges $\calA$ with $\calA'$ and $\calB$ with $\calB^\vee$, consistently with $\calK_{31}^{(\mu,\lambda,\kappa)} \simeq\calK_{13}^{(\kappa,\lambda,\mu)}$.
\end{proof}
\subsection{Richelot factorisation for elliptic Kummer surfaces}
The map $\calK_{32}\dashrightarrow\calK_{21}$ induced by the Richelot isogeny has three intermediate double covers. One is $\calK_{31}$. We construct a second one, denoted $\calK_{22}^{\circ}$, as a genus-$1$ torsor whose relative Jacobian is $\calK_{22}$. The surface $\calK_{22}$ is a different double cover of $\calK_{21}$ and is not an intermediate surface of this Richelot isogeny. We identify the third intermediate surface in Remarks~\ref{rem:function_field}.
\par First we write the Weierstrass model of $\calK_{21}$ as
\begin{equation}
\label{eqn:K21_alt}
\calK_{21} \colon \ y^2 = x \Big( x - t \big( (\mu + 1) (t^2+1) + 2 (\lambda+\kappa) t \big)\Big)\Big( x - t \big( (\mu - 1) (t^2+1) + 2 (\lambda -\kappa) t \big)\Big).
\end{equation}
We choose $\alpha,\beta$ satisfying
\begin{equation}\label{eqn:params_ab}
 \alpha^2=\frac{\kappa-\lambda+\mu-1}
 {\kappa-\lambda-\mu+1},
 \qquad
 \beta^2=\frac{\kappa+\lambda+\mu+1}
 {\kappa+\lambda-\mu-1},
\end{equation}
by setting
\begin{equation}\label{eq:circ-marked-signs}
 \alpha=\frac{l'+\lambda'_3}{l'-\lambda'_3},\qquad
 \beta=\frac{l'-\lambda'_2}{l'+\lambda'_2}.
\end{equation}
The substitution
\begin{equation}\label{eqn:K22->K21}
\begin{aligned}
 x&=t\bigl((\alpha+1)t-(\alpha-1)\bigr)
       \bigl((\beta+1)t+(\beta-1)\bigr)\xi^2,\\
 y&=t\bigl((\alpha+1)t-(\alpha-1)\bigr)
       \bigl((\beta+1)t+(\beta-1)\bigr)\xi\eta,
\end{aligned}
\end{equation}
defines a dominant rational map of degree two $\calK_{22}^{\circ} \dashrightarrow \calK_{21}$, over the field of definition of $\calK_{21}$ with the chosen $\alpha,\beta$ adjoined. Its deck involution is $(\xi,\eta)\mapsto(-\xi,-\eta)$. The resulting double cover has the following double-quadric model:
\begin{equation}
\label{eqn:K22}
\begin{aligned}
 \calK^\circ_{22}\colon \quad \eta^2 =  t&  
  \Biggl(
      ((\alpha + 1)t - (\alpha - 1))\,\xi^{2}
      - \frac{(\alpha^{2}\lambda - \alpha^{2} - \lambda - 1)}{\alpha^{2} - \beta^{2}} ((\beta - 1)\, t+ (\beta + 1))
    \Biggr)\\
   \times & \Biggl(
      ((\beta + 1)t + (\beta - 1))\,\xi^{2}
      - \frac{(\beta^{2}\lambda - \beta^{2} - \lambda - 1)}{\alpha^{2} - \beta^{2}} ((\alpha - 1)\, t- (\alpha + 1))
    \Biggr).
\end{aligned}
\end{equation}
For general parameters, the projection onto $\PP^1_{t}$ induces a genus-$1$ fibration $\pi^\circ_{22}\colon\calK^\circ_{22}\to\PP^1_{t}$ with singular fibres $2I_0^*+2I_4+4I_1$. Note that Equations~\eqref{eqn:params_ab} in general have four solutions $(\pm \alpha, \pm \beta)$. However, the equations for $\calK^\circ_{22}$ for $(\alpha, \beta)$ and $(-\alpha, -\beta)$ are related by the isomorphism
\begin{equation}
    (t,\xi,\eta) \mapsto
    \left( \frac{1}{t}, i \xi, 
    - \frac{i \eta}{t^2} \right),
\end{equation}
which covers $t\mapsto1/t$ and leaves $(\alpha^2,\beta^2)$ unchanged. For the transposed triple $(\mu,\lambda,\kappa)$, set
\begin{equation}
\label{eq:circ-transposed-signs}
 \alpha'=\frac{l+\lambda_3}{l-\lambda_3},\qquad
 \beta'=\frac{l-\lambda_2}{l+\lambda_2}.
\end{equation}
By Remark~\ref{rem:params}, these are simply the unprimed versions of~\eqref{eq:circ-marked-signs} and satisfy an equation similar to (\ref{eqn:params_ab}) with $\kappa$ and $\mu$ swapped.
We have the following:
\begin{lemma}
\label{lem:circ-base-change}
The relative Jacobian of $\pi^\circ_{22}$ is isomorphic to $\calK_{22}$. After the quadratic base change $t=s^2$, the pullback of $\calK^\circ_{22}$ is a Jacobian elliptic K3 surface isomorphic to $\calK_{32}$.
\end{lemma}
\begin{proof}
We write the right-hand side of~\eqref{eqn:K22} as $a(t)\xi^4+b(t)\xi^2+c(t)$. Its Jacobian then has the equation
\[
y^2=x\bigl(x^2-2b(t)x+b(t)^2-4a(t)c(t)\bigr).
\]
The substitution of~\eqref{eqn:params_ab}  and setting $x=2X$, $y=2\sqrt2Y$ gives the model
\[
 Y^2=X\bigl(X^2+2t g_{(t)}X+t^2f_{(t)}^2\bigr)
\]
of $\calK_{22}$.
For the second assertion, first notice that by substituting $\eta=sw$, equation~\eqref{eqn:K22} becomes
\[
 w^2=(A(\xi)s^2+B(\xi))(C(\xi)s^2+D(\xi)),
\]
where $A, B, C$ and $D$ are degree two polynomials in $\xi$. For general parameters choose a root $\xi_0$ of $AD-BC=0$ for which $A(\xi_0)C(\xi_0)\ne0$. Set
\[
 \rho=\frac{B(\xi_0)}{A(\xi_0)}
      =\frac{D(\xi_0)}{C(\xi_0)},\qquad
 h_0^2=A(\xi_0)C(\xi_0).
\]
Then $\xi=\xi_0$, $w=h_0(s^2+\rho)$ is a section over $\CC(s)$. Therefore, the genus-$1$ curve is isomorphic to its Jacobian. In its Weierstrass equation, setting $X=s^2X_1$, $Y=s^3Y_1$ and
and substituting $X_1=f_{(s)}\zeta$, $Y_1=f_{(s)}w_1$ give
\[
 w_1^2=\zeta\bigl(f_{(s)}(\zeta^2+1)+2g_{(s)}\zeta\bigr),
\]
which is the model of $\calK_{32}$ in Table~\ref{tab:K3s}. The birational identification extends to an isomorphism of the relatively minimal elliptic K3 surfaces.
\end{proof}
\begin{lemma}
\label{lem:ee_K22circ}
For the parameters~\eqref{eq:circ-marked-signs}, the cover $\calK_{22}^{\circ}\dashrightarrow\calK_{21}$ is branched along $\Delta'_{14}$. Setting $\widetilde\calB=\calA'/\langle p'_{14}\rangle$, we have $\calK_{22}^{\circ}\simeq\Kum(\widetilde\calB^\vee)$.
\end{lemma}
\begin{proof}
In the double-sextic model of $\Kum(\calA)$ in Remark~\ref{rmk: double-sextic model}, write
\[
 t=\frac{x_1x_2}{l'},\qquad z=x_1+x_2,\qquad
 r_i(t)=\lambda'_i+\frac{l't}{\lambda'_i}\quad(1\le i\le4),
\]
where $\lambda'_4=1$. The sections $T'_i$ are given by $z=r_i(t)$. Setting
\[
 d(t)=t\big((\alpha+1)t-(\alpha-1)\big)
         \big((\beta+1)t+(\beta-1)\big),
\]
the Weierstrass coordinate in~\eqref{eqn:K21_alt} can be chosen as
\[
 x=\gamma d(t)\frac{z-r_1(t)}{z-r_4(t)},
\]
where $\gamma \in \CC^*$ is obtained by matching the Weierstrass coordinate of $T_3'$.
Moreover, $T'_4$ is the zero section, $T'_1$ is the section $(x,y)=(0,0)$, and~\eqref{eqn:K22->K21} is obtained by adjoining a square root of
\[
 \frac{x}{d(t)}=\gamma\frac{z-r_1(t)}{z-r_4(t)}.
\]
On the resolved double sextic, the odd valuations of this ratio occur precisely at $\Delta'_{14}$, while he valuations along the trope divisors themselves are even. The marked dual-cover rule above identifies $\calK_{22}^{\circ}$ with $\Kum(\widetilde{\calB}^\vee)$, where $\widetilde{\calB}^\vee=(\calA'/\langle p'_{14}\rangle)^\vee$.
\end{proof}
As in the proof of Proposition~\ref{prop:web-symmetries}(3), Lemma~\ref{lem:ee_K22circ} implies $\bigl|\operatorname{disc}\NS(\calK_{22}^{\circ})\bigr| =128$, which is different from $\bigr|\operatorname{disc}\NS(\calK_{22})\bigr|$. Therefore, we have 
\begin{corollary}
For very general parameters, the genus-$1$ fibration  $\pi^\circ_{22}\colon\calK^\circ_{22}\to\PP^1_{t}$ has no section.    
\end{corollary}

\begin{remark}
\label{rem:transposed-circ-cover}
Using the transposed parameters~\eqref{eq:circ-transposed-signs}, the cover of $\Kum(\calA)$ branched on $\Delta_{14}$ has preimage $\Kum(\widetilde\calB)$ with $\widetilde\calB=(\calA/\langle p_{14}\rangle)^\vee$. By Proposition~\ref{prop: image of gopel group}, we have  $\Psi_K(p_{14}^{\perp})=\langle p'_{14}\rangle$. Dualising the Richelot factorisation 
\[
 \calA\longrightarrow\calA/\langle p_{14}\rangle
 \longrightarrow\calA'
\]
gives
\[
 \widetilde\calB\simeq\calA'/\langle p'_{14}\rangle,
 \qquad
 \widetilde\calB^\vee
 \simeq\calA/\langle p_{14}\rangle
 \simeq(\calA'/\langle p'_{14}\rangle)^\vee.
\]
\end{remark}
\par Let us describe the three degree-two factorisations of the Richelot map $\calK_{32}\dashrightarrow\calK_{21}$:
\begin{remark}
\label{rem:function_field}
Consider $d(t)$ as in the proof of Lemma~\ref{lem:ee_K22circ}.
The covers $\calK_{31}\dashrightarrow\calK_{21}$ and $\calK_{22}^{\circ}\dashrightarrow\calK_{21}$ have function fields $\CC(\calK_{21})(\sqrt t)$ and $\CC(\calK_{21})(\sqrt{x/d(t)})$, respectively. By Lemma~\ref{lem:circ-base-change}, their fibre product is $\calK_{32}$, with function field $
 \CC(\calK_{21})\bigl(\sqrt t,\sqrt{x/d(t)}\bigr).
$

There is a third intermediate surface with function field
$
 \CC(\calK_{21})\bigl(\sqrt{t x/d(t)}\bigr),
$
and its branch locus on $\calK_{21}$ is the even eight $\Delta'_{23}$ obtained as the difference
\[
\Delta'_{56}+\Delta'_{14}
-2\bigl(\rmE'_{15}+\rmE'_{16}+\rmE'_{45}+\rmE'_{46}\bigr).
\]
Therefore, the intermediate surface is
$
 \Kum\bigl((\calA'/\langle p'_{23}\rangle)^\vee\bigr)
 \simeq\Kum\bigl(\calA/\langle p_{23}\rangle\bigr).
$
An explicit model is given by replacing $\beta$ by $-\beta$, when its projection to $\calK_{21}$ is composed with a fibrewise translation by the two torsion section
\[\prnt{t\bigl((\mu+1)(t^2+1)+2(\lambda+\kappa)t\bigr),0}.\]
Indeed, the two rational functions differ by a square in $\CC(\calK_{21})$ after the translation.
\end{remark}
%
%
\par Starting with the abelian surfaces $\calA = \Jac{(C)}$ and $\calA' = \Jac{(C')}$, given by~\eqref{Eq:Rosenhain} and~\eqref{Eq:Rosenhain_dual}, respectively, and related by~\eqref{relations_RosRoots}, we have the following:
\begin{proposition}
\label{prop: factorization of (2,2)}
The Richelot isogeny $\calA\to\calA'$ and its dual admit the three factorisations
\[
 \calA\longrightarrow\calA/\langle p_{ij}\rangle
 \longrightarrow\calA',
 \qquad
 \calA'\longrightarrow\calA'/\langle p'_{ij}\rangle
 \longrightarrow\calA,
 \qquad
 (i,j)\in\{(5,6),(1,4),(2,3)\}.
\]
Every arrow is a degree-two isogeny given by quotienting by a nonzero two-torsion point. The induced rational maps between Kummer surfaces are shown in Figure~\ref{fig:factorization-web}. For $(i,j)=(5,6)$, the intermediate abelian surfaces are $\calB^\vee$ and $\calB$, respectively.
\end{proposition}
\begin{figure}[hbt!]
\centering
\resizebox{\textwidth}{!}{%
\begin{tikzpicture}[
    >=Stealth,
    x=1cm,y=1cm,
    every node/.style={font=\large,inner sep=4pt,outer sep=0pt},
    surface/.style={align=center,draw=black!65,line width=0.6pt,
        rounded corners=7pt,inner xsep=7pt,inner ysep=7pt,outer sep=1pt},
    cover/.style={->,line width=0.8pt},
    branch/.style={font=\normalsize,inner sep=2pt}
]

\node[surface] (L) at (0,0) {
    $\Kum(\calA')$\\[5pt]
    $\calK_{32}^{(\mu,\lambda,\kappa)}$
};
\node[surface] (M) at (11,0) {
    $\Kum(\calA)$\\[5pt]
    $\calK_{32}^{(\kappa,\lambda,\mu)}$\\[3pt]
    $\simeq\calK_{12}^{(\kappa,\lambda,\mu)}
      \simeq\calK_{21}^{(\mu,\lambda,\kappa)}$
};
\node[surface] (R) at (22,0) {
    $\Kum(\calA')$\\[5pt]
    $\calK_{21}^{(\kappa,\lambda,\mu)}$
};

\node[surface] (L56) at (5.5,2.85) {
    $\Kum(\calB)$\\[5pt]
    $\calK_{31}^{(\mu,\lambda,\kappa)}
      \simeq\calK_{13}^{(\kappa,\lambda,\mu)}$
};
\node[surface] (L14) at (5.5,0) {
    $\Kum\bigl(\calA'/\langle p'_{14}\rangle\bigr)$\\[5pt]
    $\calK_{22}^{\circ(\alpha',\beta',\lambda)}$
};
\node[surface] (L23) at (5.5,-2.85) {
    $\Kum\bigl(\calA'/\langle p'_{23}\rangle\bigr)$\\[5pt]
    $\calK_{22}^{\circ(\alpha',-\beta',\lambda)}$
};

\node[surface] (R56) at (16.5,2.85) {
    $\Kum(\calB^\vee)$\\[5pt]
    $\calK_{31}^{(\kappa,\lambda,\mu)}$
};
\node[surface] (R14) at (16.5,0) {
    $\Kum\bigl(\calA/\langle p_{14}\rangle\bigr)$\\[5pt]
    $\calK_{22}^{\circ(\alpha,\beta,\lambda)}$
};
\node[surface] (R23) at (16.5,-2.85) {
    $\Kum\bigl(\calA/\langle p_{23}\rangle\bigr)$\\[5pt]
    $\calK_{22}^{\circ(\alpha,-\beta,\lambda)}$
};

\draw[cover] (L.north east) -- (L56.south west);
\draw[cover] (L.east)       -- (L14.west);
\draw[cover] (L.south east) -- (L23.north west);
\draw[cover] (M.north east) -- (R56.south west);
\draw[cover] (M.east)       -- (R14.west);
\draw[cover] (M.south east) -- (R23.north west);

\draw[cover] (L56.south east) -- node[branch,above right,pos=.45]
    {$\Delta_{56}$} (M.north west);
\draw[cover] (L14.east) -- node[branch,above=3pt]
    {$\Delta_{14}$} (M.west);
\draw[cover] (L23.north east) -- node[branch,below right,pos=.45]
    {$\Delta_{23}$} (M.south west);

\draw[cover] (R56.south east) -- node[branch,above right,pos=.5]
    {$\Delta'_{56}$} (R.north west);
\draw[cover] (R14.east) -- node[branch,above=3pt]
    {$\Delta'_{14}$} (R.west);
\draw[cover] (R23.north east) -- node[branch,below right,pos=.5]
    {$\Delta'_{23}$} (R.south west);

\end{tikzpicture}
}
\caption{Three marked half-G\"opel factorisations of a Richelot
isogeny and their duals}
\label{fig:factorization-web}
\end{figure}
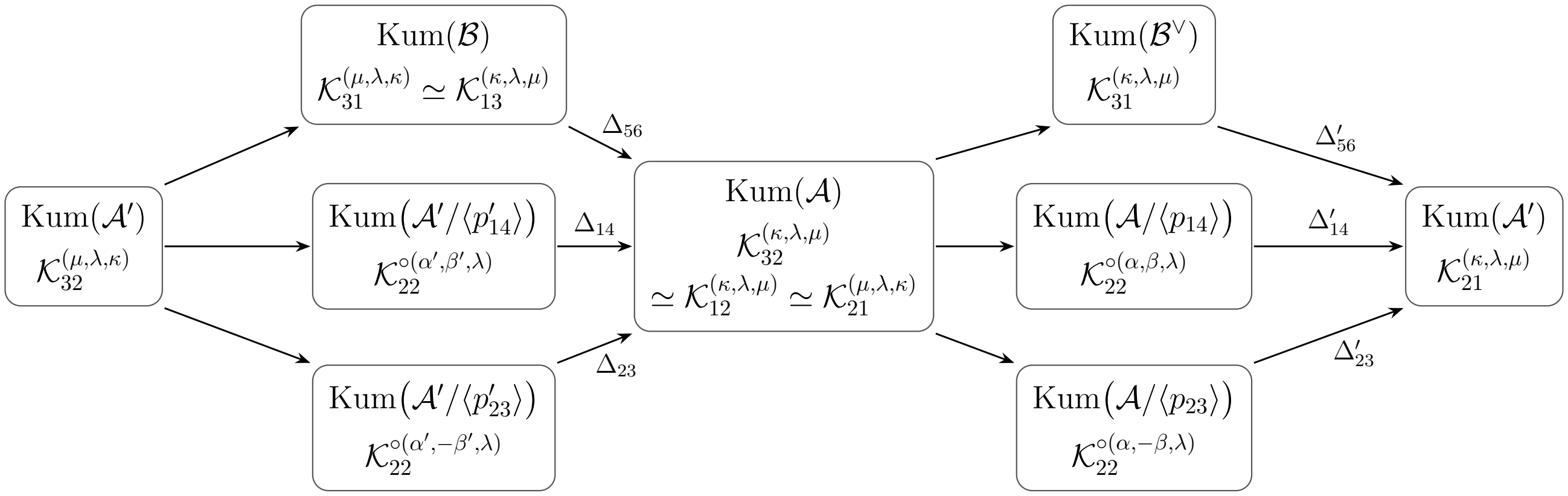
\begin{proof}
By Remark~\ref{rem:marked-web-even-eights} and Lemma~\ref{lem:ee_K22circ}, the two covers of $\calK_{21}\simeq\Kum(\calA')$ used in the construction are branched along $\Delta'_{56}$ and $\Delta'_{14}$. They are induced by the abelian covers
\[
 (\calA'/\langle p'_{56}\rangle)^\vee
       \longrightarrow\calA',
 \qquad
 (\calA'/\langle p'_{14}\rangle)^\vee
       \longrightarrow\calA'.
\]
The two independent classes $p'_{56},p'_{14}$ generate the dual G\"opel subgroup
\[
 K'=\{0,p'_{14},p'_{23},p'_{56}\}.
\]
Their fibre product is the degree-four cover dual to the quotient $\calA'\to\calA'/K'$. Under the principal polarisations and $\calA'/K'\simeq\calA$, this cover is the Richelot isogeny $\Psi_K\colon\calA\to\calA'$. Remark~\ref{rem:function_field} identifies $\calK_{32}$, together with its two projections, with the Kummer quotient of this fibre product. Its Weierstrass model agrees with Kumar's fibration on $\Kum(\calA)$ after using~\eqref{relations_RosRoots}. Thus both maps from $\calK_{32}$ to $\calK_{21}$ are induced by the Richelot $(2,2)$-isogeny. The third intermediate abelian cover corresponds to the remaining nonzero class $p'_{23}=p'_{56}+p'_{14}$ in $K'$:
\[
 (\calA'/\langle p'_{23}\rangle)^\vee
 \longrightarrow\calA'.
\]
Its induced Kummer map is branched along $\Delta'_{23}$. Remark~\ref{rem:function_field} identifies its preimage with the (sign-changed) $\calK_{22}^{\circ}$ model.
\par Corollary~\ref{cor:dual-half-Gopel-surfaces} and Remark~\ref{rem:transposed-circ-cover} identify the three intermediate abelian surfaces as
\[
 \calA/\langle p_{ij}\rangle
 \simeq(\calA'/\langle p'_{ij}\rangle)^\vee,
 \qquad (i,j)\in\{(5,6),(1,4),(2,3)\}.
\]
Thus the three paths on the right of Figure~\ref{fig:factorization-web} are induced by
\[
 \calA\longrightarrow\calA/\langle p_{ij}\rangle
 \longrightarrow\calA',
 \qquad (i,j)\in\{(5,6),(1,4),(2,3)\}.
\]
Interchanging the primed and unprimed markings gives the three dual factorisations on the left:
\[
 \calA'\longrightarrow\calA'/\langle p'_{ij}\rangle
 \longrightarrow\calA,
 \qquad (i,j)\in\{(5,6),(1,4),(2,3)\}.
\]
For $(i,j)=(5,6)$, the intermediate surfaces are $\calB^\vee$ and $\calB$, respectively. By Remark~\ref{rem:params}, the interchange is represented by $\kappa\leftrightarrow\mu$, with the choices in~\eqref{eq:circ-transposed-signs}. Every individual arrow is a degree-two isogeny, hence a quotient by a nonzero two-torsion point. The Richelot isogeny and its dual compose to multiplication by two.
\end{proof}
\section{Constructing pencils of curves for Haine-type theorems}\label{sect: pulling back pencils of curves}
\begin{figure}[hbt!]
\centering
\resizebox{\textwidth}{!}{%
\begin{tikzpicture}[
    x=4.5cm, 
    y=3cm, 
    >={To[scale=1.2]}, 
    thick,
    green-label/.style={text=black!60!green, font=\normalsize}
]

    \node (B)  at (0, -0.5) {$\calB$};
    \node (A)  at (1, 0.0) {$\calA$};
    \node (Bv) at (2, -0.5) {$\calB^\vee$};
    \node (Ap) at (3, 0.0) {$\calA'$};

    \node (KumB)  at (0, -1.5) {$\mathrm{Kum}(\calB)$};
    \node (KumA)  at (1, -1.0) {$\mathrm{Kum}(\calA)$};
    \node (KumBv) at (2, -1.5) {$\mathrm{Kum}(\calB^\vee)$};
    \node (KumAp) at (3, -1.0) {$\mathrm{Kum}(\calA')$};

    \node[green-label, below=0.1cm of KumB]  {$\calK_{13} : 3I_0^* + 3I_2$};
    \node[green-label, below=0.1cm of KumA]  {$\mathcal{K}_{32} : 4I_4 + 8I_1$};
    \node[green-label, below=0.1cm of KumBv] {$\mathcal{K}_{31} : 12I_2$};
    \node[green-label, below=0.1cm of KumAp] {$\mathcal{K}_{21} : 2I_0^* + 6I_2$};

    \draw[->] (B) -- node[midway,above] {$2:1\qquad$}(A);
    \draw[->] (A) -- node[midway,below] {$/p_{56}$}(Bv);
    \draw[->] (Bv) -- node[midway,above] {$2:1 \qquad$}(Ap);
    
    \draw[->] (KumB) -- node[midway,above] {$\Delta_{56}$} (KumA);
    \draw[->] (KumA) -- (KumBv);
    \draw[->] (KumBv) -- node[midway,above] {$\Delta'_{56}$} (KumAp);

    \draw[->] (B) -- (KumB);
    \draw[->] (A) -- (KumA);
    \draw[->] (Bv) -- (KumBv);
    \draw[->] (Ap) -- (KumAp);

\end{tikzpicture}
}
\caption{The factorisation $\calB\to\calA\to\calB^\vee\to\calA'$ and its induced Kummer maps}
\label{fig:factorization-web2}
\end{figure}
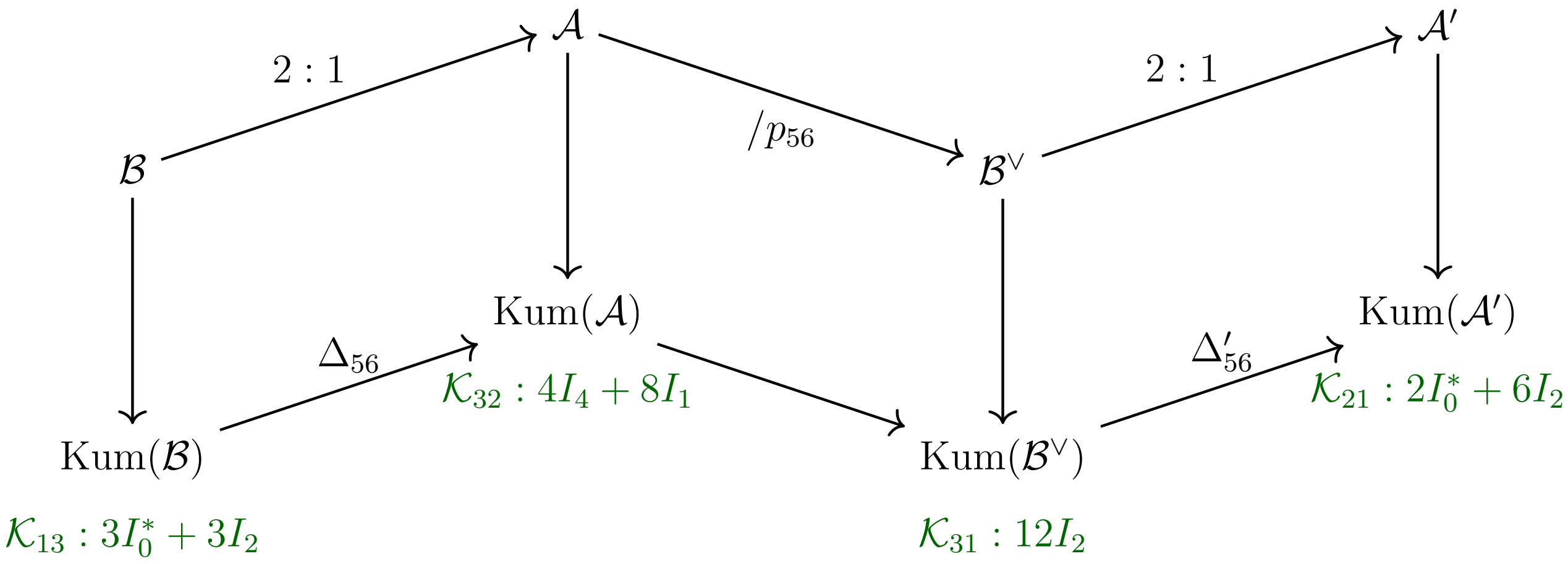
The $\langle p_{56}\rangle$ factorisation in Proposition~\ref{prop: factorization of (2,2)} and its dual give Figure~\ref{fig:factorization-web2}. Here $\calB^\vee=\calA/\langle p_{56}\rangle$, $\calB=(\calB^\vee)^\vee$, and the first two arrows compose to the polarisation isogeny of $\calB$. On the Kummer surfaces, the first and last maps have target branch divisors $\Delta_{56}$ and $\Delta'_{56}$, respectively. We recall that $\calA=\Jac(C)$ and $\calA'=\Jac(C')$ are given by~\eqref{Eq:Rosenhain} and~\eqref{Eq:Rosenhain_dual}, with parameters related by~\eqref{relations_RosRoots}. We now derive compatible equations for the families of curves on these surfaces. 
\subsection{The Abel--Jacobi map and related curves of genus \texorpdfstring{$2$}{2} and \texorpdfstring{$3$}{3}}
We first recall the setup from Section 3 of \cite{CMS-geometry-prym}. Over $\CC$, a smooth genus-$1$ curve $\mathscr{E}$ admits a quartic model
\begin{equation}
\label{eqn:G1curve}    
w^2 = P(\chi) = \sum_{i=0}^4 a_i \chi^{i}
 = a_4 \prod_{i=1}^4 (\chi-c_i) \,,
\end{equation}
where $(\chi, w)$ are affine coordinates in $\CC^2$. Given a point $(\chi_0, -w_0) \in \mathscr{E}$, let \[J_{(\chi_0,-w_0)}\colon \mathscr{E} \to J := \Jac(\mathscr{E})\] be the Abel--Jacobi map that sends $(\chi_0,-w_0)$ to the point of infinity on $J$. To be specific, a classical result of Hermite says that the elliptic curve $J$ has the equation
\begin{equation}\label{eq: hermite}
\eta^2 = S(\zeta) := \zeta^3+f\zeta+g
\end{equation}
with affine coordinates $(\zeta, \eta)$. Here $f$ and $g$ are classical invariants of the binary quartic $P(\chi)$; they are homogeneous polynomials of degrees two and three, respectively, in the coefficients $a_i$. For $\chi \neq \chi_0$, the map $J_{(\chi_0,-w_0)}$ sends $(\chi,w)$ to $(\zeta, \eta)$ with
\[ \zeta = 2 \frac{ R(\chi, \chi_0) - w w_0}{(\chi-\chi_0)^2} \,, \qquad \eta =  \frac{4 w w_0 (w-w_0)}{(\chi-\chi_0)^3} - \frac{P'(\chi) w_0+ P'(\chi_0) w}{(\chi-\chi_0)^2}.\]
\medskip
\par For the rest of the paper, we consider the particular case $a_1=a_3=0$ and $a_0=a_4=1$, i.e.,
\begin{equation}
\label{eqn:curveScriptE}
    \mathscr{E}: \quad w^2 = P(\chi) = \chi^4 + a_2 \chi^2 + 1,
\end{equation}
and assume $a_2^2 \neq 4$, ensuring that $P$ is squarefree.  We define
\begin{equation}
\label{eqn: P Q}
P(\chi) = \chi^4 + a_2 \chi^2 + 1, \qquad
Q(\chi) = \frac{2}{3}a_2 \chi^4 + \prnt{4-\frac{1}{3}a_2^2}\chi^2+\frac{2}{3}a_2,
\end{equation}
and also
\begin{equation}
\label{eqn: R R_1}
\begin{split}
R(\chi,\chi_0) &= 1 + \frac{1}{6}a_2\left(\chi^2+\chi_0^2\right)
+ \frac{2}{3}a_2\chi\chi_0 + \chi^2\chi_0^2\\
R_1(\chi,\chi_0) &= \frac{2}{3}a_2\left(\chi^2\chi_0^2+1 \right)
+ \left(1-\frac{1}{36}a_2^2\right)\big(\chi^2 + \chi_0^2\big)
+ 2 \left(1-\frac{5}{36}a_2^2\right)\chi\chi_0 .
\end{split}
\end{equation}
These polynomials satisfy
\[\quad R(\chi, \chi_0)^2 +  R_1(\chi, \chi_0) \, \big(\chi - \chi_0\big)^2 - P(\chi) \, P(\chi_0) =0 .\]
The Jacobian $J = \Jac(\mathscr{E})$ of $\mathscr{E}$ then becomes
\begin{equation}
\label{eqn: S}
J\colon \quad 
\eta^2=S(\zeta)
 = (\zeta-r_0)(\zeta-r_+)(\zeta-r_-),
\end{equation}
where $r_0=-2a_2/3$ and $r_\pm=a_2/3\pm2$, and the point at infinity is the origin of $J$. 

By relating the coordinates $\chi$ and $\zeta$ in the Abel--Jacobi map, we may parametrise an isotrivial family of elliptic curves as bidegree-$(2,2)$ curves $\mathscr{E}_q \subset \PP^1_\chi \times \PP^1_{\chi_0}$ by points in the Jacobian $q = (\zeta, \eta) \in J$, using the equation
\begin{equation}
\label{eqn:correspondence2}
  \mathscr{E}_q \ = \  \Big\lbrace F_q(\chi, \chi_0):= \zeta^2  (\chi - \chi_0)^2  - 4 \, \zeta R(\chi, \chi_0 )  -  4 R_1(\chi, \chi_0)   =0\Big\rbrace \,.
\end{equation}
In fact, since $F_q=F_{-q}$, the equation depends only on the pair $\{q,-q\}$, or, equivalently, only on $\zeta$, not $\eta$. For general $q$, the resulting curve is isomorphic to $\mathscr E$ and gives an embedding in $\PP^1\times\PP^1$. 
%
\par Let $\pm q_1$ and $\pm q_2$ be general points on $J$ in~\eqref{eqn: S}  with $\zeta$-coordinates $\delta_1$ and $\delta_2$, where $\delta_1\ne\delta_2$ and $S(\delta_1)S(\delta_2)\ne0$.  The coordinate $\zeta$ identifies the quotient $J/\{\pm1\}$ with $\PP^1_\zeta$. 
Then there are curves $C$ and $H$ of higher genera naturally associated to $\mathscr{E}$ and the choice of $\delta_1, \delta_2$. 
First, we have 
\begin{equation}\label{eq:moduli-C}
 C:\quad w^2=(\zeta-\delta_1)(\zeta-\delta_2)S(\zeta),
\end{equation}
of genus $2$ with hyperelliptic branch values $\{\delta_1,\delta_2,r_0,r_+,r_-,\infty\}$. As we assumed $a_2^2\ne4$, $\delta_1\ne\delta_2$, and $S(\delta_1)S(\delta_2)\ne0$, the six branch points are distinct. Let $W_r$ denote the Weierstrass point of $C$ above the branch value $r$. Thus $\{\delta_1, \delta_2\}$ gives a pair of Weierstrass points, or equivalently a nonzero class
\begin{equation}\label{eq:moduli-epsilon}
 \epsilon:=[W_{\delta_1}-W_{\delta_2}]\in\Jac{(C)}[2].
\end{equation}
Conversely, a genus-$2$ curve with a distinguished pair determines an auxiliary genus-$1$ double cover of the same hyperelliptic projective line, branched at the complementary four points. Choosing one of those four points as the elliptic origin and ordering the other three gives the model of $J$. 
See Lemma~\ref{lem:g2curves} for the relationship between the models (\ref{eq:moduli-C}) and (\ref{Eq:Rosenhain}), as well as the partition $\chave{\chave{\delta_1, \delta_2}, \chave{r_0, r_+, r_-, \infty}}$  and Remark~\ref{rem:choice}.

%
\par We also have a genus $3$ curve $H$ as the smooth projective normalisation of
\begin{equation}\label{eq:moduli-H}
 H: \quad u^2=(\zeta-\delta_1)(\zeta-\delta_2),\quad
 v^2=S(\zeta),
\end{equation}
which is a double cover of both $C$ and $J$:
\begin{align}
    \pi_C: H\longrightarrow C,\qquad &(\zeta,u,v)\longmapsto(\zeta,w=uv)\\
    \pi_J: H\longrightarrow J,\qquad &(\zeta,u,v)\longmapsto(\zeta,v).
\end{align}
The first double cover $\pi_C$ 
 is connected and \'etale and is defined by the $2$-torsion class $\epsilon$, while the second double cover $\pi_J$ is ramified at the four points $\{q_1,-q_1,q_2,-q_2\}$ and the square-root line bundle associated to the branch divisor is $\calO_J(2[0])$. 
 Moroever, $H$ has a hyperelliptic involution $(\zeta,u,v)\mapsto(\zeta,u,-v)$ where the quotient is the  rational conic $u^2=(\zeta-\delta_1)(\zeta-\delta_2)$.
\par To discuss the associated abelian surfaces and their polarisations, we recall that, for a double cover $\pi\colon C_1\to C_0$, we use the convention
\[
 \Prym(C_1/C_0)=\ker\bigl(\operatorname{Nm}_\pi\colon
 \Jac(C_1)\to\Jac(C_0)\bigr)^0.
\]
The pullback map $\pi_C^*$ has kernel $\langle \epsilon \rangle$ and its image is the two-dimensional subvariety anti-invariant under the covering involution of $\pi_J$, so it induces the isomorphism 
\[\Jac(C)/\langle\epsilon\rangle
 \ \simeq\ \Prym(H/J).\]
 Since $\pi_J$ is ramified, the polarisation of $\Prym(H/J)$ is the restriction of the Jacobian polarisation of $\Jac(H)$ and is of type $(1,2)$. 
On the other hand, $\pi_J^*$
induces $J \simeq \Prym(H/C)$ which respects their canonical principal polarisations.
%
%

\subsection{Linear systems of curves of genus \texorpdfstring{$3$}{3} and \texorpdfstring{$5$}{5}}
\label{ssec:4.2}
In this section, we construct a family of genus-$5$ curves and related families of genus-$3$ curves over $\PP^1_{s}$.
\par We assume that $P$ and $Q$ are as in Equation~\eqref{eqn: P Q}, $R$ and $R_1$ as in Equation~\eqref{eqn: R R_1}, $F_q$ as in~\eqref{eqn:correspondence2}, $\Jac(\mathscr{E})$ as in~\eqref{eqn: S} and $C$ as in~\eqref{eq:moduli-C}. We also assume that we have chosen $q_i=(\delta_i,\eta_i)\in \Jac(\mathscr{E})$ with $\eta_i^2=S(\delta_i)$ for $i=1,2$. By the elliptic addition and subtraction formulas, the $\zeta$-coordinates of points $\pm (q_1 \oplus q_2)$ and $\pm (q_1 \oplus (-q_2))$ on $\Jac(\mathscr{E})$ are
\[
 \zeta_+=\frac{(\eta_1-\eta_2)^2}{(\delta_1-\delta_2)^2}
             -\delta_1-\delta_2,\qquad
 \zeta_-=\frac{(\eta_1+\eta_2)^2}{(\delta_1-\delta_2)^2}
-\delta_1-\delta_2.
\]
We then relate the moduli $(a_2, \zeta_+, \zeta_-)$ and $(\kappa, \lambda, \mu)$ by setting
\begin{equation}
\label{eq:rels}
a_{2} = 2\kappa, \quad
\zeta_+ = -\frac{4}{3}\kappa + \frac{2(\mu+1)(1-\kappa^2)}{\lambda-\kappa\mu}, \quad 
\zeta_- = -\frac{4}{3}\kappa
+ \frac{2(\mu-1)(1-\kappa^2)}{\lambda-\kappa\mu}.
\end{equation}
Furthermore, using the squared ratios of theta constants $a, b, c$ from Remark~\ref{rmk: abc} and
\begin{equation}
 \label{eqn:Lamabdas_abc}   
 \Lambda_1=a+a^{-1},\qquad
 \Lambda_2=b+b^{-1},\qquad
 \Lambda_3=c+c^{-1}, 
\end{equation}
we have the following, always understood on the locus where denominators are nonzero
and the branch points are distinct:
\begin{lemma}
\label{lem:theta-addition-parameters}
The parameters in~\eqref{eq:rels} are
\begin{equation}
\label{eq:theta-addition-parameters}
a_2=\frac{2(2\Lambda_1-\Lambda_2-\Lambda_3)}{\Lambda_2-\Lambda_3}, \quad \zeta_+=\frac{4(\Lambda_1+\Lambda_2+\Lambda_3-6)}{3(\Lambda_2-\Lambda_3)},\quad \zeta_-=\frac{4(\Lambda_1+\Lambda_2+\Lambda_3+6)}{3(\Lambda_2-\Lambda_3)}.
\end{equation}
A compatible choice for the parameters $\delta_1,\delta_2$ is
\begin{equation}\label{eq:theta-delta-parameters}
 \delta_1=\frac{a_2}{3}+2+\frac{4b(ac-1)}{b-c},  \qquad  \delta_2=\frac{a_2}{3}+2+\frac{4(ac-1)}{a(b-c)}.
\end{equation}
In particular, if we choose $\eta_2$ with $\eta_2^2=S(\delta_2)$ and set $\eta_1=abc\,\eta_2$, then $q_i=(\delta_i,\eta_i)$ lie on $\Jac(\mathscr E)$, and the $\zeta$-coordinates of $q_1\oplus q_2$ and $q_1\oplus(-q_2)$ are respectively $\zeta_+$ and $\zeta_-$ in
\eqref{eq:theta-addition-parameters}.
\end{lemma}
\begin{proof}
Substitution of~\eqref{eq:theta-web-parameters} into~\eqref{eq:rels} gives \eqref{eq:theta-addition-parameters}. For the proposed $\delta_i$, direct calculation gives
$\eta_i^2=S(\delta_i)$ and
\[
 \frac{(\eta_1\mp\eta_2)^2}{(\delta_1-\delta_2)^2}
 =\frac{4(abc\mp1)^2}{a(b-c)(bc-1)}.
\]
Subtracting $\delta_1+\delta_2$ and using~\eqref{eqn:Lamabdas_abc} gives the two expressions for $\zeta_\pm$ in~\eqref{eq:theta-addition-parameters}.
\end{proof}

Let us derive alternative expressions for the elliptic fibration $\calK_{31}: \calE \rightarrow \PP^1_{s}$ on $\Kum(\calB^\vee)$ given in Table~\ref{tab:K3s}.
For this, we note that with the above identification of the parameters, the polynomial $P(\chi)=\chi^4 + 2 \kappa \chi^2 +1$ has four roots $c_i$ for $\kappa=-\frac12(k^2+k^{-2})$ which are given by $\pm k^{\pm1}$. 
We also introduce the polynomial
\begin{equation}
\label{eq:corrected-B}
B(\chi , \chi_0) = 
\delta_1\delta_2\,(\chi -\chi_0)^{2}
-4R_{1}(\chi ,\chi_0)
-2(\delta_1+\delta_2)R(\chi, \chi_0),
\end{equation}
which satisfies the identity
\begin{equation}
\label{eq:identity FBP}
 F_{q_1}(\chi , \chi_0)F_{q_2}(\chi ,\chi_0)-B(\chi ,\chi_0)^2
 =-4(\delta_1-\delta_2)^2P(\chi )P(\chi_0).
\end{equation}
We then have the following
%

%
\begin{lemma}
\label{lem:X}
The Jacobian elliptic K3 surface $\calK_{31} \to \PP^1_{s}$ is isomorphic to
\begin{equation}\label{eq calX}
\calX\colon \quad Y^{2}
=
X\bigl(X - P(s)\zeta_+ - Q(s)\bigr)
\bigl(X - P(s)\zeta_- - Q(s)\bigr),
\end{equation}
and also to the  genus-1 fibration $\calX_\heartsuit$ after choosing a section as origin, where
\begin{equation}
\label{eqn:Xheart}
\calX_\heartsuit\colon \quad y^{2}
={} F_{q_{1}}(x,s)\cdot F_{q_{2}}(x,s).
\end{equation}
\end{lemma}
\begin{proof}
The first model follows by shifting and rescaling the equation for $\calK_{31}: \calE \rightarrow \PP^1_{s}$ in Table~\ref{tab:K3s}, using
\[P(s) = f_{(s)},\quad Q(s) = \frac{\zeta_+-\zeta_-}{2}g_{(s)} -\frac{\zeta_++\zeta_-}{2}f_{(s)},\]
for the case of $a_1 = a_3 = 0$ and $a_0 = a_4 = 1$. The zero locus of its discriminant $\Delta_\calX$ is invariant under $s\mapsto-s$ and $s\mapsto1/s$. The $j$-invariants of $\calX$ and $\calX_\heartsuit$ over $\PP^1_{s}$ are identical. Moreover, the genus-1 fibration on $\calX_\heartsuit$ has sections: substituting $x = c_i$ and choosing the signs of the square roots, the four sections are $(x,y)=(c_i,B(c_i,s))$.  Both minimal models have twelve singular fibres of type $I_2$. Since a nontrivial quadratic twist over $\CC(s)$ would introduce an additive fibre, equality of the $j$-invariants gives an isomorphism over $\CC(s)$, and hence an isomorphism of the elliptic K3 surfaces.
\end{proof}
Similarly, we derive alternative expressions for a van Geemen--Sarti dual, namely, the elliptic fibration $\calK_{32}: \calE' \rightarrow \PP^1_{s}$ on $\Kum(\calA)$, given in Table~\ref{tab:K3s}. 
We have the following:
\begin{lemma}
\label{lem:k3xp}
The Jacobian elliptic K3 surface $\calK_{32} \to \PP^1_{s}$ is isomorphic to
\begin{equation}\label{eq calXprime}
\calX' \colon \quad y^{2} ={}
x^{3}
+2 \Big((\zeta_+ +\zeta_-)P(s)+2Q(s)\Big)x^{2} 
+(\zeta_+-\zeta_-)^{2}P(s)^{2}x ,
\end{equation}
and also to the following genus-1 fibration, after choosing a section as origin,
\begin{equation}
\label{eqn:Xprimeheart}
\begin{split}
\calX'_\heartsuit \colon \quad 
\begin{cases}
 v^2 & = F_{q_{1}}(x,s) \\[6pt]
 w^2 & = F_{q_{2}}(x,s).
\end{cases}
\end{split}
\end{equation}
\end{lemma}
\begin{proof}
For every root $c_j$ of $P$, the polynomial $F_{q_i}(c_j,s)$ is quadratic in $s$ and has discriminant $16P(c_j)S(\delta_i)=0$; it is therefore a square in $\CC(s)$. Choosing square roots gives sections of~\eqref{eqn:Xprimeheart}.  On a smooth fibre, the map $(x,v,w)\longmapsto(x,vw)$ is an \'etale double cover of~\eqref{eqn:Xheart}, with deck involution $(v,w)\mapsto(-v,-w)$.  Its Jacobian is the fibrewise two-isogenous model~\eqref{eq calXprime}, whose singular fibres are $4I_4+8I_1$. Equivalently, equality of the $j$-invariants, together with these semistable fibre types, rules out a nontrivial quadratic twist over
$\CC(s)$, as in Lemma~\ref{lem:X}.
\end{proof}
%

%
From now on, we denote the general fibre of $\calX_\heartsuit$ by $E$ and the corresponding family of elliptic curves by $\calE$. Similarly, we denote the general fibre of $\calX'_\heartsuit$ by $E'$ and the corresponding family of elliptic curves by $\calE'$.
\par In Proposition~\ref{prop:web-symmetries}, we proved that $E$ and $E'$ are van Geemen--Sarti duals and related by fibrewise 2-isogeny. In terms of equations, this is expressed as
\begin{align*}
    \pi_1: \quad E'&\longrightarrow E\\
    (v,w,x) &\longmapsto (x,y:=vw),
\end{align*}
and generically the points $(v, w)$ and $(-v,-w)$ map to the same point of $E$, so $\pi_1$ has degree $2$. Choosing a section of $E'$ as origin and its image as origin on $E$
makes $\pi_1$ a degree-two isogeny.
\par We next identify Barth's elliptic pencil on $\Kum(\calB^\vee)$ with the fibration on $\calK_{31}\simeq\Kum(\calB^\vee)$ from Lemma~\ref{lem:X}; here, we temporarily denote the former by $\calE_{\mathrm{Barth}}$. We have the following:
\begin{lemma}
\label{lem:pencil_on_Bp}
The elliptic fibration $\calE_{\mathrm{Barth}}$ is isomorphic to the fibration with general fibre $E$ in~\eqref{eqn:Xheart}, after the identification $\sigma=is$ of base coordinates, where $\sigma=\alpha/\beta$ is the coordinate in Barth's model.
\end{lemma}
\begin{proof}
Consider the six quadrics $Q_i$, $i=1,\ldots,6$, in Equation~\eqref{eq: 6 quadrics in P7}. Define
\[
\begin{aligned}
\widetilde{Q}_1 &= \frac{Q_1}{\alpha_1} - \frac{Q_2}{\beta_1}, &\quad
\widetilde{Q}_2 &= \frac{Q_3}{\alpha_2} - \frac{Q_4}{\beta_2}, &\quad
\widetilde{Q}_3 &= \frac{1}{2} \left( \frac{Q_5}{\alpha_3} - \frac{Q_6}{\beta_3} \right), \\
\widetilde{Q}_4 &= \frac{Q_1}{\alpha_1} + \frac{Q_3}{\alpha_2}, &\quad
\widetilde{Q}_5 &= \frac{Q_5}{\alpha_3}, &\quad
\widetilde{Q}_6 &= \frac{Q_1}{\alpha_1} - \frac{Q_3}{\alpha_2}.
\end{aligned}
\]
Consider the hypernet $\sum_{i=1}^6Z_i\widetilde Q_i$. Its determinant factors into four cones $\widetilde{\mathscr K}_1,\ldots,\widetilde{\mathscr K}_4$ satisfying
\[
 \widetilde{\mathscr K}_1-\widetilde{\mathscr K}_3
 -4(\widetilde{\mathscr K}_2-\widetilde{\mathscr K}_4)=0.
\]
The exact equations of $\widetilde{\mathscr{K}}_i$ can be recovered from those of $\mathscr{K}_i$ for $i = 1, \cdots, 4$ stated in \cite[Section~4.1]{barth} and the following linear relations between the variables $z_i$ and $Z_i$:
\[
\begin{aligned}
z_{1} &= \frac{Z_{6} + Z_{4} + Z_{1}}{\alpha_{1}}, 
&\quad
z_{2} &= -\frac{Z_{1}}{\beta_{1}}, &\quad
z_{3} &= -\frac{Z_{6} - Z_{4} - Z_{2}}{\alpha_{2}}, 
\\[6pt]
z_{4} &= -\frac{Z_{2}}{\beta_{2}}, &\quad
z_{5} &= \frac{2 Z_{5} + Z_{3}}{2\, \alpha_{3}}, 
&\quad
z_{6} &= -\frac{Z_{3}}{2\, \beta_{3}}.
\end{aligned}
\]
The intersection of the new cones $\widetilde{\mathscr{K}}_i$ is a model for $\Kum(\calB^\vee)$. The cone $\widetilde{\mathscr K}_4=0$ is ruled by projective $3$-spaces. Following~\cite[Proposition~5.2]{barth}, its ruling may be parametrised by $[\alpha:\beta]\in\PP^1$:
put $\sigma=\alpha/\beta$ on the chart $\beta\ne0$,  then
\[
 Z_4=\sigma^2\widetilde Z_4,\qquad
 Z_5=-2\sigma\widetilde Z_4,\qquad
 Z_6=\widetilde Z_4,
\]
where $\widetilde Z_4$ is a new free homogeneous coordinate.
We may obtain from the intersection of $\widetilde{\mathscr{K}}_1$ and $\widetilde{\mathscr{K}}_2$ in $\PP^3=\PP(Z_1, Z_2, Z_3, \widetilde{Z}_4)$ a genus-1 fibration over $\PP^1_\sigma$ given by the equations
\[
 \left( \begin{array}{c} Z_1 \\ Z_2 \\ Z_3 \\ \widetilde{Z}_4 \end{array} \right)^T \!\! \cdot A_\sigma \cdot \left( \begin{array}{c} Z_1 \\ Z_2 \\ Z_3 \\ \widetilde{Z}_4 \end{array} \right) =0, \qquad
 \left( \begin{array}{c} Z_1 \\ Z_2 \\ Z_3 \\ \widetilde{Z}_4 \end{array} \right)^T \!\! \cdot  B_\sigma  \cdot \left( \begin{array}{c} Z_1 \\ Z_2 \\ Z_3 \\ \widetilde{Z}_4 \end{array} \right) =0,
\]
where $A_\sigma, B_\sigma$ are symmetric 4-by-4 matrices. 
By restricting to $\widetilde Z_4=0$, the two equations become independent of $\sigma$, and their solutions give four sections of the fibration after normalising $Z_3$ to~$1$.
Choosing one as origin identifies the genus-$1$ fibration with its relative Jacobian.
After a constant rescaling of the covering coordinate, the determinant gives the model
\begin{equation}
\label{eqn:KumB_fibS}
 \calE_S\colon\quad
 Y^2=\prnt{-2(\Lambda_2-\Lambda_3)}^{-1}\det(A_\sigma X-4B_\sigma Z)
 =XZ(X-Z)\bigl(p(\sigma)X-q(\sigma)Z\bigr),
\end{equation}
where $p(\sigma)=F(\sigma)+G(\sigma)$ and $q(\sigma)=2F(\sigma)$ are quartic polynomials in $\sigma$ 
such that $F(is)=f_{(s)}$ and
$G(is)=-g_{(s)}$. Set $\sigma = is$. Then on the affine chart $Z=1$, sending $X =1$ to infinity
takes $\calE_S$ to
\[
Y^2=X(X-1)\bigl((f_{(s)}+g_{(s)})X-2f_{(s)}\bigr).
\]
This is the same equation as $w^2=(\chi^2-1)(f_{(s)}\chi+g_{(s)})$ from Table~\ref{tab:K3s} after a mobius transformation taking $\chi = -1, -g_{(s)}/f_{(s)}$ and $1$ to infinity, $0$ and $1$ respectively.
 This identifies the elliptic fibrations and their
singular-fibre positions under $\sigma=is$.
\end{proof}
\par We define a pencil $\calD$ of curves with parameter $s$ whose general member is
\begin{equation}
\label{eqn:gen3_family}
D: \  P(s)z^{4} 
+\left(
\frac14 \delta_1\delta_2 (x-s)^{2}
- R_{1}(x,s)
- \frac12 (\delta_1+\delta_2)R(x,s)
\right) z^{2}
+\frac1{16}(\delta_1-\delta_2)^{2}P(x)=0.
\end{equation}
We have the following:
\begin{lemma}
\label{lem:g3curve}
For the pencil $\calD$ in~\eqref{eqn:gen3_family}, the general member $D$ is a bielliptic curve of genus three admitting a double cover $\pi_2: D \to E$, branched at the points given by the sections $s_i$ for $i=1,\dots,4$ in the proof of Lemma~\ref{lem:X}. Moreover, a general $D $ embeds into a Hudson quartic $\calZ_{\vec{\zeta}}$ which is isomorphic to $\Kum(\Jac{C})$ with $C$ is given by~\eqref{eq:moduli-C}.
\end{lemma}
\begin{proof}
Substituting $y=8P(s)z^2+B(x,s)$ into the equation of $\calX_\heartsuit$ gives~\eqref{eqn:gen3_family}. This defines the double cover $\pi_2\colon D\to E$, whose ramification points have $z=0$ and whose branch points are $(c_i,B(c_i,s))$, $i=1,\ldots,4$. For general parameters the corresponding plane quartic is smooth, so $D$ is a nonhyperelliptic bielliptic curve of genus three.
\par To embed $D$ in a Kummer surface $\calZ_{\vec{\zeta}}$ in $\PP^{3}=\PP(z_{1},z_{2},z_{3},z_{4})$, substitute
\[
[z_1:z_2:z_3:z_4]=[z:sz:cx:c],\qquad
c^2=\frac{\delta_2-\delta_1}{4},
\]
with coefficients
\begin{equation}
\label{eqn:coeffs_KumQ}
\begin{aligned}
\zeta_{0}=1, \qquad  \zeta_{1}=\frac{a_{2}}{2}, \qquad
\zeta_{2} =\frac{2\left(1 -\frac14\delta_1\delta_2  -\frac1{36}a_{2}^{2} +\frac1{12}(\delta_1+\delta_2)a_{2} \right)} {\delta_1-\delta_2}, \\
\zeta_{3}
= \frac{2\left(
\frac23 a_{2}
+\frac12\delta_1
+\frac12\delta_2
\right)}
{\delta_1-\delta_2}, \qquad
\zeta_{4}
=
\frac{2+
\frac12\delta_1\delta_2
-\frac5{18}a_{2}^{2}
+\frac13a_2(\delta_1+\delta_2)
}
{\delta_1-\delta_2}.
\end{aligned}
\end{equation}
into Equation~\eqref{eq: Hudson quartic}. The resulting equation is~\eqref{eqn:gen3_family}. This shows that the curves in $\calD$ lie on a Kummer surface associated with a principally polarised abelian surface $\calA$,  since the coefficients~\eqref{eqn:coeffs_KumQ} satisfy Equation~\eqref{eq Hudson quartic = Kummer}. From~\eqref{eqn:quartic2genus2}, an alternative Rosenhain marking has roots
\begin{equation}
\label{eqn:roots}
\widetilde\lambda_1 = \frac{a_2-2}{a_2+2}, \qquad
\widetilde\lambda_2 = \frac{3\delta_1+2a_2}{3(a_2+2)}, \qquad
\widetilde\lambda_3 = \frac{3\delta_2+2a_2}{3(a_2+2)}.
\end{equation}
After rescaling, the genus-$2$ curve with Rosenhain roots~\eqref{eqn:roots} is $C$ given by~\eqref{eq:moduli-C}. 
\end{proof}
The preferred marking and its partition of the genus $2$ curve $C$ in this section can also be identified with that in Section~\ref
{ssec:g2curves}.
\begin{lemma}\label{lem:g2curves}
For the parameters~\eqref{eq:theta-delta-parameters}, the genus-$2$ curve in~\eqref{eq:moduli-C} is isomorphic to the Rosenhain curve in~\eqref{Eq:Rosenhain}, with the branch-point marking
\[
 (W_{r_0},W_{r_-},W_{r_+},W_\infty,
   W_{\delta_1},W_{\delta_2})
 \longleftrightarrow
 (p_1,p_2,p_3,p_4,p_5,p_6).
\]
The inverse of~\eqref{eq:theta-addition-parameters} is
\begin{equation}
\label{eq:moduli-Lambda-addition}
 \Lambda_1=-\frac23
   \frac{3\zeta_++3\zeta_-+4a_2}{\zeta_+-\zeta_-},\quad
 \Lambda_2=-\frac23
   \frac{3\zeta_++3\zeta_--2a_2+12}{\zeta_+-\zeta_-},\quad
 \Lambda_3=-\frac23
   \frac{3\zeta_++3\zeta_--2a_2-12}{\zeta_+-\zeta_-}.
\end{equation}
Moreover, the partition $\{\delta_1,\delta_2\}\,\sqcup\,
 \{\infty,r_0\}\,\sqcup\,\{r_+,r_-\}$ of the branch points of $C$ corresponds to $\{0,\infty\}\sqcup\{1,\lambda_1\} \sqcup\{\lambda_2,\lambda_3\}$.
In particular,
\[
 \epsilon=p_{56},\qquad
 K=\{0,p_{14},p_{23},p_{56}\}
\]
gives a point in $\calM_2(2)/G_2$ that corresponds to our desired factorisation of a Richelot (2,2)-isogeny
\begin{equation}\label{eq:moduli-isogeny-factorization}
 \calA=\Jac(C)
 \longrightarrow
\calB^\vee=\calA/\langle\epsilon\rangle \longrightarrow
\calA'=\calA/K.
\end{equation}
\end{lemma}
\begin{proof}
The formulas~\eqref{eq:moduli-Lambda-addition} follow by inverting~\eqref{eq:theta-addition-parameters}. To identify the curves and their markings, use
\begin{equation}
\label{eq:moduli-Mobius}
 z=\frac{\zeta-\delta_1}{\zeta-\delta_2}.
\end{equation}
The formulas for $a_2$ and $\delta_i$ give 
\begin{equation}
\label{eq:moduli-marked-Rosenhain}
 \lambda_1=\frac{r_0-\delta_1}{r_0-\delta_2}=bc,\qquad  \lambda_2=\frac{r_--\delta_1}{r_--\delta_2}=ac,\qquad \lambda_3=\frac{r_+-\delta_1}{r_+-\delta_2}=ab.
\end{equation}
Moreover, $\infty,\delta_1,\delta_2$ map to $1,0,\infty$, respectively. Thus~\eqref{eq:moduli-Mobius} identifies the branch divisors of the two genus-$2$ models and, with the corresponding change of hyperelliptic coordinate, induces an isomorphism of their smooth projective models. These are precisely the Rosenhain roots of Remark~\ref{rmk: abc}, with $l=abc=\eta_1/\eta_2$. The stated branch-point marking identifies the partition and gives $\epsilon=p_{56}$ and $K=\{0,p_{14},p_{23},p_{56}\}$.
\end{proof}
\par Next, we will also define a family of genus-$5$ curves. For fixed $s$, set $R^h(X,T;s)=T^2R(X/T,s)$. Similarly, we use the superscript $h$ and denote by $R^h_1, B^h$ and $F^h_{q_i}$ the homogenisations in $x=X/T$ of $R_1, B$ and $F_{q_i}$ to degree two. 
When the fixed parameter $s$ is clear, we also denote by $\calQ_i$ the homogenised quadratic forms 
\[
 \calQ_i(X,T) := F_{q_i}^h(X,T;s)
 =\delta_i^2(X-sT)^2
   -4\delta_iR^h(X,T;s)-4R_1^h(X,T;s).
\]
The parameter $s$ is not homogenised here. We restrict $s$ to the nonempty open subset $U\subset~\bbA^1_s$ where $P(s)\ne0$, the genus $3$ curve $D_s$ is smooth, both $F_{q_i}(x,s)$ have degree two in $x$, the binary quartic $\calQ_1\calQ_2$ has four distinct zeros, and $F_{q_i}(c_j,s)\ne0$ for $i=1,2$ and $j=1,\ldots,4$. Here $c_1,\ldots,c_4$ are the roots of $P$. For general moduli these conditions exclude only finitely many values of $s$. We then define a family $\calF$ of curves with parameter $s$ whose general member is
\begin{equation}
\label{eqn:PencilF}
F := E'\times_E D=\Big\lbrace(p,q)\in E'\times D \mid \pi_1(p)=\pi_2(q)\Big\rbrace.
\end{equation}
We have the following:
\begin{lemma}
\label{lem:genF5}
For the family $\calF$ in~\eqref{eqn:PencilF}, the general member $F$ is a canonical genus-$5$ curve. For fixed $s$, its model is the intersection of three quadrics in $\PP^4$. In an affine chart, it is given by
\begin{equation}
\label{eqn:curve_g5_u0}
\begin{split}
F\colon \quad 
\begin{cases}
 v^2 = F_{q_{1}}(x,s) \\[6pt]
w^2 = F_{q_{2}}(x,s) \\[6pt]
 vw = 8P(s)z^{2} + B(x,s).
\end{cases}
\end{split}
\end{equation} 
The curve $F$ admits the involutions
\begin{align*}
\sigma_1 &: (v,w,z)\mapsto (v,w,-z),\\
\sigma_2 &: (v,w,z)\mapsto (-v,-w,z),\\
\sigma_3 = \sigma_1\circ \sigma_2 &: (v,w,z)\mapsto (-v,-w,-z).
\end{align*}
The quotient maps associated with $\sigma_1$ and $\sigma_2$ are the ramified double cover $\pi_1'\colon F\to E'$ and the \'etale double cover $\pi'_2\colon F\to D$ respectively.
\end{lemma}
\begin{proof}
Fix $s\in U$. Since $\pi_1\colon E'\to E$ is \'etale, its base change $F=E'\times_E D\to D$ is \'etale, and $F$ is smooth. The homogenisations of the equations in~\eqref{eqn:curve_g5_u0} realise this fibre product as a complete intersection of three quadrics in $\PP^4$. It is connected by the connectedness theorem for projective complete intersections. Adjunction gives $\omega_F\simeq\calO_F(1)$ and $\deg\omega_F=8$, so $F$ has genus five and this is its canonical embedding.
\par The quotient maps are $(v,w,x,z)\mapsto(x,z)$ for $\sigma_2$ and $(v,w,x,z)\mapsto(v,w,x)$ for $\sigma_1$. 
By equation~(\ref{eq:identity FBP}),
each of the four roots $c_j$ of $P$ gives two  fixed points of $\sigma_1$. 
One can check that there is no additional fixed point in the projective closure, so $F\to E'$ is branched at eight points.
\end{proof}
\par For general $s$, we may identify the Prym variety $\Prym(F_s/D_s)$ with $\calA$:
\begin{theorem}
\label{thm: isotrivial Prym(F/D)}
For $s\in U$, the Prym variety $\Prym(F_s/D_s)$, with its canonical principal polarisation, is isomorphic to $\Jac(C)$, where $C$ is the fixed genus-$2$ curve in~\eqref{eq:moduli-C}. In particular, the family of principally polarised Prym varieties is isotrivial.
\end{theorem}
\begin{proof}
We apply the determinant construction for an \'etale double cover of a nonhyperelliptic genus-$3$ curve; see \cite[Sections~4--5 and Theorem~5.1]{bruin}. The Prym has dimension two and carries its canonical principal polarisation.
\par For fixed $s\in U$, consider the quadratic forms in $(X,T,Z)$
\begin{equation}
    \label{eq: calQ}\calQ_1(X,T)=F_{q_1}^h(X,T;s),\quad
 \calQ_2(x,T)=F_{q_2}^h(X,T;s),\quad
 \calQ_0(X,T,Z):=B^h(X,T;s)+8P(s)Z^2,
\end{equation}
and identify each $\calQ_i$ with its symmetric matrix. The determinant construction for an \'etale double cover of a nonhyperelliptic genus-$3$ curve identifies its principally polarised Prym with the Jacobian of the genus-$2$ determinant curve
\begin{equation}
\label{eqn:det-curve}    
 \nu^2=-\det(\calQ_1+2u\calQ_0+u^2\calQ_2) = 64P(s)^2u(1+u)^4
S\!\left(\frac{\delta_1+u\delta_2}{1+u}\right),
\end{equation}
where we denote its smooth projective model by $C^{\mathrm{det}}$;
see \cite[Proposition~3.16 and Corollary~3.17]{CMS-geometry-prym}.
The second inequality in \ref{eqn:det-curve} is due to a direct calculation using
\[
 \operatorname{disc}_x\!\bigl(\zeta^2(x-s)^2
       -4\zeta R(x,s)-4R_1(x,s)\bigr)
 =16P(s)S(\zeta).
\]
It remains to identify the determinant curve $C^{\mathrm{det}}$ with the fixed curve $C$ in~\eqref{eq:moduli-C}. The Moebius transformation sending $u = -1, 0, \infty$ respectly to $\zeta = \infty, \delta_1, \delta_2$ 
gives
\[
 \omega^2=(\zeta-\delta_1)(\zeta-\delta_2)S(\zeta),
\]
which is~\eqref{eq:moduli-C} and is independent of $s$. These birational transformations extend to isomorphisms of the smooth projective genus-$2$ curves. \end{proof}
In fact, a general member $F$ of $\calF$ embeds into $\calA$.
\begin{lemma}
\label{lem:abel-prym-involutions}
Under the identification $\Prym(F/D) \simeq \calA$ established in Theorem~\ref{thm: isotrivial Prym(F/D)}, we choose a fixed point $p_0\in F$ of $\sigma_1$. Then the (pointed) Abel--Prym map
\[
 \alpha\colon F\longrightarrow\calA,\qquad
 p\longmapsto[p-\sigma_2p-p_0+\sigma_2p_0]
\]
is an embedding and satisfies
\[
 \alpha(\sigma_1p)=-\alpha(p),\qquad
 \alpha(\sigma_2p)=\epsilon-\alpha(p),\qquad
 \alpha(\sigma_3p)=\epsilon + \alpha(p),
\]
where $\epsilon=[W_{\delta_1}-W_{\delta_2}]\in\calA[2]$ is the marked nonzero two-torsion point.
\end{lemma}
\begin{proof}
Since $F$ is nonhyperelliptic by Lemma~\ref{lem:genF5}, the Abel--Prym map is an embedding; see \cite[\S12.5]{BL}. We determine its compatibility with the involutions and the marking. The $\sigma_1$-invariant differentials are pulled back from $E'$, on which $\sigma_2$ acts by translation. Hence $\sigma_1$ acts as $-1$ on the $\sigma_2$-anti-invariant differentials, and therefore on $\Prym(F/D)$. Since $\sigma_1p_0=p_0$, the definition of $\alpha$ gives
\[
 \alpha(\sigma_1p)=-\alpha(p),\qquad
 \alpha(\sigma_2p)=t-\alpha(p),\qquad
 \alpha(\sigma_3p)=\alpha(p)+t,
 \quad t=2[\sigma_2p_0-p_0].
\]
It remains to identify $t$ with $\epsilon$.
\par In Bruin's ruling construction~\cite[Sections~4--5]{bruin}, the points of the determinant curve correspond to degree-four pencil classes on $F$, and their differences give the isomorphism $\Jac(C)\simeq\Prym(F/D)$. At $u=0,\infty$, the classes $\ell_1,\ell_2$ come from the conics
$
 V^2=\calQ_1$ and $
 W^2=\calQ_2,
$
each identified with $\PP^1$. The same M\"obius transform used in Theorem~\ref{thm: isotrivial Prym(F/D)} sends these to $\delta_1,\delta_2$, so $\epsilon$ corresponds to $\ell_1-\ell_2$.
\par Both conic maps factor through $E'$. Use $e_0=\pi'_1(p_0)$ as its origin. Their deck involutions have the form $e\mapsto a-e$ and $e\mapsto b-e$, and their product is the two-torsion translation $\tau$ defining $E'\to E$. The corresponding degree-two divisor classes therefore differ by $[\tau(e_0)-e_0]$. Finally, pulling back to $F$, and using that $p_0$ and $\sigma_2p_0$ are ramification points of $\pi'_1$, gives
\[
 \ell_1-\ell_2
 = (\pi'_1)^*[\tau(e_0)-e_0]
 = 2[\sigma_2p_0-p_0]
 = t.
\]
This identifies the point of translation $t$ with $\epsilon.$
\end{proof}
\par With the results established above, we can summarise the relations between the families of curves $\calE, \calE', \calD, \calF$ and the surfaces $\calA, \Kum(\calA), \Kum(B^\vee)$ as below.
\begin{theorem}
\label{thm4.2b}
For general parameters, there are embeddings
\[
 F\hookrightarrow\calA,\qquad
 E',D\hookrightarrow\Kum(\calA),\qquad
 E\hookrightarrow\Kum(\calB^\vee),
\]
and the isogeny $\calA\to\calA'$ factors through the marked quotient $\calB^\vee$ in~\eqref{eq:moduli-isogeny-factorization}.  The embeddings of $E'$ and $D$ use different translates of $F$ in $\calA$. The situation is depicted in Figure~\ref{fig:curves_5311_on_Kum}.
\end{theorem}
\begin{proof}
By Lemma~\ref{lem:abel-prym-involutions}, the embedding $\alpha\colon F\hookrightarrow\calA$ identifies $\sigma_1$ with inversion and $\sigma_3$ with translation by $\epsilon$. Taking quotients gives
\[
 E'\hookrightarrow\calA/\langle-1\rangle,
 \qquad
 E\hookrightarrow
 (\calA/\langle\epsilon\rangle)/\langle-1\rangle
 =\calB^\vee/\langle-1\rangle.
\]
Choose $c\in\calA$ with $2c=\epsilon$. The translated embedding $j(p):=\alpha(p)-c$ satisfies $j(\sigma_2p)=-j(p)$ and thus gives $D\hookrightarrow\calA/\langle-1\rangle$. Taking proper transforms gives the corresponding embeddings in the Kummer resolutions.  Finally, the factorisation in~\eqref{eq:moduli-isogeny-factorization} identifies $\calA/\langle\epsilon\rangle$ with $\calB^\vee$ and proves the factorisation of $\calA\to\calA'$.
\end{proof}
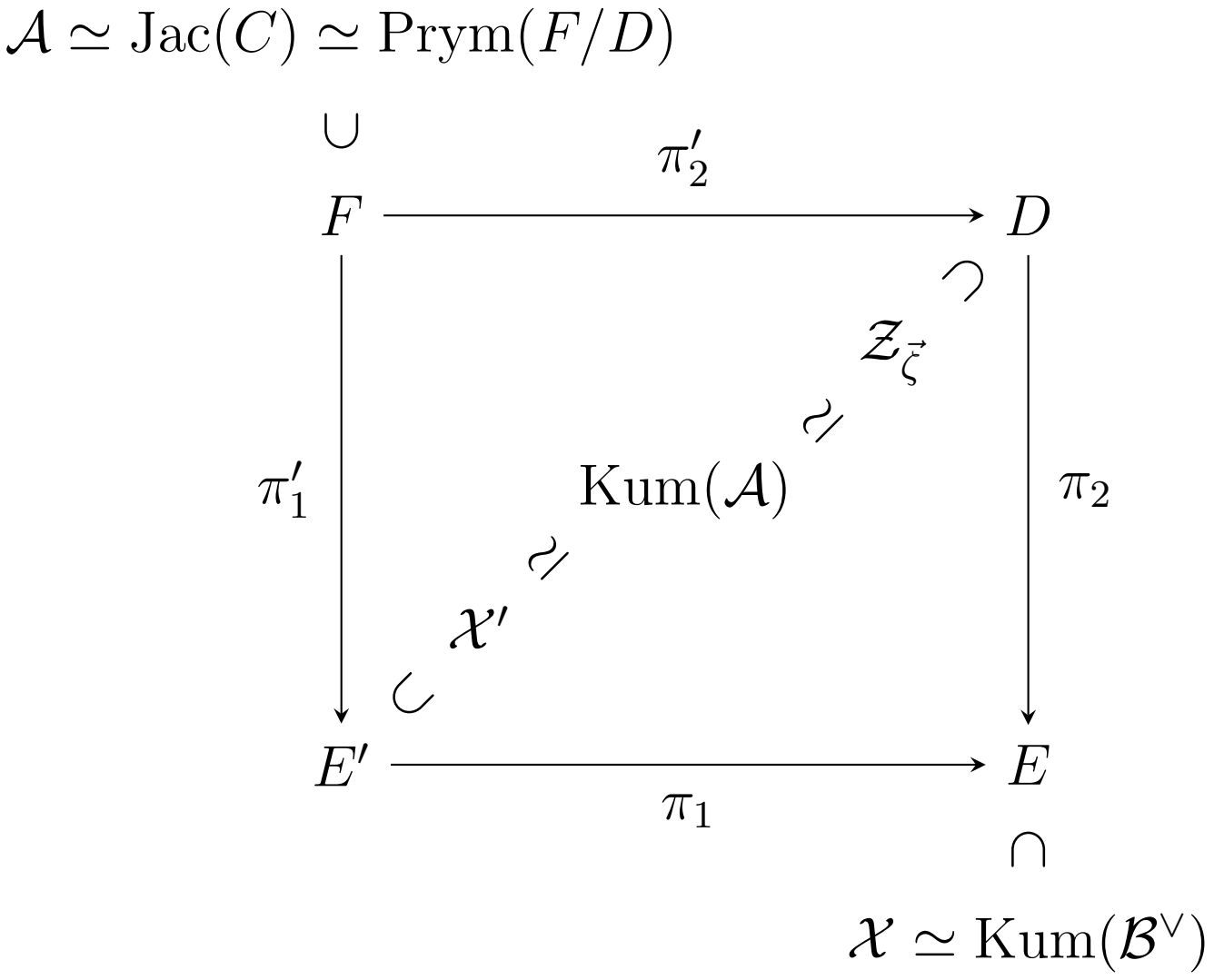
\begin{figure}[hbt!]
\centering
\scalebox{1}{
\begin{tikzpicture}[>=stealth]
  \node (F)  at (0,  0) {$F$};
  \node (D)  at (5,  0) {$D$};
  \node (Ep) at (0, -4) {$E'$};
  \node (E)  at (5, -4) {$E$};
  \node (Xp) at (1,-3) {$\calX'$};
  \node[rotate=45] at (1.5,-2.5) {$\simeq$};
  \node (Z)  at (4,  -1) {$\mathcal{Z}_{\vec{\zeta}}$};
  \node[rotate=45] at (3.5,-1.5) {$\simeq$};
  \node (Kum) at (2.5, -2) {$ \operatorname{Kum}(\calA)$};
  \node (X)  at (5, -5.3) {$\mathcal{X} \simeq \operatorname{Kum}(\mathcal{B}^\vee)$};
  \node (A)  at (0, 1.3) {$\calA \simeq \operatorname{Jac}(C) \simeq \Prym(F/D)$};
  
  \draw[->] (F)  -- node[above=2pt] {$\pi_2'$} (D);
  \draw[->] (Ep) --  node[below=2pt] {$\pi_1$} (E);
  
  \draw[->] (F) -- node[left=2pt, align=center] {$\pi'_1$} (Ep);
  \draw[->] (D) -- node[right=2pt,align = center] {$\pi_2$} (E);
  
  \path (D)  -- node[rotate=-135]  {$\subset$} (Z);
  \path (Ep) -- node[rotate=45] {$\subset$} (Xp);
  \path (E)  -- node[rotate=-90] {$\subset$} (X);
\path (F)  -- node[rotate=90] {$\subset$} (A);
  
\end{tikzpicture}
}
\caption{Families $\calF,\calD,\calE',\calE$ on the abelian and Kummer surfaces}
\label{fig:curves_5311_on_Kum}
\end{figure}
\subsection{Relation with Barth's \texorpdfstring{genus-$3$}{genus-3} curves}
\label{subsect:another-genus-three-family}
Throughout this subsection, the moduli are very general and $s\in U \subset \mathbb{A}^1_s$; we shrink $U$ when necessary.
\par The third involution on $F$ gives a second genus-three curve
\begin{equation}
\label{eqn:tildeD_first}
 \widetilde D=F/\langle\sigma_3\rangle,
 \qquad \pi_3'\colon F\longrightarrow\widetilde D.
\end{equation}
By Lemma~\ref{lem:abel-prym-involutions}, the involution $\sigma_3$ is the restriction of translation by $\epsilon=p_{56}$ on $\calA$, so it acts freely. Thus $\pi_3'$ is \'etale and Riemann--Hurwitz gives $g(\widetilde D)=3$. The involutions $\sigma_1,\sigma_2$ induce the same involution on $\widetilde D$, whose quotient is $E$. On the affine chart used in~\eqref{eqn:curve_g5_u0}, the invariant ring is generated by $x$, $y=vw$, $\widetilde v=vz$ and $\widetilde w=wz$. They satisfy the syzygies:
\begin{equation}
\label{eq:third-cover-invariants}
\begin{aligned}
 y^2&=F_{q_1}(x,s)F_{q_2}(x,s),&
  \widetilde v\widetilde w&=\frac{y(y-B(x,s))}{8P(s)},\\[0.5ex]
 \widetilde v^{\,2}&=\frac{F_{q_1}(x,s)(y-B(x,s))}{8P(s)},&\qquad
 \widetilde w^{\,2}&=\frac{F_{q_2}(x,s)(y-B(x,s))}{8P(s)}.
\end{aligned}
\end{equation}
The two maps are
\[
 \pi_3'\colon(v,w,x,z)\longmapsto(vz,wz,x,vw),\qquad
 \pi\colon\widetilde D\longrightarrow E,\quad
 (\widetilde v,\widetilde w,x,y)\longmapsto(x,y).
\]
The deck involution of $\pi$ changes the signs of both $\widetilde v,\widetilde w$. By (\ref{eq:identity FBP}), its branch points are
\[
 (x,y)=(c_j,B(c_j,s)),\qquad \text{with} \ P(c_j)=0,\qquad \text{for} \ j=1,\ldots,4.
\]
In particular, $\pi_2: D\to E$ and $\pi: \widetilde D\to E$ have the same branch divisor, but their covering line bundles $L_{D/E}$ and $L_{\widetilde D/E}$ are different: the latter is distinguished by Lemma~\ref{lem absent cone}.
\begin{remark}\label{rem:third-cover-square-root}
Let $\calT\in\Pic^0(E)[2]$ be the nonzero class defining $\pi_1: E'\to E$. 
By setting \[\alpha_1 := F_{q_1}(x,s) \quad \text{and} \quad \alpha_2 := \frac{y-B(x,s)}{8P(s)},\] 
the three intermediate double covers of $F\to E$ are described by
\begin{equation}\label{eq:dual-function-fields}
\CC(E')=\CC(E)\prnt{\sqrt{\alpha_1}}, \quad \CC(D)=\CC(E)\prnt{\sqrt{\alpha_1}}, \quad \text{and} \quad \CC(\widetilde D)=\CC(E)\prnt{\sqrt{\alpha_1\alpha_2}}.
\end{equation}
The field $\CC(F)$ is the compositum of any two of these extensions. Write $L_{D/E},L_{\widetilde D/E}\in\Pic^2(E)$ for the line bundles defining $\pi_1: D\to E$ and $\pi: \widetilde D\to E$, respectively. Then
\[
 L_{\widetilde D/E}\cong L_{D/E}\otimes\calT.
\]
In particular, let $A_1,A_2\in E$ be the points over the two roots of $F_{q_1}(x,s)$ and let $H_\infty=\infty_++\infty_-$ be the pole divisor of $x$. We have
\[
 \operatorname{div}(F_{q_1}(x,s))=2A_1+2A_2-2H_\infty,
 \qquad
 \calT=\calO_E(A_1+A_2-H_\infty).
\]
Moreover, $\alpha_2$ has simple zeros at the four branch points and poles of order two at $\infty_+,\infty_-$. Hence
\[
 L_{D/E}\cong\calO_E(H_\infty),\qquad
 L_{\widetilde D/E}\cong\calO_E(A_1+A_2).
\]
\end{remark}
%
%
\par For any $s$ in the smooth parameter locus $U$, write $q_s:=\pi'_{3,s}$ and $\calT_s$ for the two-torsion class in Remark~\ref{rem:third-cover-square-root}. We now show that the Prym varieties of the double covers $\pi_{2,s}': F_s \to D_s$ and $\pi_s: \widetilde D_s \to E_s$ are isogenous:
\begin{proposition}
\label{prop:g3-g5-same-prym}
Pullback induces a degree-two isogeny
\[
 q_s^*\colon\Prym(\widetilde D_s/E_s)
 \longrightarrow\Prym(F_s/D_s)\simeq\calA
\]
with kernel $\langle\pi_s^*\calT_s\rangle$ and $(q_s^*)^*[\Theta]=[\Xi_s]$, where $\Theta$ is the principal polarisation on $\calA$ and $\Xi_s$ is the Prym polarisation of type $(1,2)$.
\end{proposition}
\begin{proof}
We use the standard pullback and norm properties of double covers; see \cite[Chapter~12]{BL}. Since $q_s$ is the pullback of $\pi_{1,s}: E'_s\to E_s$ via $\pi_s$, its defining class is $\pi_s^*\calT_s$, which generates the kernel of $q_s^*$ on the Jacobians. The ramified cover $\pi_s$ has injective pullback and connected norm kernel. Consequently $\pi_s^*\calT_s$ is nonzero and belongs to its Prym, since
\[
 \operatorname{Nm}_{\pi_s}(\pi_s^*\calT_s)=2\calT_s=0.
\]
The involution $\sigma_2$ descends to the covering involution of $\pi_s$, so $q_s^*$ maps $\Prym(\widetilde D_s/E_s)$ into $\Prym(F_s/D_s)$. Both have dimension two, proving that $q_2^*$ is an isogeny and its kernel is as~stated.
\par Pullback along $q_s$ multiplies the Jacobian polarisation by two. Its restriction therefore gives
\[
 2(q_s^*)^*[\Theta]=2[\Xi_s],
\]
because the Jacobian polarisation restricts to $2[\Theta]$ for the \'etale cover $\pi_{2,s}'$, and to $[\Xi_s]$ for the ramified cover $\pi_s$. As the N\'eron--Severi group is torsion-free, we can cancel the factor of $2$ on both sides.
\end{proof}
It is not a coincidence that $\Prym(\widetilde D_s/E_s)$ is $2$-isogenous to $\calA$. In fact, the family $\widetilde{\calD}$ in~\eqref{eqn:tildeD_first} can be identified with Barth's genus-$3$ pencil on $\calB^\vee$. 
For the following, we consider the three closely related  $(1,2)$-polarised abelian surfaces $(\calB,\calL), (\calB^\vee, \calM) $ and $ (\Prym(\widetilde D_s/E_s), \Xi_s).$
\begin{theorem}
\label{thm: our Heine}
The Abel--Prym embeddings descend to embeddings
\[
 \iota_s\colon\quad \widetilde D_s=F_s/\langle\sigma_3\rangle
 \ \hookrightarrow\ \calB^\vee=\calA/\langle\epsilon\rangle,
\]
whose images form Barth's genus-$3$ pencil $|\calM|$, up to reparametrisation. Inversion on $B^\vee$ restricts to the covering involution of $\pi_s$, and
\[
 (\Prym(\widetilde D_s/E_s), \Xi_s)\ \simeq \ \prnt{\calB, \calL}
\]
as polarised abelian varieties. 
\end{theorem}
\begin{proof}
Let $\varphi\colon\calA\to\calB^\vee=\calA/\langle\epsilon\rangle$. By Lemma~\ref{lem:abel-prym-involutions}, the embeddings $\alpha_s$ descend to embeddings $\iota_s$ of $\widetilde D_s$, and quotienting $\widetilde D_s$ by the restriction of the inversion map gives $\pi_s$. Set
\[
 \calM_s=\calO_{\calB^\vee}(\iota_s(\widetilde D_s)).
\]
Adjunction and $\NS(\calA)=\ZZ[\Theta]$ give
\[
 [\alpha_s(F_s)]=2[\Theta],\qquad
 \varphi^*[\calM_s]=2[\Theta],\qquad [\calM_s]^2=4.
\]
Thus $\calM_s \cong \Xi_s$. Barth's duality theorem~\cite[Theorem~(1.12)]{barth} now gives $\Prym(\widetilde D_s/E_s)\simeq\calB$ as polarised abelian surfaces.
\par To identify the pencil, choose a section $p_0(s)$ fixed by $\sigma_1$, using the square roots of $F_{q_i}(c_j,s)$ in Lemma~\ref{lem:k3xp}. Bruin's construction~\cite[Theorem~5.1]{bruin} and the change of variables in Theorem~\ref{thm: isotrivial Prym(F/D)} are defined over $\CC(s)$. Hence the pointed embeddings vary algebraically on the fixed surfaces. The bundles $\calM_s$ are symmetric with the same polarisation class, so their ratios lie in the finite group $\Pic^0(\calB^\vee)[2]$. They are therefore constant on $U$.
\par Since $h^0(\calM_s)=2$ and $j(E_s)$ is nonconstant, the images fill a dense subset of one complete pencil. Its base locus contains the origin and is consequently the polarisation kernel, by~\cite[Statement~(1.5)]{barth}. Barth's pencil $|\calM|$ has the same polarisation and the same base locus, namely $\phi_\calL(\calB[2])$.  The bundles differ by a translation; equality of the base loci forces that translation to lie in $\ker\phi_\calM$, whence $\calM_s\cong\calM$.
\par Finally, the induced map $\rho\colon\PP^1_s\to|\calM|$ has degree one: both elliptic quotient pencils have $j$-maps of degree $24$, by Lemmas~\ref{lem:X} and~\ref{lem:pencil_on_Bp}, and $j(E_s)=j_{\mathrm{Barth}}(\rho(s))$. 
\end{proof}
We also show how the families $\widetilde \calD$, $\calF$ and $\calE$ fit in Barth's picture (Figure~\ref{fig:Barth_pencils}).
\begin{corollary}
\label{cor:compatible-Barth-pencils}
Under the factorisation of $\phi_\calL$
\[
 \calB\xlongrightarrow{p}\calA\xlongrightarrow{\varphi}\calB^\vee,
\]
the pencil $\widetilde \calD$ pulls back to $\calF$ on $\calA$, and it further pulls back to to Barth's genus-9 pencil $\calG$ on $\calB$.
The quotient of $\widetilde \calD$ on $\Kum(\calB^\vee)$ form the elliptic pencil $\calE$.
\end{corollary}
\begin{proof}
Since 
\[
 \varphi^{-1}(\iota_s(\widetilde D_s))=\alpha_s(F_s),
\]
pulling back $H^0(\calB^\vee,\calM)$ gives the linear pencil on $\calA$ that corresponds to $\calF$. 
Barth's genus-$9$ curve over the same parameter is
\[
 G_s=\phi_\calL^{-1}(\widetilde D_s)=p^{-1}(F_s).
\]
The final assertion is immediate.
\end{proof}
\subsection{Explicit equations for \texorpdfstring{$\widetilde D$}{D-tilde}}
\label{subsect:explicit-third-cover}
We express $\widetilde D_s$ as a plane quartic, in the homogeneous coordinates $[V:W:X:Z:T]$ of Section~4.2. Throughout this subsection, take $s\in U$ and assume $\Delta(s)\ne0$, where
\begin{equation}\label{eq:dual-Delta}
 \Delta(s)=2s(a_2^2-4)(s^4-1)
          =P(s)Q'(s)-P'(s)Q(s).
\end{equation}
Here primes on $P,Q$ denote derivatives. 
%
\par
We need the following preparation.
First, homogenising the defining equations~(\ref{eqn:curve_g5_u0}) of $F_s$ gives
\begin{equation}
\label{eq:dual-F-homogeneous}
 F_s\colon\quad
 V^2= \mathcal{Q}_1(X,T),\qquad
 W^2=\mathcal{Q}_2(X,T),\qquad
 VW=\mathcal{Q}_3(X,T,Z).
\end{equation}
Taking suitable linear combinations yields
\begin{equation}\label{eq:dual-three-combinations}
\begin{aligned}
 (\delta_1-\delta_2)^2(X-sT)^2
   &=(V-W)^2+16P(s)Z^2,\\
 2(\delta_1-\delta_2)^2R^h(X,T;s)
   &=(V-W)(\delta_2V-\delta_1W)
      +8P(s)(\delta_1+\delta_2)Z^2,\\
 -4(\delta_1-\delta_2)^2R_1^h(X,T;s)
   &=(\delta_2V-\delta_1W)^2
      +16P(s)\delta_1\delta_2Z^2.
\end{aligned}
\end{equation}
Under the assumption $\Delta(s)\ne0$, the three equations (\ref{eq:dual-F-homogeneous}) can be solved for $X^2,T^2,XT$, instead of $V^2,W^2,VW$. 
That is, we have three new equations $X^2 = \widetilde\calQ_1$, $T^2 = \widetilde\calQ_2$ and $XT = \widetilde \calQ_0$, where
\begin{equation}\label{eq:dual-explicit-A}
\begin{aligned}
 \widetilde \calQ_1(V,W,Z)=-\frac{s}{18}\Big\{\,
 &\bigl(a_2^3s^2+26a_2^2+12a_2s^2-72\bigr)
       \bigl[(V-W)^2+16P(s)Z^2\bigr]\\
 &-6\bigl(a_2^2s^2-4a_2-12s^2\bigr)
       \bigl[(V-W)(\delta_2V-\delta_1W)
                +8P(s)(\delta_1+\delta_2)Z^2\bigr]\\
 &+9\bigl(a_2s^2+2\bigr)
       \bigl[(\delta_2V-\delta_1W)^2
                +16P(s)\delta_1\delta_2Z^2\bigr]\,\Big\},
\end{aligned}
\end{equation}
\begin{equation}
\label{eq:dual-explicit-B}
\begin{aligned}
 \widetilde \calQ_2(V,W,Z)=\frac{s}{18}\Big\{\,
 &\bigl(a_2^3+26a_2^2s^2+12a_2-72s^2\bigr)
       \bigl[(V-W)^2+16P(s)Z^2\bigr]\\
 &+6\bigl(-a_2^2+4a_2s^2+12\bigr)
       \bigl[(V-W)(\delta_2V-\delta_1W)
                +8P(s)(\delta_1+\delta_2)Z^2\bigr]\\
 &+9\bigl(a_2+2s^2\bigr)
       \bigl[(\delta_2V-\delta_1W)^2
                +16P(s)\delta_1\delta_2Z^2\bigr]\,\Big\},
\end{aligned}
\end{equation}
\begin{equation}\label{eq:dual-explicit-C}
\begin{aligned}
 \widetilde \calQ_0(V,W,Z)=\frac{s^4-1}{18}\Big\{\,
 &(36-5a_2^2)\bigl[(V-W)^2+16P(s)Z^2\bigr]\\
 &+12a_2\bigl[(V-W)(\delta_2V-\delta_1W)
                +8P(s)(\delta_1+\delta_2)Z^2\bigr]\\
 &+9\bigl[(\delta_2V-\delta_1W)^2
                +16P(s)\delta_1\delta_2Z^2\bigr]\,\Big\}.
\end{aligned}
\end{equation}
Here, Lemma~\ref{lem:theta-addition-parameters} provides all parameters in terms of theta constants. We have the following:
\begin{corollary}
\label{cor:eqn_explicit}
For $s\in U$ with $\Delta(s)\ne0$, the curve $F_s$ in Theorem~\ref{thm4.2b} admits the equivalent presentation
\begin{equation}
\label{eq:dual-F-new-basis}
 F_s\colon\quad
 \begin{cases}
 \Delta(s)(\delta_1-\delta_2)^2X^2=\widetilde \calQ_1(V,W,Z),\\
 \Delta(s)(\delta_1-\delta_2)^2T^2=\widetilde \calQ_2(V,W,Z),\\
 \Delta(s)(\delta_1-\delta_2)^2XT= \widetilde \calQ_0(V,W,Z).
 \end{cases}
\end{equation}
The quotient $\widetilde D_s$ in Theorem~\ref{thm: our Heine} has the smooth canonical plane model
\begin{equation}
\label{eq:dual-plane-quartic}
 \widetilde D_s\colon\quad
 \widetilde \calQ_0(V,W,Z)^2=\widetilde \calQ_1(V,W,Z)\,\widetilde \calQ_2(V,W,Z)
 \quad\subset\ \PP^2=\PP(V,W,Z).
\end{equation}
\end{corollary}
\begin{proof}
Substitution of~\eqref{eq:dual-three-combinations} into \eqref{eq:dual-explicit-A}--\eqref{eq:dual-explicit-C}, using \eqref{eqn: R R_1}, gives~\eqref{eq:dual-F-new-basis}. The coefficient matrix of $\calQ_1$, $\calQ_2$ and $B^h(X,T;s)$ with respect to the monomials $X^2,XT,T^2$ has determinant $4\Delta(s)(\delta_1-\delta_2)^3$. It is nonzero, so this presentation is equivalent to \eqref{eq:dual-F-homogeneous}. Eliminating $X,T$ gives~\eqref{eq:dual-plane-quartic}. Projection $[V:W:X:Z:T]\mapsto[V:W:Z]$ is invariant under $\sigma_3$, whose projective action is
\[
 [V:W:X:Z:T]
 \longmapsto[V:W:-X:Z:-T].
\]
Conversely,~\eqref{eq:dual-F-new-basis} recovers $X,T$ up to this common sign. The projection has no base point: if $V=W=Z=0$, the same equations force $X=T=0$. It has degree two onto its image. Since $\deg\calO_{F_s}(1)=8$, the image is an irreducible plane quartic. Its normalisation is $\widetilde D_s$, of genus three. A plane quartic has arithmetic genus three, so this plane curve is smooth and canonical.
\end{proof}
\begin{remark}
The plane model is related to the invariant description in~\eqref{eq:third-cover-invariants}, on their common open set, by
\[
 [V:W:Z]
 =
\left[\widetilde v:\widetilde w:
       \frac{y-B(x,s)}{8P(s)}\right].
\]
The bielliptic involution is $[V:W:Z]\mapsto[V:W:-Z]$. On the open set $\widetilde \calQ_2(V,W,Z)\ne0$, the quotient map to $E_s$ is
\begin{equation}
\label{eq:dual-explicit-map-to-E}
 x=\frac{\widetilde \calQ_0(V,W,Z)}{\widetilde \calQ_2(V,W,Z)},
 \qquad
 y=\frac{\Delta(s)(\delta_1-\delta_2)^2VW}
         {\widetilde \calQ_2(V,W,Z)}.
\end{equation}
The coordinates $(x,y)$ satisfy $y^2=F_{q_1}(x,s)F_{q_2}(x,s)$ by~\eqref{eq:dual-F-homogeneous}. The map extends to the double cover $\widetilde D_s\to E_s$ of smooth projective curves.
\end{remark}
%

%
%
\section{Other pencils in Barth's construction}
\label{sect: relation with Barth's construction}
We use the hypernet model of Section~\ref{subsubsect:barth-construction} to construct degree-two projections from $\Kum(\calB^\vee)$ to principally polarised Kummer surfaces. A coordinate hyperplane section of $\Kum(\calB^\vee)$ gives a genus-$5$ curve with two genus-$3$ quotients. We show that both associated families of principally polarised Prym varieties are non-isotrivial. The plane-section pencil on $\Kum(\calA')$ also admits the constant-Prym cover obtained by applying the construction of Section~4.2; this is a different double cover of the same genus-$3$ curve.
\subsection{The hypernet and its quartic quotients}
\label{ssec:quartic quotients}
We use the parameters $\alpha_i,\beta_i$ and their two relations from Equation~\eqref{eqn:rel_thetas}, with the theta identification in Lemma~\ref{eqn: relation Barth coefficients with Theta constants}. The hypernet and its four determinant cones were described in Section~\ref{subsubsect:barth-construction}. We start from their common zero locus, the singular model of $\calB^\vee/\langle-1\rangle$, and eliminate each of the three pairs $(z_1,z_2)$, $(z_3,z_4)$, and $(z_5,z_6)$ in turn. Throughout this section the parameters are general; all denominators are nonzero, and curve statements are restricted to general $s$. The determinant of the hypernet $\sum_{i=1}^6z_iQ_i$ factors into four quadratic forms: 
\begin{equation}
\label{eq:sec5-four-cones}
\begin{aligned}
 \mathscr K_1={}&(\beta_1z_1-\alpha_1z_2)^2
 -(\beta_2z_3-\alpha_2z_4)^2
 -(\beta_3z_5-\alpha_3z_6)^2,\\
 \mathscr K_2={}&(\alpha_1z_1-\beta_1z_2)^2
 -(\alpha_2z_3-\beta_2z_4)^2
 -(\alpha_3z_5-\beta_3z_6)^2,\\
 \mathscr K_3={}&(\beta_1z_1+\alpha_1z_2)^2
 -(\beta_2z_3+\alpha_2z_4)^2
 -(\beta_3z_5+\alpha_3z_6)^2,\\
 \mathscr K_4={}&(\alpha_1z_1+\beta_1z_2)^2
 -(\alpha_2z_3+\beta_2z_4)^2
 -(\alpha_3z_5+\beta_3z_6)^2.
\end{aligned}
\end{equation}
They satisfy $\mathscr K_1-\mathscr K_2-\mathscr K_3+\mathscr K_4=0$. Their common zero locus is therefore defined by the three quadrics
\begin{equation}\label{eq:sec5-three-cones}
\begin{aligned}
 \beta_1^2z_1^2+\alpha_1^2z_2^2
 -\beta_2^2z_3^2-\alpha_2^2z_4^2
 -\beta_3^2z_5^2-\alpha_3^2z_6^2&=0,\\
 \alpha_1^2z_1^2+\beta_1^2z_2^2
 -\alpha_2^2z_3^2-\beta_2^2z_4^2
 -\alpha_3^2z_5^2-\beta_3^2z_6^2&=0,\\
 \alpha_1\beta_1z_1z_2-\alpha_2\beta_2z_3z_4
 -\alpha_3\beta_3z_5z_6&=0.
\end{aligned}
\end{equation}
We set
\[
 x_i=z_{2i-1},\qquad y_i=z_{2i},\qquad
 (\varepsilon_1,\varepsilon_2,\varepsilon_3)=(1,-1,-1),
\]
and, for $i\ne j$, define
\begin{equation}
\label{eq:sec5-six-constants}
 \mathsf a_{ij}
 =-\frac{\varepsilon_j}{\varepsilon_i}
   \frac{\alpha_i^2\alpha_j^2-\beta_i^2\beta_j^2}
        {\alpha_i^4-\beta_i^4},\quad
 \mathsf b_{ij}
 =-\frac{\varepsilon_j}{\varepsilon_i}
   \frac{\alpha_i^2\beta_j^2-\beta_i^2\alpha_j^2}
        {\alpha_i^4-\beta_i^4},\quad
 \mathsf c_{ij}
 =-\frac{\varepsilon_j}{\varepsilon_i}
   \frac{\alpha_j\beta_j}{\alpha_i\beta_i}.
\end{equation}
Solving~\eqref{eq:sec5-three-cones} for $x_i^2$, $y_i^2$,
and $x_iy_i$ gives
\begin{equation}
\label{eq:sec5-uniform-elimination}
\begin{aligned}
 x_i^2&=\sum_{\ell\ne i}
   \bigl(\mathsf a_{i\ell}x_\ell^2
         +\mathsf b_{i\ell}y_\ell^2\bigr)=:A_i,\\
 y_i^2&=\sum_{\ell\ne i}
   \bigl(\mathsf b_{i\ell}x_\ell^2
         +\mathsf a_{i\ell}y_\ell^2\bigr)=:B_i,\\
 x_iy_i&=\sum_{\ell\ne i}
   \mathsf c_{i\ell}x_\ell y_\ell=:C_i.
\end{aligned}
\end{equation}
For $\{i,j,k\}=\{1,2,3\}$ with $j<k$, the projection onto $[x_j:y_j:x_k:y_k]$ has image
\begin{equation}
\label{eq:sec5-eliminated-quartic}
 \widehat{\calZ}_i:\quad A_iB_i-C_i^2=0.
\end{equation}
The centre of projection is disjoint from the surface: setting all remaining coordinates equal to zero in~\eqref{eq:sec5-uniform-elimination} forces $x_i=y_i=0$. For a general point of $\widehat{\calZ}_i$, the two inverse images differ by
\begin{equation}
\label{eq:sec5-deck-involution}
 \jmath_i:\quad
 (x_i,y_i)\longmapsto(-x_i,-y_i),
\end{equation}
with the other coordinates unchanged. Hence each projection
is a degree-two quotient map. For each $i$, we order the remaining indices as $j<k$ and introduce
\[
 (a_i,b_i,c_i,d_i,e_i,f_i)
 =
 (\mathsf a_{ij},\mathsf b_{ij},
  \mathsf a_{ik},\mathsf b_{ik},
  \mathsf c_{ij},\mathsf c_{ik}).
\]
We set
\[
 \rho_i=-\frac{\varepsilon_j}{\varepsilon_k},
 \qquad
 \gamma_i^4=\rho_i,
\]
and choose $\gamma_2=\gamma_3=1$, since $\rho_1=-1$ and $\rho_2=\rho_3=1$. We use the coordinates
\[
 [w_1:w_2:w_3:w_4]
 =[x_j:y_j:\gamma_i x_k:\gamma_i y_k].
\]
For $i=3$, these are the original coordinates $[z_1:z_2:z_3:z_4]$.  We have the following:
\begin{proposition}
\label{prop:sec5-hudson-quotient}
In coordinates $[w_1:w_2:w_3:w_4]$, the quartic $\widehat{\calZ}_i$ is a Hudson quartic of $\widehat \calA_i/\langle-1\rangle$, with coefficients
\begin{equation}\label{eq:sec5-hudson-compact}
\begin{aligned}
 \zeta_{i,0}&=1,&
 \zeta_{i,1}&=\frac{a_i^2+b_i^2-e_i^2}{2a_ib_i},\\
 \zeta_{i,2}&=\frac{a_id_i+b_ic_i}
                   {2a_ib_i\gamma_i^2},&
 \zeta_{i,3}&=\frac{a_ic_i+b_id_i}
                   {2a_ib_i\gamma_i^2},&
 \zeta_{i,4}&=-\frac{e_if_i}
                    {2a_ib_i\gamma_i^2}.
\end{aligned}
\end{equation}
Here $\widehat\calA_i=\Jac(\widehat C^{(i)})$ is a principally polarised abelian surface for each $i=1,2,3$. The minimal resolution of $\widehat{\calZ}_i$ is $\Kum(\widehat\calA_i)$. For $i=3$, one has $\widehat \calA_3\simeq\calA'$ and $\widehat C^{(3)}\simeq C'$, where $C'$ is the Richelot quotient in~\eqref{eq:moduli-isogeny-factorization}, with a different ordering of the Rosenhain roots.
\end{proposition}
\begin{proof}
The relations~\eqref{eqn:rel_thetas} give
\[
 c_id_i=\rho_i a_ib_i,\qquad
 c_i^2+d_i^2-f_i^2
 =\rho_i(a_i^2+b_i^2-e_i^2).
\]
Expand $A_iB_i-C_i^2$, substitute
\[
 (x_j,y_j,x_k,y_k)
 =(w_1,w_2,\gamma_i^{-1}w_3,\gamma_i^{-1}w_4),
\]
and divide by $a_ib_i$. Since $\gamma_i^4=\rho_i$, the coefficients of all four fourth powers are $1$, and those of the mixed terms give~\eqref{eq:sec5-hudson-compact}. Substituting~\eqref{eq:sec5-six-constants} and using the theta relations gives
\[
 1-\zeta_{i,1}^2-\zeta_{i,2}^2-\zeta_{i,3}^2
 +\zeta_{i,4}^2
 +2\zeta_{i,1}\zeta_{i,2}\zeta_{i,3}=0.
\]
Thus each quartic is a nondegenerate Hudson Kummer surface, as in Section~\ref{ssec:explicit-rosenhain-models}.
\par We identify the abelian surface explicitly for $i=3$. Use the preferred Richelot splitting of the original
Rosenhain curve:
\[
 G_1(x)=(x-\lambda_1)(x-1),\qquad
 G_2(x)=(x-\lambda_2)(x-\lambda_3),\qquad
 G_3(x)=x.
\]
Up to nonzero factors, the Richelot polynomials are
\[
 H_1(x)=\lambda_2\lambda_3-x^2,\qquad
 H_2(x)=x^2-\lambda_1,\qquad
 H_3(x)=G_1(x)G_2'(x)-G_1'(x)G_2(x).
\]
We set $r=\alpha_1\alpha_2/(\beta_1\beta_2)$, so $r^2=\lambda_1$. The fractional linear transformation
\[
 x\longmapsto
 \frac{\alpha_3^2+\beta_3^2}{\alpha_3^2-\beta_3^2}
 \frac{x+r}{x-r}
\]
sends the roots of $H_1$ to $1,\widehat\lambda_1$, those of $H_2$ to $0,\infty$, and those of $H_3$ to $\widehat\lambda_2,\widehat\lambda_3$, where
\begin{equation}
\label{eq:sec5-Richelot-roots}
\begin{aligned}
 \widehat\lambda_1&=
 \left(\frac{\alpha_3^2+\beta_3^2}
            {\alpha_3^2-\beta_3^2}\right)^2,\\
 \widehat\lambda_2&=
 \frac{(\alpha_1\alpha_2+\beta_1\beta_2)
       (\alpha_1^2+\beta_1^2-\alpha_2^2-\beta_2^2)}
      {(\alpha_1\alpha_2-\beta_1\beta_2)
       (\alpha_1^2-\beta_1^2-\alpha_2^2+\beta_2^2)},\\
 \widehat\lambda_3&=
 \frac{(\alpha_1\alpha_2+\beta_1\beta_2)
       (\alpha_1^2+\beta_1^2+\alpha_2^2+\beta_2^2)}
      {(\alpha_1\alpha_2-\beta_1\beta_2)
       (\alpha_1^2-\beta_1^2+\alpha_2^2-\beta_2^2)}.
\end{aligned}
\end{equation}
These identities follow from the theta relations. Substituting these roots in~\eqref{eqn:quartic2genus2} gives~\eqref{eq:sec5-hudson-compact} for $i=3$. Hence $\widehat \calA_3\simeq\Jac(C')=\calA'$, with the stated Rosenhain ordering.
\end{proof}
\begin{remark}
In the Rosenhain coordinate of~\eqref{eq:sec5-Richelot-roots}, the marked pairs of Weierstrass points have branch values
\[
 \{p'_1,p'_4\}\longmapsto\{1,\widehat\lambda_1\},\qquad
 \{p'_2,p'_3\}\longmapsto\{0,\infty\},\qquad
 \{p'_5,p'_6\}\longmapsto
 \{\widehat\lambda_2,\widehat\lambda_3\}.
\]
In particular, $p'_{56}$ is the two-torsion class defined by the branch pair $\{\widehat\lambda_2,\widehat\lambda_3\}$.
\end{remark}
\begin{remark}\label{rem:sec5-marking-0}
For the quotient map
\[
 \varphi:\calA=\Jac(C)\longrightarrow
 \calB^\vee=\calA/\langle p_{56}\rangle
\]
from~\eqref{eq:moduli-isogeny-factorization}, the three
order-two subgroups of the kernel of the $(1,2)$-polarisation
on $\calB^\vee$ are
\[
 \langle\varphi(p_{14})\rangle,\qquad
 \langle\varphi(p_{12})\rangle,\qquad
 \langle\varphi(p_{13})\rangle.
\]
The three eliminations give the maps associated with the following principally polarised quotients
\[
\begin{aligned}
 \calB^\vee/\langle\varphi(p_{14})\rangle
 &\simeq\calA/\langle p_{56},p_{14}\rangle=\calA',\\
 \calB^\vee/\langle\varphi(p_{12})\rangle
 &\simeq\calA/\langle p_{56},p_{12}\rangle,\\
 \calB^\vee/\langle\varphi(p_{13})\rangle
 &\simeq\calA/\langle p_{56},p_{13}\rangle.
\end{aligned}
\]
Their compositions with $\varphi$ are the Richelot isogenies
with kernels
\[
 \{0,p_{56},p_{14},p_{23}\},\qquad
 \{0,p_{56},p_{12},p_{34}\},\qquad
 \{0,p_{56},p_{13},p_{24}\}.
\]
The elimination $(z_5,z_6)$ gives $\widehat\calA_3=\calA'$. 
\end{remark}
\par For each paired elimination, the first Hudson coefficient
simplifies to
\[
 \zeta_{i,1}
 =-\frac{\alpha_i^4+\beta_i^4}
         {2\alpha_i^2\beta_i^2}.
\]
\begin{corollary}
\label{cor:sec5-marked-projection}
For each $i$, the projection to $\widehat{\calZ}_i$ is induced by a degree-two isogeny
\[
 q_i:\calB^\vee\longrightarrow\widehat \calA_i.
\]
For $i=3$, identify $\widehat{\calZ}_3$ with $\calA'/\langle-1\rangle$ so that the projection sends the node corresponding to $0\in\calB^\vee$ to the node corresponding to $0\in\calA'$. Then the projection is the map induced by $\calB^\vee\to\calA'$ in Figure~\ref{fig:factorization-web2}, and its branch even eight is $\Delta'_{56}$.
\end{corollary}
\begin{proof}
Each involution $\jmath_i$ preserves the sixteen nodes. It therefore lifts to the double cover of the resolved Kummer surface branched along the sixteen exceptional curves. Contracting their inverse images gives a lift to $\calB^\vee$; see~\cite[Section~2]{mehran-kummer-12}.  For very general parameters, $\operatorname{End}(\calB^\vee)=\ZZ$, so the linear part of the lift is $\pm1$. Composing with inversion if necessary gives a translation. The lift preserves $\calB^\vee[2]$, so the translation point is two-torsion; it is nonzero because $\jmath_i$ is nontrivial. 
\par The resulting abelian quotient has $\widehat{\calZ}_i$ as its singular Kummer surface. Lifting to the abelian covers gives a degree-two isogeny $q_i:\calB^\vee\to\widehat \calA_i$, after fixing the origin. Its induced Kummer map is branched along an even eight of exceptional curves.  The N\'eron--Severi group of $\calB^\vee$ is generated by its $(1,2)$-polarisation class. If $\Theta_i$ is the principal polarisation on $\widehat\calA_i$, then  $(q_i^*\Theta_i)^2=4$, so $q_i^*\Theta_i$ is this generator. Thus $\ker q_i$ lies in the kernel of the $(1,2)$-polarisation. The three kernels are distinct, because the three coordinate involutions are distinct. They are therefore exactly its three order-two subgroups in Remark~\ref{rem:sec5-marking-0}.
\par For $i=3$, Proposition~\ref{prop:sec5-hudson-quotient} identifies the target with $\calA'$. Since $\operatorname{Hom}(\calB^\vee,\calA')$ has rank one, the resulting degree-two isogeny agrees up to sign with the isogeny in Corollary~\ref{cor:dual-half-Gopel-surfaces}. Their Kummer maps therefore agree, and the corollary gives the branch divisor $\Delta'_{56}$. 
\end{proof}
\subsection{Restriction of the Kummer projections to plane sections}
\label{subsec:sec5-other-eliminations}
We treat the three eliminations in Section~\ref{ssec:quartic quotients} simultaneously.  Fix distinct $i,j,k\in\{1,2,3\}$. On the quartic obtained by eliminating $(x_i,y_i)$, consider the pencil $y_j=sx_j$ and use plane coordinates $[X:Z:T]$ through
\[
 [x_j:y_j:x_k:y_k]=[Z:sZ:X:T],
\]
and set
\begin{equation}\label{eq:sec5-section-quadrics}
\begin{aligned}
 Q_1&=(\mathsf a_{ij}+\mathsf b_{ij}s^2)Z^2
       +\mathsf a_{ik}X^2+\mathsf b_{ik}T^2,\\
 Q_2&=(\mathsf b_{ij}+\mathsf a_{ij}s^2)Z^2
       +\mathsf b_{ik}X^2+\mathsf a_{ik}T^2,\\
 Q_0&=\mathsf c_{ij}sZ^2+\mathsf c_{ik}XT.
\end{aligned}
\end{equation}
The plane section and its inverse image are
\begin{equation}\label{eq:sec5-restricted-cover}
 \widehat D_s^{(i,j)}:\quad Q_0^2=Q_1Q_2,
 \qquad
 \widehat F_s^{(i,j)}:\quad
 V^2=Q_1,\quad W^2=Q_2,\quad VW=Q_0,
\end{equation}
where $V=x_i$ and $W=y_i$. The covering map forgets $V,W$.

\begin{proposition}
\label{prop:sec-restricted-prym}
\label{prop:sec5-no-coordinate-elimination}
For general parameters, the curve $\widehat D_s^{(i,j)}$ is a smooth bielliptic plane quartic, and $\widehat F_s^{(i,j)}\to\widehat D_s^{(i,j)}$ is an \'etale double cover and $F_s^{(i,j)}$ had genus $5$. Its Prym, with its canonical principal polarisation, is the Jacobian of the smooth projective genus-$2$ curve 
\begin{equation}
\label{eq:sec5-varying-prym}
 \widehat C_s^{(i,j)}:\quad
 \nu^2=-H_{ij,s}(u) \widehat{R}_i(u),
\end{equation}
with
\begin{equation}\label{eq:sec5-H-and-R}
\begin{aligned}
 H_{ij,s}(u)
 &=\mathsf a_{ij}+\mathsf b_{ij}s^2
   +2\mathsf c_{ij}su
   +(\mathsf b_{ij}+\mathsf a_{ij}s^2)u^2,\\
 \widehat R_i(u)
 &=\left(u^2-\frac{\alpha_i^2}{\beta_i^2}\right)
   \left(u^2-\frac{\beta_i^2}{\alpha_i^2}\right).
\end{aligned}
\end{equation}
For each choice of $(i,j)$, the family of principally polarised
Prym varieties is nonisotrivial. In particular, the pencil
$\widehat D_s^{(i,j)}$ is nonisotrivial.
\end{proposition}

\begin{proof}
A substitution gives
\begin{equation}\label{eq:sec5-fixed-four-identity}
 (\mathsf a_{ik}+\mathsf b_{ik}u^2)
 (\mathsf b_{ik}+\mathsf a_{ik}u^2)
 -\mathsf c_{ik}^2u^2
 =\mathsf a_{ik}\mathsf b_{ik}\widehat R_i(u).
\end{equation}
For general parameters, $\widehat R_i$ has four distinct roots. The base line $x_j=y_j=0$ meets the quotient quartic in four distinct smooth points. The plane sections are smooth at these points, and Bertini's theorem gives smoothness elsewhere for general $s$. The involution
\[
 [X:Z:T]\longmapsto[X:-Z:T]
\]
has the four points with $Z=0$ as fixed points on $\widehat D_s^{(i,j)}$. Its quotient has genus one.
\par The deck involution on $\widehat F_s^{(i,j)}$ is
\[
 [V:W:X:Z:T]\longmapsto[-V:-W:X:Z:T].
\]
Its fixed loci are $V=W=0$ and $X=Z=T=0$. The latter misses the curve. The former would imply $Q_1=Q_2=Q_0=0$, making the corresponding point of $Q_1Q_2-Q_0^2=0$ singular. Thus the deck involution has no fixed points. At least one of $V,W$ is nonzero, and the projection is an \'etale double cover of the smooth plane quartic. The three quadrics define a smooth complete intersection in $\PP^4$, which is connected and has genus $5$ by adjunction.
\par Bruin's determinant construction~\cite[Theorem~5.1]{bruin} identifies the principally polarised Prym with the Jacobian of the curve defined by the negative determinant of $Q_1+2uQ_0+u^2Q_2$. In the coordinate order $(Z,X,T)$, this matrix is
\[
 \begin{pmatrix}
 H_{ij,s}(u)&0&0\\
 0&\mathsf a_{ik}+\mathsf b_{ik}u^2&\mathsf c_{ik}u\\
 0&\mathsf c_{ik}u&\mathsf b_{ik}+\mathsf a_{ik}u^2
 \end{pmatrix}.
\]
By~\eqref{eq:sec5-fixed-four-identity}, its determinant is
\[
 \mathsf a_{ik}\mathsf b_{ik}
 H_{ij,s}(u)\widehat R_i(u).
\]
Since the parameters are fixed over $\CC$, the nonzero factor $\mathsf a_{ik}\mathsf b_{ik}$ can be absorbed by a constant rescaling of $\nu$. This gives~\eqref{eq:sec5-varying-prym}. The four branch points
\[
 \pm\frac{\alpha_i}{\beta_i},
 \qquad
 \pm\frac{\beta_i}{\alpha_i}
\]
are distinct and fixed, whereas the unordered pair of roots of $H_{ij,s}$ varies, since
\[
 [\mathsf a_{ij}+\mathsf b_{ij}s^2:
   2\mathsf c_{ij}s:
   \mathsf b_{ij}+\mathsf a_{ij}s^2]
\]
is nonconstant. If the genus-$2$ curves were isotrivial, their six-point branch sets would be transforms of one fixed six-point set. Requiring three of its points to map to three fixed branch points leaves only finitely many such transformations. The remaining pair could then take only finitely many values, a contradiction. Torelli's theorem gives nonisotriviality of the principally polarised Pryms. Finally, a fixed genus-$3$ curve has only finitely many connected \'etale double covers, so the pencil $\widehat D_s^{(i,j)}$ is nonisotrivial as well.
\end{proof}
\begin{corollary}
\label{cor:sec5-second-genus-three}
For $\{ i,j,k\} = \{1,2,3\}$, the curves $\widehat F_s^{(i,j)}$ and $\widehat F_s^{(k,j)}$ are the same
hyperplane section
\[
 \widehat F_s=
 (\calB^\vee/\langle-1\rangle)\cap\{y_j=sx_j\}
\]
of~\eqref{eq:sec5-three-cones}, with their coordinates reordered. Its quotients by $\jmath_i$ and $\jmath_k$ are $\widehat D_s^{(i,j)}$ and $\widehat D_s^{(k,j)}$, respectively. The associated families of principally polarised Prym varieties are nonisotrivial.
\par Moreover, the curves
\[
 \widehat E'_s=\widehat F_s/\langle\jmath_j\rangle,
 \qquad
 \widehat E_s=\widehat F_s/\langle\jmath_i,\jmath_k\rangle
\]
are genus-$1$ curves, and $\widehat E'_s\to\widehat E_s$ is \'etale of degree two. Both genus-$3$ quotients are double covers of $\widehat E_s$ branched at the same four points, and
\[
 \widehat F_s\simeq
 \widehat D_s^{(i,j)}\times_{\widehat E_s}\widehat E'_s
 \simeq
 \widehat D_s^{(k,j)}\times_{\widehat E_s}\widehat E'_s.
\]
\end{corollary}
\begin{proof}
Both equations in~\eqref{eq:sec5-restricted-cover} are obtained from the
same hyperplane section, by eliminating block $i$ or block $k$.  Their
covering involutions are therefore $\jmath_i$ and $\jmath_k$, and
Proposition~\ref{prop:sec-restricted-prym} applies to the ordered pairs
$(i,j)$ and $(k,j)$.

Let
\[
 r_s\colon\widehat F_s\longrightarrow\widehat E_s
       =\widehat F_s/\langle\jmath_i,\jmath_k\rangle
\]
be the quotient map.  Since
$\jmath_i\jmath_k=\jmath_j$, the involutions $\jmath_i$ and
$\jmath_k$ act freely on a general member, whereas the fixed locus
\[
 Z_{j,s}:=\operatorname{Fix}(\jmath_j|_{\widehat F_s})
          =\widehat F_s\cap\{x_j=y_j=0\}
\]
has eight points.  A point of
$\widehat D_s^{(i,j)}=\widehat F_s/\langle\jmath_i\rangle$ is ramified
over $\widehat E_s$ precisely when it has a representative $P$ such
that $\jmath_kP$ lies in the $\jmath_i$-orbit of $P$.  Because
$\jmath_k$ is fixed-point-free, this is equivalent to
$\jmath_kP=\jmath_iP$, or to $\jmath_jP=P$.  Interchanging $i$ and
$k$ gives the same criterion for $\widehat D_s^{(k,j)}$.  Hence both
double covers have the reduced branch divisor
\[
 B_{j,s}=r_s(Z_{j,s})
\]
of degree four on $\widehat E_s$. Riemann--Hurwitz applied to $\widehat F_s\to\widehat E'_s$ gives $g(\widehat E'_s)=1$. The involution induced by $\jmath_i$ on $\widehat E'_s$ is fixed-point-free: a fixed class would have a representative $P$ satisfying either $\jmath_iP=P$ or $\jmath_iP=\jmath_jP$; the first contradicts the freeness of $\jmath_i$, and the second is equivalent to $\jmath_kP=P$. Hence $\widehat E'_s\to\widehat E_s$ is \'etale and $g(\widehat E_s)=1$. Finally, the three index-two subgroups of $\langle\jmath_i,\jmath_k\rangle\simeq(\ZZ/2\ZZ)^2$ give the two fibre-product descriptions.
\end{proof}
\par Each quartic quotient in Proposition~\ref{prop:sec5-hudson-quotient} is transformed into Hudson form by a constant diagonal rescaling of its four remaining coordinates. We order the rescaled coordinates so that the pencil is given by $w_2=sw_1$, and write its Hudson coefficients as $\zeta_0=1,\zeta_1,\ldots,\zeta_4$.  The corresponding parameters in~\eqref{eqn:coeffs_KumQ} are
\begin{equation}
 \widehat\delta_{12}
 =\frac{4(1-\zeta_1^2)}{\zeta_2+\zeta_4-\zeta_1\zeta_3},
 \quad
 \widehat a_2=2\zeta_1,
 \quad 
 \widehat\delta_1
 =\frac{\widehat\delta_{12}(\zeta_3+1)}2-\frac{4\zeta_1}{3},
 \quad 
 \widehat\delta_2
 =\frac{\widehat\delta_{12}(\zeta_3-1)}2
   -\frac{4\zeta_1}{3},
\end{equation} 
Thus $\widehat\delta_{12}=\widehat\delta_1-\widehat\delta_2$, and substitution in~\eqref{eqn:coeffs_KumQ} recovers the given Hudson equation. The plane substitution
\[
 [w_1:w_2:w_3:w_4]=[Z:sZ:c_0X:c_0T],
 \qquad
 c_0^2=\frac{\widehat\delta_2-\widehat\delta_1}{4},
\]
then identifies the pencil with~\eqref{eqn:gen3_family} for these parameters, up to a constant reparametrisation.
\par We fix distinct $i,j,k\in\{1,2,3\}$ and, for a general value of $s$, set
\[
 D_s=\widehat D_s^{(i,j)},\qquad
 D'_s=\widehat D_s^{(k,j)},\qquad
 E_s=\widehat E_s,\qquad
 B_s=B_{j,s}.
\]
The hyperplane section $\widehat F_s$ is independent of whether one eliminates the $i$th or the $k$th coordinate block.  Corollary~\ref{cor:sec5-second-genus-three} shows that $D_s$ and $D'_s$ have branch divisor $B_s$. On the other hand, the curve $D_s$ is the plane-section pencil to which Section~\ref{ssec:4.2} may now be applied for the Hudson quartic $\widehat{\calZ}_i$. We then obtain a second \'etale double cover $F_s\to D_s$. Its Prym is constant, whereas the Prym of the hypernet cover $\widehat F_s\to D_s$ is nonisotrivial by Proposition~\ref{prop:sec-restricted-prym}. Applying the quotient construction of Section~\ref{subsect:another-genus-three-family} to
\[
 F_s\longrightarrow D_s\longrightarrow E_s
\]
produces another genus-$3$ double cover
\[
 \widetilde D_s\longrightarrow E_s.
\]
By Remark~\ref{rem:third-cover-square-root}, its branch divisor is again $B_s$.  We have thus obtained three double covers of $E_s$ with the same branch divisor $B_s$, namely
\[
 D_s\longrightarrow E_s,\qquad
 D'_s\longrightarrow E_s,\qquad
 \widetilde D_s\longrightarrow E_s,
\]
and write $L,L'$, and $\widetilde L$ for their respective covering line bundles.  We have the following:
\begin{proposition}
\label{prop:sec5-four-square-roots}
The three covers have the same branch divisor $B_s$ and are pairwise nonisomorphic as covers of $E_s$.  Equivalently, $L,L'$, and $\widetilde L$ are three distinct square roots of $\calO_{E_s}(B_s)$.  The fourth square root is $ L'\otimes\widetilde L\otimes L^{-1}$.
\end{proposition}
\begin{proof}
Since all three covers have branch divisor $B_s$, their covering line bundles satisfy
\[
 L^{\otimes2}\simeq (L')^{\otimes2}
 \simeq\widetilde L^{\otimes2}
 \simeq\calO_{E_s}(B_s).
\]
Thus we have
\[
 T_{\mathrm{hyp}}=L'\otimes L^{-1},
 \qquad
 T_{\mathrm{const}}=\widetilde L\otimes L^{-1}
\]
belong to $\Pic^0(E_s)[2]$.  The first is the nonzero class defining the \'etale elliptic cover $\widehat E'_s\to E_s$ in the hypernet diagram; the second is the nonzero class defining the \'etale elliptic cover in the constant-Prym diagram.  In particular, we have $L\not\simeq L'$ and $L\not\simeq\widetilde L$.
\par The classes $T_{\mathrm{hyp}}$ and $T_{\mathrm{const}}$ cannot agree for general $s$.  Indeed, either genus-$5$ cover of $D_s$ is obtained by base change from the corresponding \'etale elliptic cover of $E_s$.  Equality of the two classes would therefore identify
\[
 \widehat F_s\longrightarrow D_s
 \qquad\text{and}\qquad
 F_s \longrightarrow D_s.
\]
This is impossible as the former has nonisotrivial Prym by Proposition~\ref{prop:sec-restricted-prym}, whereas the latter has constant Prym by Theorem~\ref{thm: isotrivial Prym(F/D)}.  Hence $T_{\mathrm{hyp}}$ and $T_{\mathrm{const}}$ are distinct nonzero elements of $\Pic^0(E_s)[2]$, and $L,L'$, and $\widetilde L$ are pairwise distinct. Finally, the square roots of $\calO_{E_s}(B_s)$ form a torsor under $\Pic^0(E_s)[2]$, which has four elements.  The unique remaining square root is $L\otimes T_{\mathrm{hyp}}\otimes T_{\mathrm{const}} = L'\otimes\widetilde L\otimes L^{-1}$.
\end{proof}
\begin{remark}
\label{rem:sec5-two-covering-classes}
Consider the case $(i,j,k)=(3,1,2)$, so that $\widehat D_s=\widehat D_s^{(3,1)}$, $D'_s=\widehat D_s^{(2,1)}$, $\widehat F_s=\widehat F_s^{(3,1)}$ denote their common hypernet cover, and $\widehat{\calZ}_3$ is the singular Kummer quartic whose minimal resolution is $\Kum(\calA')$.  Up to change of coordinates, $D_s$ is the pencil of Section~\ref{ssec:4.2} associated with $C'$ instead of $C$. Its inverse image under $\calA'\to\widehat{\calZ}_3$ is the constant-Prym cover $F_s\to  D_s$.
Theorem~\ref{thm: isotrivial Prym(F/D)}, applied to $C'$, and
Proposition~\ref{prop:sec-restricted-prym} give, respectively,
\[
 \Prym(F_s/D_s)\simeq\calA',
 \qquad \quad
 \Prym(\widehat F_s/D_s)
 \simeq\Jac(\widehat C_s^{(3,1)}).
\]
The first cover has constant Prym, whereas the second has varying Prym. On $\Kum(\calA')$, let $N$ be the sum of the sixteen exceptional curves and choose
\[
 \calL_{16}^{\otimes2}\simeq\calO(N),
 \qquad \quad 
 \calL_8^{\otimes2}\simeq\calO(\Delta'_{56}).
\]
A general member $D_s$ avoids $N$.  The restrictions of $\calL_{16}$ and
$\calL_8$ to $D_s$ define, respectively,
\[
 F_s\longrightarrow D_s,
 \qquad
 \widehat F_s\longrightarrow D_s.
\]
The third intermediate double cover of
$F_s\times_{D_s}\widehat F_s\to D_s$ is defined by
\[
 (\calL_{16}\otimes\calL_8^{-1})|_{D_s}.
\]
Equivalently, it is the restriction to $D_s$ of the double cover of
$\Kum(\calA')$ branched along the complementary even eight
$N-\Delta'_{56}$.
\end{remark}

\printbibliography

@article{HLOY-kummer,
  author = {Hosono, Shinobu and Lian, Bong H. and Oguiso, Keiji
            and Yau, Shing-Tung},
  title = {Kummer structures on a {K3} surface---an old question of
           {T. Shioda}},
  journal = {Duke Mathematical Journal},
  volume = {120},
  number = {3},
  year = {2003},
  pages = {635--647},
  eprint = {math/0202082},
  archivePrefix = {arXiv}
}

@phdthesis{Smith_2006,
  author = {Smith, Benjamin},
  title = {Explicit Endomorphisms and Correspondences},
  school = {University of Sydney},
  year = {2005},
  url = {https://hdl.handle.net/2123/1066}
}

@article {bruin,
    AUTHOR = {Bruin, Nils},
     TITLE = {The arithmetic of {P}rym varieties in genus 3},
   JOURNAL = {Compos. Math.},
  FJOURNAL = {Compositio Mathematica},
    VOLUME = {144},
      YEAR = {2008},
    NUMBER = {2},
     PAGES = {317--338},
      ISSN = {0010-437X,1570-5846},
   MRCLASS = {11G30 (14H40)},
  MRNUMBER = {2406115},
MRREVIEWER = {Jordi\ Gu\`ardia},
       DOI = {10.1112/S0010437X07003314},
       URL = {https://doi-org.libproxy.mit.edu/10.1112/S0010437X07003314},
}

@article{clingher-malmendier,
	Author = {Clingher, Adrian and Malmendier, Andreas},
	Doi = {10.1007/s00220-019-03296-9},
	Fjournal = {Communications in Mathematical Physics},
	Issn = {0010-3616},
	Journal = {Comm. Math. Phys.},
	Mrclass = {14J28 (14J27 14J81)},
	Mrnumber = {3995925},
	Number = {3},
	Pages = {959--994},
	Title = {Nikulin involutions and the {CHL} string},
	Url = {https://mathscinet.ams.org/mathscinet-getitem?mr=3995925},
	Volume = {370},
	Year = {2019}}

@article{vangeemen-sarti,
	Author = {van Geemen, Bert and Sarti, Alessandra},
	Doi = {10.1007/s00209-006-0047-6},
	Fjournal = {Mathematische Zeitschrift},
	Issn = {0025-5874},
	Journal = {Math. Z.},
	Mrclass = {14J28 (14J10)},
	Mrnumber = {2274533},
	Mrreviewer = {Federica Galluzzi},
	Number = {4},
	Pages = {731--753},
	Title = {Nikulin involutions on {$K3$} surfaces},
	Url = {https://mathscinet.ams.org/mathscinet-getitem?mr=2274533},
	Volume = {255},
	Year = {2007}}

@article{kumar,
	Author = {Kumar, Abhinav},
	Doi = {10.1090/S1056-3911-2014-00620-2},
	Fjournal = {Journal of Algebraic Geometry},
	Issn = {1056-3911},
	Journal = {J. Algebraic Geom.},
	Mrclass = {14J28 (14D06 14J27)},
	Mrnumber = {3263663},
	Mrreviewer = {Shigeyuki Kondo},
	Number = {4},
	Pages = {599--667},
	Title = {Elliptic fibrations on a generic {J}acobian {K}ummer surface},
	Url = {https://mathscinet.ams.org/mathscinet-getitem?mr=3263663},
	Volume = {23},
	Year = {2014}}

@book{CAG,
	Author = {Dolgachev, Igor V.},
	Doi = {10.1017/CBO9781139084437},
	Isbn = {978-1-107-01765-8},
	Mrclass = {14-02 (14-01)},
	Mrnumber = {2964027},
	Mrreviewer = {Arnaud Beauville},
	Note = {A modern view},
	Pages = {xii+639},
	Publisher = {Cambridge University Press, Cambridge},
	Title = {Classical algebraic geometry},
	Url = {https://doi.org/10.1017/CBO9781139084437},
	Year = {2012}}

@incollection{Clingher:2019aa,
  author = {Clingher, Adrian and Malmendier, Andreas},
  title = {Normal Forms for {K}ummer Surfaces},
  booktitle = {Integrable Systems and Algebraic Geometry},
  editor = {Donagi, Ron and Shaska, Tony},
  series = {London Mathematical Society Lecture Note Series},
  volume = {459},
  publisher = {Cambridge University Press},
  year = {2020},
  pages = {119--174},
  doi = {10.1017/9781108773355.006},
  eprint = {1809.02003},
  archivePrefix = {arXiv},
  primaryClass = {math.AG}
}

@article{richelot,
	Author = {Richelot, Fried. Jul.},
	Doi = {10.1515/crll.1837.16.285},
	Fjournal = {Journal f{\"u}r die Reine und Angewandte Mathematik. [Crelle's Journal]},
	Issn = {0075-4102},
	Journal = {J. Reine Angew. Math.},
	Mrclass = {DML},
	Mrnumber = {1578135},
	Pages = {285--341},
	Title = {De transformatione integralium {A}belianorum primi ordinis commentatio. {C}aput secundum. {D}e computatione integralium {A}belianorum primi ordinis},
	Url = {https://doi.org/10.1515/crll.1837.16.285},
	Volume = {16},
	Year = {1837}}

@book {mumford-av,
    AUTHOR = {Mumford, David},
     TITLE = {Abelian varieties},
    SERIES = {Tata Institute of Fundamental Research Studies in Mathematics},
    VOLUME = {5},
      NOTE = {With appendices by C. P. Ramanujam and Yuri Manin,
              Corrected reprint of the second (1974) edition},
 PUBLISHER = {Published for the Tata Institute of Fundamental Research,
              Bombay; by Hindustan Book Agency, New Delhi},
      YEAR = {2008},
     PAGES = {xii+263},
   MRCLASS = {14Kxx},
  MRNUMBER = {2514037},
}

@article{bost-mestre,
	Author = {Bost, Jean-Beno\^it and Mestre, Jean-Fran\c{c}ois},
	Fjournal = {Gazette des Math{\'e}maticiens},
	Issn = {0224-8999},
	Journal = {Gaz. Math.},
	Mrclass = {14K20 (11F03 11G05)},
	Mrnumber = {970659},
	Mrreviewer = {Reinhard B\~A\P lling},
	Number = {38},
	Pages = {36--64},
	Title = {Moyenne arithm{\'e}tico-g{\'e}om{\'e}trique et p{\'e}riodes des courbes de genre {$1$} et {$2$}},
	Year = {1988}}

@book{BL,
	Author = {Birkenhake, Christina and Lange, Herbert},
	Doi = {10.1007/978-3-662-06307-1},
	Edition = {Second},
	Isbn = {3-540-20488-1},
	Mrclass = {14-02 (14H37 14Kxx 32G20)},
	Mrnumber = {2062673},
	Mrreviewer = {Fumio Hazama},
	Pages = {xii+635},
	Publisher = {Springer-Verlag, Berlin},
	Series = {Grundlehren der Mathematischen Wissenschaften [Fundamental Principles of Mathematical Sciences]},
	Title = {Complex abelian varieties},
	Url = {http://dx.doi.org/10.1007/978-3-662-06307-1},
	Volume = {302},
	Year = {2004}}

@book{cassels-flynn,
	Author = {Cassels, J. W. S. and Flynn, E. V.},
	Doi = {10.1017/CBO9780511526084},
	Isbn = {0-521-48370-0},
	Mrclass = {11G30 (11Y50 14G25)},
	Mrnumber = {1406090},
	Mrreviewer = {Joseph H. Silverman},
	Pages = {xiv+219},
	Publisher = {Cambridge University Press, Cambridge},
	Series = {London Mathematical Society Lecture Note Series},
	Title = {Prolegomena to a middlebrow arithmetic of curves of genus {$2$}},
	Url = {http://dx.doi.org/10.1017/CBO9780511526084},
	Volume = {230},
	Year = {1996}}

@article{donagi-smith,
 author = {Donagi, Ron and Smith, Roy Campbell},
 title = {The structure of the {Prym} map},
 fjournal = {Acta Mathematica},
 journal = {Acta Math.},
 issn = {0001-5962},
 volume = {146},
 pages = {25--102},
 year = {1981},
 language = {English},
 doi = {10.1007/BF02392458},
 zbMATH = {3855277},
 Zbl = {0538.14019}
}

@article{mehran-kummer-12,
	Author = {Mehran, Afsaneh},
	Fjournal = {Nagoya Mathematical Journal},
	Issn = {0027-7630},
	Journal = {Nagoya Math. J.},
	Mrclass = {14J28},
	Mrnumber = {2804549},
	Mrreviewer = {G. K. Sankaran},
	Pages = {127--143},
	Title = {Kummer surfaces associated to {$(1,2)$}-polarized abelian surfaces},
	Url = {http://projecteuclid.org/euclid.nmj/1306851593},
	Volume = {202},
	Year = {2011}}

@book{hudson,
	Author = {Hudson, R. W. H. T.},
	Isbn = {0-521-39790-1},
	Mrclass = {14J28 (14J10)},
	Mrnumber = {1097176},
	Mrreviewer = {Werner Kleinert},
	Note = {With a foreword by W. Barth, Revised reprint of the 1905 original},
	Pages = {xxiv+222},
	Publisher = {Cambridge University Press, Cambridge},
	Series = {Cambridge Mathematical Library},
	Title = {Kummer's quartic surface},
	Year = {1990}}

@article{mehran,
	Author = {Mehran, Afsaneh},
	Coden = {MSMHB2},
	Doi = {10.1007/s00229-007-0092-4},
	Fjournal = {Manuscripta Mathematica},
	Issn = {0025-2611},
	Journal = {Manuscripta Math.},
	Mrclass = {14J28},
	Mrnumber = {2306633},
	Mrreviewer = {Paolo Stellari},
	Number = {2},
	Pages = {205--235},
	Title = {Double covers of {K}ummer surfaces},
	Url = {http://dx.doi.org/10.1007/s00229-007-0092-4},
	Volume = {123},
	Year = {2007}}

@article{kodaira-cas,
	Author = {Kodaira, K.},
	Fjournal = {Annals of Mathematics. Second Series},
	Issn = {0003-486X},
	Journal = {Ann. of Math. (2) 77 (1963), 563--626; ibid.},
	Mrclass = {32.44 (14.20)},
	Mrnumber = {0184257 (32 \#1730)},
	Mrreviewer = {M. F. Atiyah},
	Pages = {1--40},
	Title = {On compact analytic surfaces. {II}, {III}},
	Volume = {78},
	Year = {1963}}

@article {barth,
    AUTHOR = {Barth, Wolf},
     TITLE = {Abelian surfaces with {$(1,2)$}-polarization},
 BOOKTITLE = {Algebraic geometry, {S}endai, 1985},
    SERIES = {Adv. Stud. Pure Math.},
    VOLUME = {10},
     PAGES = {41--84},
 PUBLISHER = {North-Holland, Amsterdam},
      YEAR = {1987},
      ISBN = {0-444-70313-6},
   MRCLASS = {14K10 (58F07 58F17)},
  MRNUMBER = {946234},
MRREVIEWER = {H.\ Lange},
       DOI = {10.2969/aspm/01010041},
       URL = {https://doi.org/10.2969/aspm/01010041},
}

@article{CMS-geometry-prym,
 author = {Clingher, Adrian and Malmendier, Andreas and Shaska, Tony},
 title = {Geometry of {Prym} varieties for certain bielliptic curves of genus three and five},
 fjournal = {Pure and Applied Mathematics Quarterly},
 journal = {Pure Appl. Math. Q.},
 issn = {1558-8599},
 volume = {17},
 number = {5},
 pages = {1739--1784},
 year = {2021},
 language = {English},
 doi = {10.4310/PAMQ.2021.v17.n5.a5},
 zbMATH = {7465758},
 Zbl = {1484.14067}
}

@book{arbarello1985geometry,
    AUTHOR = {Arbarello, E. and Cornalba, M. and Griffiths, P. A. and
              Harris, J.},
     TITLE = {Geometry of algebraic curves. {V}ol. {I}},
    SERIES = {Grundlehren der mathematischen Wissenschaften [Fundamental
              Principles of Mathematical Sciences]},
    VOLUME = {267},
 PUBLISHER = {Springer-Verlag, New York},
      YEAR = {1985},
     PAGES = {xvi+386},
      ISBN = {0-387-90997-4},
   MRCLASS = {14Hxx (14-02)},
  MRNUMBER = {770932},
MRREVIEWER = {Werner\ Kleinert},
       DOI = {10.1007/978-1-4757-5323-3},
       URL = {https://doi.org/10.1007/978-1-4757-5323-3},
}

@article {haine,
    AUTHOR = {Haine, L.},
     TITLE = {Geodesic flow on {${\rm SO}(4)$} and abelian surfaces},
   JOURNAL = {Math. Ann.},
  FJOURNAL = {Mathematische Annalen},
    VOLUME = {263},
      YEAR = {1983},
    NUMBER = {4},
     PAGES = {435--472},
      ISSN = {0025-5831,1432-1807},
   MRCLASS = {14K10 (14H40 58F07 58F17)},
  MRNUMBER = {707241},
MRREVIEWER = {Horst\ Kn\"{o}rrer},
       DOI = {10.1007/BF01457053},
       URL = {https://doi.org/10.1007/BF01457053},
}
\end{document}